\documentclass[11pt]{article}

\usepackage{bm}
\usepackage{amssymb,amsmath,amsthm,amsfonts}
\usepackage{mathrsfs}
\def\3n{\negthinspace \negthinspace \negthinspace }
\def\2n{\negthinspace \negthinspace }
\def\1n{\negthinspace }

\def\be{\begin{equation}}

\def\ee{\end{equation}}

\def\square#1{\vbox{\hrule\hbox{\vrule height#1%
     \kern#1\vrule}\hrule}}
\def\rectangle#1#2{\vbox{\hrule\hbox{\vrule height#1%
     \kern#2\vrule}\hrule}}

\font\tenbb=msbm10 \font\sevenbb=msbm7 \font\fivebb=msbm5

\newfam\bbfam
\scriptscriptfont\bbfam=\fivebb \textfont\bbfam=\tenbb
\scriptfont\bbfam=\sevenbb

\theoremstyle{definition}
\newtheorem{lemma}{Lemma}[section]
\newtheorem{remark}[lemma]{Remark}
\newtheorem{example}[lemma]{Example}
\newtheorem{theorem}[lemma]{Theorem}
\newtheorem{corollary}[lemma]{Corollary}

\newtheorem{definition}[lemma]{Definition}
\newtheorem{proposition}[lemma]{Proposition}

\newtheorem{mylemma}{Lemma}

\makeatletter
   
   \@addtoreset{equation}{section}
\makeatother

\begin{document}

\title{Local and global well-posedness of multi-dimensional mean-field BSDEs with interactively quadratic generators\thanks{Juan Li is supported by the Key R\&D Program of Shandong Province, P.R. China (No. 2026CXPT234), the NSF of China (Nos. W2511002 and 12031009), and the NSF of Shandong Province (No. ZR2023ZD35). Weimin Jiang was supported by the China Scholarship Council.}}
\author{Weimin Jiang$^{1}$,\,\, Juan Li$^{1,2,}$\thanks{Corresponding authors.},\,\, Yan Shen$^{1,}$\footnotemark[\value{footnote}]\\
{$^1$\small Shandong Province Key Laboratory of Financial Risk, School of Mathematics and Statistics,}\\
{\small Shandong University, Weihai 264209, P.R.~China.}\\
{$^2$\small Research Center for Mathematics and Interdisciplinary Sciences, Shandong University,}\\
{\small Qingdao 266237, P.R.~China.}\\
{\footnotesize{\it E-mails: weiminjiangsdu@163.com,\,\ juanli@sdu.edu.cn,\,\ 202117806@mail.sdu.edu.cn.}}
}
\date{\today}
\maketitle

\textbf{Abstract}. In this paper, we study multi-dimensional mean-field backward stochastic differential equations (BSDEs) with non-Markovian interactively quadratic generators that depend on the marginal laws of $Y$ and $Z$. The $i$-th component of the generator is allowed to have strictly self-quadratic, generally self-quadratic, or linear growth in its own row $z^{i}$, together with structured subquadratic--quadratic interactions involving the other rows of $z$ and the law of $Z$; general nonlinear dependence on $y$ and the law of $Y$ is also allowed. For bounded terminal values, we first establish local existence and uniqueness in a suitable bounded--BMO constraint set under general structural growth and continuity conditions. We then prove three global well-posedness results: the first uses a Lyapunov condition to obtain the uniform \emph{a priori} estimates required for continuation; the second covers mixed systems with different components satisfying different one-sided growth conditions; and the third treats an additive framework in which the deterministic mean-field term may have quadratic growth in the law of $Z$ with an arbitrary coefficient. For unbounded terminal values consisting of a bounded part and a BMO martingale part, we further establish global existence and uniqueness in a suitable shifted bounded--BMO solution class under additional structural and exponential-integrability conditions. The proofs combine componentwise reductions to scalar quadratic BSDEs with BMO estimates, Girsanov transformations, Lyapunov estimates, and fixed-point arguments. Examples are given throughout to illustrate the scope of the results.



\section{Introduction}
Linear backward stochastic differential equations (BSDEs) already appeared in the work of Bismut \cite{B73} in the framework of stochastic control, where they arise as adjoint equations in Pontryagin's stochastic maximum principle. Pardoux and Peng \cite{PP90} later initiated the theory of nonlinear BSDEs and established the existence and the uniqueness of adapted solutions when the generator is uniformly Lipschitz and the terminal value is square-integrable. A prototypical multi-dimensional BSDE takes the form
\begin{equation}\label{eq 1.1}\tag{1.1}
Y_{t}=\xi+\int_{t}^{T}f(s,Y_{s},Z_{s})\,ds-\int_{t}^{T}Z_{s}\,dW_{s},\quad t\in[0,T],
\end{equation}
where $W=(W_{t})_{t\in[0,T]}$ is a $d$-dimensional Brownian motion, $\xi:\Omega\to\mathbb{R}^{n}$ is an $\mathcal{F}_{T}$-measurable terminal value, the generator $f:\Omega\times[0,T]\times\mathbb{R}^{n}\times\mathbb{R}^{n\times d}\to\mathbb{R}^{n}$ is $\mathbb{F}$-progressively measurable for every fixed $(y,z)\in\mathbb{R}^{n}\times\mathbb{R}^{n\times d}$, and $(Y,Z)$ is the unknown adapted pair. Since then, the theory of BSDEs has attracted considerable attention and found extensive applications in mathematical finance, quasilinear parabolic PDEs, stochastic control, and stochastic differential games; see, for example, Barrieu and El Karoui \cite{BEK04}, El Karoui and Hamad\`ene \cite{EH03}, El Karoui, Peng and Quenez \cite{EP97}, Hu, Imkeller and M\"uller \cite{HI05}, Kobylanski \cite{K00}, Kramkov and Pulido \cite{KP16}, Pardoux and Peng \cite{PP92}, and Peng \cite{P92}.

Over the past decades, the well-posedness theory of BSDEs has developed far beyond the classical uniformly Lipschitz framework of \cite{PP90}. Important extensions include the $L^{p}$ theory with $p>1$ developed by Briand et al. \cite{BD03}, one-dimensional BSDEs with continuous generators of linear growth studied by Lepeltier and San Martin \cite{LM97}, and BSDEs with non-Lipschitz coefficients considered by Mao \cite{M95}. Within this broader theory, BSDEs with quadratic growth in $z$ form a particularly important and delicate class. Besides their intrinsic analytical interest, quadratic BSDEs arise in applications such as utility maximization with exponential preferences and entropy-based pricing, risk-sensitive control and stochastic differential games, and dynamic risk measurement; see, e.g., Barrieu and El Karoui \cite{BEK04}, El Karoui and Hamad\`ene \cite{EH03}, Hu, Imkeller and M\"uller \cite{HI05}, and Rouge and El Karoui \cite{REK00}. A foundational theory for one-dimensional quadratic BSDEs with bounded terminal values was developed by Kobylanski \cite{K00}. For bounded terminal conditions, Briand and Elie \cite{BE13} later gave a simple constructive approach based solely on probabilistic arguments. For unbounded terminal values, Briand and Hu \cite{BH06} established an existence result under suitable exponential integrability assumptions. In a subsequent work, Briand and Hu \cite{BH08} established comparison, uniqueness, and stability results under a convexity assumption on the generator with respect to $z$. Along a different line, Barrieu and El Karoui \cite{BEK13} developed a monotone stability approach and obtained existence results for general quadratic BSDEs under minimal exponential integrability conditions.

Multi-dimensional quadratic BSDEs are substantially more difficult to analyze than their scalar counterparts. The comparison and monotone stability techniques available in the scalar case do not extend directly to coupled systems, while Girsanov-based arguments are more delicate in the vector-valued setting. This difficulty is illustrated by the counterexample of Frei and dos Reis \cite{FD11}, which shows that a multi-dimensional quadratic BSDE may fail to admit a bounded solution on the full time interval even for bounded terminal values. Despite these difficulties, quadratic BSDE systems arise naturally in several important multi-dimensional applications, including nonzero-sum risk-sensitive stochastic differential games, financial market equilibria with interacting agents, price-impact models, and equilibrium problems in incomplete financial markets; see, for instance, El Karoui and Hamad\`ene \cite{EH03}, Frei and dos Reis \cite{FD11}, Kramkov and Pulido \cite{KP16,KP16b}, and Xing and \v{Z}itkovi\'{c} \cite{XZ18}. Much of the solvability theory has developed along two main lines: small-data arguments and structural conditions on the generator. In the first direction, Tevzadze \cite{T08} established the existence and the uniqueness when the terminal value is sufficiently small in the essential supremum norm. Subsequent work along this line has yielded local, perturbative, and stability results under smallness conditions on the terminal value, the time horizon, or suitable coefficients of the generator; see, for example, Frei \cite{F14}, Harter and Richou \cite{HR19}, Jamneshan, Kupper and Luo \cite{JKL17}, and Kramkov and Pulido \cite{KP16,KP16b}.

The second major approach is based on structural conditions on the generator. Cheridito and Nam \cite{CN15} studied three special classes: Markovian systems, systems that become one-dimensional quadratic BSDEs after projection, and systems with generators of strictly subquadratic growth. In the Markovian setting, Xing and \v{Z}itkovi\'{c} \cite{XZ18} developed a broad global solvability theory for quadratic BSDE systems under structural conditions including the Bensoussan--Frehse and a priori boundedness conditions; see also Escauriaza, Schwarz and Xing \cite{ESX22} and Weston and \v{Z}itkovi\'{c} \cite{WZ20} for further Markovian developments motivated by equilibrium problems. In the non-Markovian setting, solvability without small-data assumptions has been obtained by imposing suitable structural conditions on the generator. Hu and Tang \cite{HT16} established systematic local and global solvability results for multi-dimensional BSDEs with diagonally quadratic generators, while Luo \cite{L20} developed local and global solvability results for a class of triangularly quadratic systems. Jackson and \v{Z}itkovi\'{c} \cite{JZ22} established well-posedness for non-Markovian triangular quadratic BSDE systems and, as part of their analysis, obtained new results for linear BSDEs with unbounded coefficients. Jackson \cite{J23} then studied reverse H\"older inequalities for matrix-valued stochastic exponentials and used this framework to establish global well-posedness for two new classes of non-Markovian quadratic BSDE systems with special structure. Fan, Hu and Tang \cite{FH23} further extended the diagonally quadratic framework by allowing more general growth and continuity conditions, and Fan, Hu and Tang \cite{FH25} subsequently moved beyond diagonal and triangular structures to develop a general solvability theory for non-Markovian BSDEs with interactively quadratic generators. In \cite{FH26}, the same authors addressed a gap in the proofs of Theorems 2.10 and 2.27 of \cite{FH25} and established the corresponding global results under revised assumptions. These structural developments, especially the interactively quadratic theory of \cite{FH25}, provide the most direct non-mean-field background for the present paper.

It is therefore natural to ask whether the structural solvability theory for multi-dimensional quadratic BSDEs can be extended to the mean-field setting, where the generator may also depend on the law of the solution. Mean-field models arise naturally in the asymptotic analysis of large interacting systems. In particular, mean-field stochastic differential equations, also known as McKean--Vlasov equations, describe stochastic dynamics whose coefficients depend on both the state of an individual particle and the distribution of the population. The mean-field viewpoint underlying such models can be traced back to the work of Kac \cite{K56}. A major parallel development is the theory of mean-field games, introduced independently by Huang, Malham\'e and Caines \cite{HM06} and Lasry and Lions \cite{LL07} to model strategic interactions in large populations. Buckdahn, Djehiche, Li and Peng \cite{BD09} introduced mean-field BSDEs through a limit approach based on weakly interacting particle systems. Buckdahn, Li and Peng \cite{BL09} subsequently developed the theory in a more general framework under Lipschitz assumptions, including comparison results and connections with associated nonlocal PDEs. Since then, mean-field SDEs and BSDEs, together with their PDE connections, have been studied extensively; see, for instance, Buckdahn, Li, Peng and Rainer \cite{BL17}, Li \cite{L18}, and Li, Liang and Zhang \cite{LL18}. The theory of quadratic mean-field BSDEs, however, remains comparatively less developed. Hibon, Hu and Tang \cite{HH23} studied one-dimensional mean-field type quadratic BSDEs whose generators depend on the means of $Y$ and $Z$, while Hao, Wen and Xiong \cite{HW22} obtained solvability results for multi-dimensional quadratic mean-field BSDEs under a smallness condition involving both the terminal value and the generator at the origin. For generators depending on the laws of $Y$ and $Z$, Hao, Hu, Tang and Wen \cite{HH25} established local and global well-posedness results in the one-dimensional setting. They further obtained a comparison theorem, convergence of the associated particle systems, and a probabilistic representation for the viscosity solution of an associated nonlocal PDE. In the multi-dimensional setting, Jiang, Li and Wei \cite{JL24} obtained local and global solvability results for mean-field BSDEs with diagonally quadratic generators. More recently, Horst, Schmidek and Zhang \cite{HSZ26} established well-posedness for weakly interacting multi-dimensional quadratic BSDEs under dimension-independent smallness conditions, with applications to mean-field games of controls. Zhang \cite{Z26} studied mean-field quadratic BSDEs with generators involving $\mathbb{E}[Z]^{\mathsf{T}}Z$ and $|\mathbb{E}[Z]|^{2}$ under integrability conditions on terminal values and their Malliavin derivatives. Nevertheless, to the best of our knowledge, a general solvability theory for non-Markovian multi-dimensional mean-field BSDEs with interactively quadratic generators and nonlinear law dependence, as considered here, is not yet available.

Accordingly, we study the following multi-dimensional mean-field BSDE:
\begin{equation*}\label{eq 1.2}\tag{1.2}
Y_{t}=\xi+\int_{t}^{T}f\big(s,Y_{s},Z_{s},\mathbb{P}_{(Y_{s},Z_{s})}\big)\,ds-\int_{t}^{T}Z_{s}\,dW_{s},\quad t\in[0,T].
\end{equation*}
Here $\xi:\Omega\to\mathbb{R}^{n}$ is an $\mathcal{F}_{T}$-measurable terminal value, and the generator $f:\Omega\times[0,T]\times\mathbb{R}^{n}\times\mathbb{R}^{n\times d}\times\mathcal{P}_{2}(\mathbb{R}^{n+n\times d})\to\mathbb{R}^{n}$ is $\mathbb{F}$-progressively measurable for every fixed $(y,z,\mu)\in\mathbb{R}^{n}\times\mathbb{R}^{n\times d}\times\mathcal{P}_{2}(\mathbb{R}^{n+n\times d})$. Under \textbf{(A2)}, the generator in \eqref{eq 1.2} depends on the joint law of $(Y_{t},Z_{t})$ only through its two marginals, $\mathbb{P}_{Y_{t}}$ and $\mathbb{P}_{Z_{t}}$. Its dependence on $y$ and on the law of $Y_{t}$ may be nonlinear. Assumption \textbf{(A1)} allows the $i$-th component $f^{i}$ to have strictly self-quadratic, generally self-quadratic, or linear growth in its own row $z^{i}$, together with structured subquadratic and quadratic interactions involving the other rows of $z$ and the law of $Z_{t}$.

The quadratic interactions among different rows of $z$ take \eqref{eq 1.2} beyond the diagonally quadratic mean-field framework of Jiang, Li and Wei \cite{JL24}. For this class of generators, we obtain mean-field analogues of several results of Fan, Hu and Tang \cite{FH25} on the solvability of non-Markovian interactively quadratic BSDEs. The main additional difficulty is that the estimate for each component must control both the quadratic interactions with other rows of $Z$ and nonlinear terms that may depend on the law of the entire matrix $Z_{t}$. To handle these terms, we incorporate Wasserstein bounds for the laws of $Y_{t}$ and $Z_{t}$ into the componentwise BMO estimates.

The main contribution of this paper is a solvability theory for multi-dimensional mean-field BSDEs with non-Markovian interactively quadratic generators, covering both bounded terminal values and a class of unbounded ones. For bounded terminal values, we first establish local existence and uniqueness in a suitable bounded--BMO constraint set under the general structural growth and continuity conditions \textbf{(A1)}--\textbf{(A2)}; see Theorem \ref{th 3.4}. Under the Lyapunov condition \textbf{(B1)}, we then derive uniform \emph{a priori} estimates for both $Y$ and $Z$, independent of the continuation interval, and combine them with the local theory to obtain global well-posedness; see Proposition \ref{prop 4.1} and Theorem \ref{th 4.2}. A second global result is obtained under the mixed structure \textbf{(B2)}, where different components may satisfy different one-sided growth conditions; the resulting uniform bound for $Y$ is sufficient for the continuation argument; see Proposition \ref{prop 4.3} and Theorem \ref{th 4.4}. We further consider the additive framework \textbf{(B3)}, in which the deterministic mean-field term may have quadratic growth in the law of $Z$ with an arbitrary coefficient $C_{F}$. Using a deterministic shift of $Y$, we obtain global well-posedness with an upper bound on $\kappa$ that can be chosen independently of $C_{F}$; see Theorem \ref{th 4.6}.

Finally, we consider terminal values of the form $\xi=\xi^{0}+\int_{0}^{T}N_{s}\,dW_{s}$, where $\xi^{0}$ is bounded and $N\cdot W$ is a BMO martingale. Under \textbf{(C1)}--\textbf{(C3)} and an additional exponential-integrability condition on $|N|^{2}$, a martingale shift reduces the problem to a residual BSDE with a bounded terminal value. We establish local solvability for the residual equation and use the uniform \emph{a priori} estimates provided by the shifted Lyapunov condition to extend the solution globally. Uniqueness holds in the corresponding shifted bounded--BMO solution class; see Theorem \ref{th 5.1}.

The remainder of this paper is organized as follows. In Section~2, we introduce the notation and functional spaces used throughout the paper and recall several preliminary results on BMO martingales. Section~3 establishes the local well-posedness of \eqref{eq 1.2} with bounded terminal values under \textbf{(A1)}--\textbf{(A2)}, and provides examples illustrating the three componentwise growth structures in \textbf{(A1)}. In Section~4, we prove three global well-posedness results for bounded terminal values under the Lyapunov, mixed, and additive frameworks \textbf{(B1)}, \textbf{(B2)}, and \textbf{(B3)}, respectively, together with corresponding examples. Section~5 treats unbounded terminal values consisting of a bounded part and a BMO martingale part under \textbf{(C1)}--\textbf{(C3)}, and concludes with an example illustrating the shifted framework. Finally, the Appendix collects auxiliary results for one-dimensional quadratic BSDEs used in the proofs.

\section{Preliminaries}
Throughout this paper, we fix a finite time horizon $T>0$ and two integers $n,d\ge1$. Let $(\Omega,\mathcal{F},\mathbb{P})$ be a complete probability space with a $d$-dimensional standard Brownian motion $W=\{W_{t}\}_{t\in[0,T]}$. Let $a\wedge b$ and $a\vee b$ denote the minimum and maximum of two real numbers $a$ and $b$, respectively, and define $a^{+}:=a\vee 0$ and $a^{-}:=-(a\wedge 0)$. We write ${\mathbf{1}}_{A}(\cdot)$ for the indicator function of a set $A$, and define sgn$(x):={\mathbf{1}}_{\{x>0\}}-{\mathbf{1}}_{\{x\le0\}},\ x\in \mathbb{R}$. Let $\delta_{0}$ denote the Dirac measure at the origin. We adopt the convention that $\sum_{j=m}^{k}\chi^{j}=0$ whenever $m>k$, and use the convention $x^{0}=1$ for $x\ge0$.

Suppose that there exists a sub-$\sigma$-field $\mathcal{F}^0\subset \mathcal{F}$ which contains all $\mathbb{P}$-null sets of $\mathcal{F},$ such that

\indent\quad(i)\ \ the Brownian motion $W$ is independent of $\mathcal{F}^{0};$

\indent\quad(ii)\ \ $\mathcal{F}^0$ is ``rich enough''$,$ i.e.$,$ $\mathcal{P}_2(\mathbb{R}^k)$=$\{\mathbb{P}_\xi,\ \xi\in L^2_{\mathcal{F}^{0}}(\Omega;\mathbb{R}^k)\},$ $k\geq 1$.\\
\noindent Here $\mathcal{P}_2(\mathbb{R}^k)$ denotes the set of all probability measures $\mu$ on $\mathbb{R}^k$ satisfying $\int_{\mathbb{R}^k}|x|^2\,\mu(dx)<+\infty$, $L^2_{\mathcal{F}^0}(\Omega;\mathbb{R}^k)$ denotes the set of all $\mathcal{F}^0$-measurable square-integrable $\mathbb{R}^k$-valued random variables, and
$\mathbb{P}_\xi:=\mathbb{P}\circ[\xi]^{-1}$ denotes the law of an $\mathbb{R}^k$-valued random variable $\xi$ under $\mathbb{P}$. We denote by $\mathbb{F}=(\mathcal{F}_t)_{t\in[0,T]}$ the filtration generated by $W$ and augmented by $\mathcal{F}^0$, that is, $\mathcal{F}_t:=\sigma\{W_s,\ 0\leq s\leq t\}\vee\mathcal{F}^0,\ t\in[0,T]$.

The following spaces will be used frequently throughout the paper. For all $p\ge1$,

\noindent $\bullet\ L^{p}_{\mathcal{F}_{t}}(\Omega;\mathbb{R}^{n})\ \text{is the set of}\ \mathbb{R}^{n}\text{-valued},\ \mathcal{F}_{t}\text{-measurable}\ \text{r.v.s}\ \xi\ \text{such that}\ \Vert\xi\Vert_{L^{p}(\Omega)}:=\big(\mathbb{E}\big[|\xi|^{p}\big]\big)^\frac{1}{p}<+\infty.$

\noindent $\bullet\ L^{\infty}_{\mathcal{F}_{t}}(\Omega;\mathbb{R}^{n})\ \text{is the set of}\ \mathbb{R}^{n}\text{-valued},\ \mathcal{F}_{t}\text{-measurable}\ \text{r.v.s}\ \xi\ \text{such that}\ \Vert\xi\Vert_{\infty}:=\mathop{\rm esssup}\limits_{\omega\in \Omega}|\xi(\omega)|<+\infty.$

\noindent $\bullet\ \mathcal{S}^{p}_{\mathbb{F}}(t,T;\mathbb{R}^{n})\ \text{is the set of}\ \mathbb{R}^{n}\text{-valued}\ \mathbb{F}\text{-adapted}\ \text{continuous processes}\ (\varphi_{s})_{s\in [t,T]}\ \text{with}\ \Vert\varphi\Vert_{\mathcal{S}^{p}_{\mathbb{F}}(t,T)}:=\big(\mathbb{E}\big[\sup\limits_{s\in[t,T]}|\varphi_{s}|^{p}\big]\big)^\frac{1}{p}<+\infty.$

\noindent $\bullet\ \mathcal{S}^{\infty}_{\mathbb{F}}(t,T;\mathbb{R}^{n})\ \text{is the set of}\ \mathbb{R}^{n}\text{-valued}\ \mathbb{F}\text{-adapted}\ \text{continuous processes}\ (\varphi_{s})_{s\in [t,T]}\ \text{with}\ \Vert\varphi\Vert_{\mathcal{S}^{\infty}_{\mathbb{F}}(t,T)}:=\Big\Vert\sup_{s\in[t,T]}|\varphi_{s}|\Big\Vert_{\infty}<+\infty.$

\noindent $\bullet\ \mathcal{L}^{\infty}_{\mathbb{F}}(t,T)\ \text{is the set of all non-negative}\ \mathbb{F}\text{-progressively measurable}\ \text{processes}\ (\psi_{s})_{s\in [t,T]}\ \text{such that}$\\$\Vert\psi\Vert_{\mathcal{L}^{\infty}_{\mathbb{F}}(t,T)}:=\mathop{\rm esssup}\limits_{\omega\in \Omega} \big|\int_{t}^{T}\psi_{s}ds\big|<+\infty.$

\noindent $\bullet\ \mathcal{H}^{p}_{\mathbb{F}}(t,T;\mathbb{R}^{n})\ \text{is the set of all}\ \mathbb{R}^{n}\text{-valued}\ \mathbb{F}\text{-progressively measurable}\ \text{processes}\ (\psi_{s})_{s\in [t,T]}\ \text{such that}$\\
$\Vert\psi\Vert_{\mathcal{H}^{p}_{\mathbb{F}}(t,T)}:=\big(\mathbb{E}\big[\big(\int_{t}^{T}|\psi_{s}|^{2}ds\big)^{\frac{p}{2}}\big]\big)^{\frac{1}{p}}<+\infty.$

\noindent $\bullet\ \mathcal{M}^{\infty}_{\mathbb{F}}(t,T)\ \text{is the set of all non-negative}\ \mathbb{F}\text{-progressively measurable}\ \text{processes}\ (\upsilon_{s})_{s\in[t,T]}\ \text{such that}$
\begin{equation*}
\Vert\upsilon\Vert_{\mathcal{M}_{\mathbb{F}}^{\infty}(t,T)}:=\sup\limits_{\tau\in \mathscr{T}[t,T]}\Big\Vert\mathbb{E}_{\tau}\Big[\int_{\tau}^{T}\upsilon_{s}\,ds\Big]\Big\Vert_{\infty}<+\infty,
\end{equation*}
where $\mathscr{T}[t,T]$ denotes the set of all $\mathbb{F}$-stopping times $\tau$ with values in $[t,T]$ and $\mathbb{E}_{\tau}[\cdot]$ denotes the conditional expectation given the $\sigma$-field $\mathcal{F}_{\tau}$.

\noindent $\bullet\ \mathcal{Z}^{2}_{\mathbb{F}}(t,T;\mathbb{R}^{n})\ \text{is the subset of}\ \mathcal{H}^{2}_{\mathbb{F}}(t,T;\mathbb{R}^{n})\ \text{such that}$
\begin{equation*}\Vert\upsilon\Vert_{\mathcal{Z}^{2}_{\mathbb{F}}(t,T)}:=\sup\limits_{\tau\in \mathscr{T}[t,T]}\Big\Vert\mathbb{E}_{\tau}\Big[\int_{\tau}^{T}|\upsilon_{s}|^{2}\,ds\Big]\Big\Vert_{\infty}^{\frac{1}{2}}<+\infty.
\end{equation*}

\noindent For simplicity, for any probability measure $\mathbb{Q}$ we denote by $\mathbb{E}^{\mathbb{Q}}[\cdot]$ the expectation under $\mathbb{Q}$, and for any stopping time $\tau$ we write $\mathbb{E}_{\tau}^{\mathbb{Q}}[\cdot]:=\mathbb{E}^{\mathbb{Q}}[\cdot\,|\,\mathcal{F}_{\tau}]$. Unless otherwise specified, we simply write $\mathbb{E}_{\tau}[\cdot]=\mathbb{E}^{\mathbb{P}}[\cdot\,|\,\mathcal{F}_{\tau}]$. Let $M=(M_{t})_{t\in[0,T]}$ be a uniformly integrable continuous martingale with $M_{0}=0$. For $p\ge 1$, define
\begin{equation*}
\Vert M\Vert_{BMO_{p}(\mathbb{P})}:=\sup_{\tau\in\mathscr{T}[0,T]}\Big\Vert\Big(\mathbb{E}_{\tau}\Big[\big(\langle M\rangle_{T}-\langle M\rangle_{\tau}\big)^{\frac{p}{2}}\Big]\Big)^{\frac{1}{p}}\Big\Vert_{\infty}.
\end{equation*}

\noindent We say that $M\in BMO_{p}(\mathbb{P})$ if $\Vert M\Vert_{BMO_{p}(\mathbb{P})}<+\infty$. It is well known that $BMO_{p}(\mathbb{P})$, equipped with the norm $\Vert\cdot\Vert_{BMO_{p}(\mathbb{P})}$, is a Banach space. In the sequel, we write $BMO(\mathbb{P})$ for $BMO_{2}(\mathbb{P})$. We denote by $\mathscr{E}(M)$ the Dol\'{e}ans--Dade exponential of a one-dimensional local martingale $M$, and by $\mathscr{E}(M)_{t}^{s}$ the Dol\'{e}ans--Dade exponential of the increment $M_{s}-M_{t}$, for $0\le t\le s\le T$. We also recall that the stochastic integral $Z\cdot W:=(\int_{0}^{t}Z_{s}\,dW_{s})_{t\in[0,T]}$ belongs to $BMO(\mathbb{P})$ if and only if $Z\in \mathcal{Z}_{\mathbb{F}}^{2}(0,T;\mathbb{R}^{d})$. In this case, $\Vert Z\cdot W\Vert_{BMO(\mathbb{P})}=\Vert Z\Vert_{\mathcal{Z}^{2}_{\mathbb{F}}(0,T)}.$

For $p\ge1$, we denote by $\mathcal{P}_{p}(\mathbb{R}^k)$ the set of all probability measures $\mu$ on $(\mathbb{R}^k,\mathcal{B}(\mathbb{R}^k))$ with finite $p$-th moment, namely, $\Vert\mu\Vert_{p}^{p}:=\int_{\mathbb{R}^{k}}|x|^{p}\,\mu(dx)<+\infty$, where $\mathcal{B}(\mathbb{R}^k)$ is the Borel $\sigma$-field on $\mathbb{R}^{k}$. The space $\mathcal{P}_{p}(\mathbb{R}^k)$ is endowed with the $p$-Wasserstein distance: For $\mu,\nu\in\mathcal{P}_{p}(\mathbb{R}^k),$
\begin{equation*} W_{p}(\mu,\nu):=\inf\Big\{\Big(\int_{\mathbb{R}^k\times\mathbb{R}^{k}}|x-y|^{p}\,\pi(dxdy)\Big)^{\frac{1}{p}},\ \pi\in\mathcal{P}_{p}(\mathbb{R}^{2k})\ \text{with marginals}\ \mu\ \text{and}\ \nu\Big\}.
\end{equation*}

\noindent Given $u>0$ and $0\le t_{1}\le t_{2}\le T$, we denote by $\mathcal{E}^{\infty}_{u}(t_{1},t_{2})$ the set of all nonnegative real-valued $\mathbb{F}$-progressively measurable processes $\phi=(\phi_{t})_{t\in[t_{1},t_{2}]}$ such that
\begin{equation*}
\Vert \phi\Vert_{\mathcal{E}^{\infty}_{u}(t_{1},t_{2})}:=\frac{1}{u}\ln\bigg(\sup\limits_{\tau\in\mathscr{T}[t_{1},t_{2}]}\Big\Vert\mathbb{E}_{\tau}\Big[\exp\Big(u\int_{\tau}^{t_{2}}\phi_{s}\,ds\Big)\Big]\Big\Vert_{\infty}\bigg)<+\infty.
\end{equation*}

\noindent Throughout the paper, we also fix a deterministic nondecreasing continuous function $\psi:[0,+\infty)\to[0,+\infty)$, non-negative constants $\lambda,L,\rho,\kappa$, and parameters $0\le\alpha<1$ and $0<\widetilde{\gamma}\le\gamma$. We further fix non-negative real-valued $\mathbb{F}$-progressively measurable processes satisfying
\begin{equation*}
\eta\in\mathcal{M}^{\infty}_{\mathbb{F}}(0,T),\qquad \zeta\in\mathcal{L}^{\infty}_{\mathbb{F}}(0,T),\qquad \theta\in\mathcal{Z}^{2}_{\mathbb{F}}(0,T;\mathbb{R}_{+}),\qquad \Lambda\in\mathcal{E}^{\infty}_{q\gamma}(0,T),
\end{equation*}
for some $q>1$. Whenever a result is stated uniformly in $\kappa$, all other structural constants, functions, and coefficient processes are kept fixed as $\kappa$ varies over the specified range.

For $y\in\mathbb{R}^{n}$ and $z\in\mathbb{R}^{n\times d}$, we denote by $y^{i}$ and $z^{i}$ the $i$-th component of $y$ and the $i$-th row of $z$, respectively. For $\mu\in\mathcal{P}_{2}(\mathbb{R}^{n+n\times d})$, let $\mu_{1}$ and $\mu_{2}$ denote its marginals on $\mathbb{R}^{n}$ and $\mathbb{R}^{n\times d}$, respectively. For $1\le i\le n$, we denote by $\mu_{1}^{i}$ and $\mu_{2}^{i}$ the images of $\mu_{1}$ and $\mu_{2}$ under the projections $x\mapsto x^{i}$ and $v\mapsto v^{i}$, respectively.

For $\mu\in\mathcal{P}_{2}(\mathbb{R}^{n+n\times d})$ and $1\le i\le n$, define
\begin{equation*}
\begin{aligned}
m(\mu)&:=\int_{\mathbb{R}^{n}}x\,\mu_{1}(dx),\qquad m_{i}(\mu):=\big(m(\mu)\big)^{i}=\int_{\mathbb{R}}x\,\mu_{1}^{i}(dx),\\
r(\mu)&:=W_{2}(\mu_{2},\delta_{0})=\Big(\int_{\mathbb{R}^{n\times d}}|v|^{2}\,\mu_{2}(dv)\Big)^{\frac{1}{2}},\qquad r_{i}(\mu):=W_{2}(\mu_{2}^{i},\delta_{0}).
\end{aligned}
\end{equation*}
For $y\in\mathbb{R}^{n}$ and $\mu\in\mathcal{P}_{2}(\mathbb{R}^{n+n\times d})$, we also set $\mathfrak{v}(y,\mu):=|y|\vee W_{2}(\mu_{1},\delta_{0})$.

For all $\mu,\bar\mu\in\mathcal{P}_{2}(\mathbb{R}^{n+n\times d})$ and $1\le i\le n$, we have
\begin{equation*}\label{eq 2.1}\tag{2.1}
\begin{aligned}
|m_{i}(\mu)|&\le|m(\mu)|\le W_{2}(\mu_{1},\delta_{0}),\qquad |m_{i}(\mu)-m_{i}(\bar\mu)|\le|m(\mu)-m(\bar\mu)|\le W_{2}(\mu_{1},\bar\mu_{1}),\\
r_{i}(\mu)&\le r(\mu),\qquad |r(\mu)-r(\bar\mu)|\vee|r_{i}(\mu)-r_{i}(\bar\mu)|\le W_{2}(\mu_{2},\bar\mu_{2}).
\end{aligned}
\end{equation*}
Moreover, for all $y,\bar y\in\mathbb{R}^{n}$ and $\mu,\bar\mu\in\mathcal{P}_{2}(\mathbb{R}^{n+n\times d})$,
\begin{equation*}\label{eq 2.2}\tag{2.2}
|\mathfrak{v}(y,\mu)-\mathfrak{v}(\bar y,\bar\mu)|\le|y-\bar y|+W_{2}(\mu_{1},\bar\mu_{1}).
\end{equation*}
We shall also use the following inequality: for $1<\beta\le2$ and any $x,\bar x$ in the same Euclidean space,
\begin{equation*}\label{eq 2.3}\tag{2.3}
\big||x|^{\beta}-|\bar x|^{\beta}\big|\le\beta\big(|x|^{\beta-1}+|\bar x|^{\beta-1}\big)|x-\bar x|.
\end{equation*}

\begin{remark}\label{re 2.1}
The following elementary properties will be used repeatedly. Let $0\le t_{1}\le t_{2}\le T$.\vspace{0.5em}

\noindent\settowidth{\hangindent}{(i)\ (a)\ }%
(i)\ (a)\ Let $\Pi$ be a real-valued $\mathbb{F}$-progressively measurable process on $[t_{1},t_{2}]$. Then $\Pi\in\mathcal{Z}^{2}_{\mathbb{F}}(t_{1},t_{2};\mathbb{R})$ if and only if $(\Pi)^{2}\in \mathcal{M}^{\infty}_{\mathbb{F}}(t_{1},t_{2})$. In this case, $\Vert\Pi\Vert_{\mathcal{Z}^{2}_{\mathbb{F}}(t_{1},t_{2})}^{2}=\Vert(\Pi)^{2}\Vert_{\mathcal{M}_{\mathbb{F}}^{\infty}(t_{1},t_{2})}$.

\noindent \hspace{1.4em}(b)\ If $\Pi\in\mathcal{L}^{\infty}_{\mathbb{F}}(t_{1},t_{2})$, then $\Pi\in\mathcal{E}^{\infty}_{u}(t_{1},t_{2})$ for all $u>0$, and $\Vert \Pi\Vert_{\mathcal{E}^{\infty}_{u}(t_{1},t_{2})}\le \Vert\Pi\Vert_{\mathcal{L}^{\infty}_{\mathbb{F}}(t_{1},t_{2})}$.

\noindent \hspace{1.4em}(c)\ If $\Pi\in\mathcal{E}^{\infty}_{u}(t_{1},t_{2})$, then $\Pi\in \mathcal{M}^{\infty}_{\mathbb{F}}(t_{1},t_{2})$, and $\Vert\Pi\Vert_{\mathcal{M}_{\mathbb{F}}^{\infty}(t_{1},t_{2})}\le \Vert \Pi\Vert_{\mathcal{E}^{\infty}_{u}(t_{1},t_{2})}$.

\noindent \hspace{1.4em}(d)\ If $\Pi\in\mathcal{M}^{\infty}_{\mathbb{F}}(t_{1},t_{2})$, then $\Pi\in\mathcal{E}^{\infty}_{u}(t_{1},t_{2})$ for every $u>0$ satisfying $u\Vert\Pi\Vert_{\mathcal{M}^{\infty}_{\mathbb{F}}(t_{1},t_{2})}<1$.

\noindent \hspace{1.4em}(e)\ $\mathcal{E}^{\infty}_{u}(0,T)\subset\mathcal{E}^{\infty}_{u}(t_{1},t_{2})$, and $\mathcal{E}^{\infty}_{u^{\ast}}(t_{1},t_{2})\subset\mathcal{E}^{\infty}_{u}(t_{1},t_{2})$, for all $0<u<u^{\ast}$.\vspace{0.5em}

\noindent(ii)\ If $\Pi^{1}\in\mathcal{L}^{\infty}_{\mathbb{F}}(t_{1},t_{2})$ and $\Pi^{2}\in \mathcal{E}^{\infty}_{u}(t_{1},t_{2})$ for some $u>0$, then $\Pi:=\Pi^{1}+\Pi^{2}\in\mathcal{E}^{\infty}_{u}(t_{1},t_{2})$, and
\begin{equation*}
\Vert \Pi\Vert_{\mathcal{E}^{\infty}_{u}(t_{1},t_{2})}\le \Vert\Pi^{1}\Vert_{\mathcal{L}^{\infty}_{\mathbb{F}}(t_{1},t_{2})}+\Vert \Pi^{2}\Vert_{\mathcal{E}^{\infty}_{u}(t_{1},t_{2})}.
\end{equation*}

\noindent(iii)\ If $\Pi^{1}\in \mathcal{E}^{\infty}_{pu}(t_{1},t_{2})$ and $\Pi^{2}\in \mathcal{E}^{\infty}_{qu}(t_{1},t_{2})$ with $p,q>1$ and $\frac{1}{p}+\frac{1}{q}=1$, then $\Pi:=\Pi^{1}+\Pi^{2}\in\mathcal{E}^{\infty}_{u}(t_{1},t_{2})$, and
\begin{equation*}
\Vert \Pi\Vert_{\mathcal{E}^{\infty}_{u}(t_{1},t_{2})}\le \Vert \Pi^{1}\Vert_{\mathcal{E}^{\infty}_{pu}(t_{1},t_{2})}+\Vert \Pi^{2}\Vert_{\mathcal{E}^{\infty}_{qu}(t_{1},t_{2})}.
\end{equation*}
\end{remark}

We now introduce the notions of adapted and bounded adapted solutions to the mean-field BSDE \eqref{eq 1.2}.

\begin{definition}
An adapted solution to the mean-field BSDE \eqref{eq 1.2} is a pair of processes $(Y,Z)\in\mathcal{S}^{2}_{\mathbb{F}}(0,T;\mathbb{R}^{n})\times\mathcal{H}^{2}_{\mathbb{F}}(0,T;\mathbb{R}^{n\times d})$ such that $\int_{0}^{T}\big|f\big(s,Y_{s},Z_{s},\mathbb{P}_{(Y_{s},Z_{s})}\big)\big|\,ds<+\infty$, $\mathbb{P}\text{-}a.s.$, and \eqref{eq 1.2} holds $\mathbb{P}\text{-}a.s.$ simultaneously for all $t\in[0,T]$. A bounded adapted solution is an adapted solution $(Y,Z)$ such that $(Y,Z)\in\mathcal{S}^{\infty}_{\mathbb{F}}(0,T;\mathbb{R}^{n})\times\mathcal{Z}^{2}_{\mathbb{F}}(0,T;\mathbb{R}^{n\times d})$.
\end{definition}

We next recall several useful properties of BMO martingales that will be used later. For more details, we refer the reader to Kazamaki \cite{K94} and the references therein.

\begin{lemma}\label{le 2.3} (John--Nirenberg inequality) Let $M\in BMO(\mathbb{P})$ satisfy $\Vert M\Vert_{BMO(\mathbb{P})}<1$. Then, for every stopping time $\tau\in \mathscr{T}[0,T]$,
\begin{equation*}
\mathbb{E}_{\tau}\big[\exp\big\{\langle M\rangle_{T}-\langle M\rangle_{\tau}\big\}\big]\le \big(1-\Vert M\Vert^{2}_{BMO(\mathbb{P})}\big)^{-1},\quad \mathbb{P}\text{-}a.s.
\end{equation*}
\end{lemma}

\begin{lemma}\label{le 2.4} For every $p\in[1,+\infty)$, there exists a constant $L_{p}>0$, depending only on $p$, such that for every $M\in BMO(\mathbb{P})$,
\begin{equation*}
\Vert M\Vert_{BMO_{p}(\mathbb{P})}\le L_{p}\Vert M\Vert_{BMO(\mathbb{P})}.
\end{equation*}
\end{lemma}

\begin{lemma}\label{le 2.5} (Energy inequality) If $M\in BMO(\mathbb{P})$, then, for every integer $n\ge1$ and every stopping time $\tau\in\mathscr{T}[0,T]$,
\begin{equation*}
\mathbb{E}_{\tau}\big[\big(\langle M\rangle_{T}-\langle M\rangle_{\tau}\big)^{n}\big]\le n!\Vert M\Vert^{2n}_{BMO(\mathbb{P})},\quad \mathbb{P}\text{-}a.s.
\end{equation*}
\end{lemma}

\begin{lemma}\label{le 2.6} (Stability under Girsanov transformations) For every $K>0$, there exist constants $c_{1}>0$ and $c_{2}>0$, depending only on $K$, such that for every $M\in BMO(\mathbb{P})$ and every one-dimensional $N\in BMO(\mathbb{P})$ satisfying $\Vert N \Vert_{BMO(\mathbb{P})}\le K$,
\begin{equation*}
c_{1}\Vert M\Vert_{BMO(\mathbb{P})}\le \Vert \widetilde{M}\Vert_{BMO(\widetilde{\mathbb{P}})}\le c_{2}\Vert M\Vert_{BMO(\mathbb{P})},
\end{equation*}
where $\widetilde{M}:=M-\langle M,N\rangle$ and $d\widetilde{\mathbb{P}}:=\mathscr{E}(N)_{0}^{T}d\mathbb{P}$.
\end{lemma}

\begin{lemma}\label{le 2.7} (Reverse H\"{o}lder inequality) Let $p\in (1,+\infty)$, and define $\Phi(p):=\sqrt{1+\frac{1}{p^{2}}\ln\frac{2p-1}{2(p-1)}}-1$. If $M\in BMO(\mathbb{P})$ satisfies $\Vert M\Vert_{BMO(\mathbb{P})}<\Phi(p)$, then, for every stopping time $\tau\in \mathscr{T}[0,T]$, the stochastic exponential $\mathscr{E}(M)$ satisfies the reverse H\"{o}lder inequality
\begin{equation*}
\mathbb{E}_{\tau}\big[(\mathscr{E}(M)_{\tau}^{T})^{p}\big]
\le K\big(p,\Vert M\Vert_{BMO(\mathbb{P})}\big),\quad \mathbb{P}\text{-}a.s.,
\end{equation*}
where $K(p,b):=2\big(1-\frac{2p-2}{2p-1}\exp\big\{p^{2}(b^{2}+2b)\big\}\big)^{-1}.$
\end{lemma}

\section{Local solvability with a bounded terminal value}
In this section, we establish the existence and the uniqueness of local solutions to the mean-field BSDE \eqref{eq 1.2}, whose generator has interactively quadratic growth and whose terminal condition is bounded. For convenience, we rewrite \eqref{eq 1.2} as
\begin{equation}\label{eq 3.1}\tag{3.1}
Y_{t}=\xi+\int_{t}^{T}f(s,Y_{s},Z_{s},\mathbb{P}_{(Y_{s},Z_{s})})\,ds-\int_{t}^{T}Z_{s}\,dW_s,\quad t\in[0,T].
\end{equation}
Equivalently, for every $1\le i\le n$,
\begin{equation}\label{eq 3.2}\tag{3.2}
Y_{t}^{i}=\xi^{i}+\int_{t}^{T}f^{i}(s,Y_{s},Z_{s},\mathbb{P}_{(Y_{s},Z_{s})})\,ds-\int_{t}^{T}Z_{s}^{i}\,dW_s,\quad t\in[0,T].
\end{equation}
Here $\xi\in L^{\infty}_{\mathcal{F}_{T}}(\Omega;\mathbb{R}^{n})$, and the generator $f=f(\omega,t,y,z,\mu):\Omega\times[0,T]\times\mathbb{R}^{n}\times\mathbb{R}^{n\times d}\times\mathcal{P}_{2}(\mathbb{R}^{n+n\times d})\rightarrow\mathbb{R}^{n}$ is $\mathbb{F}$-progressively measurable for every fixed $(y,z,\mu)\in\mathbb{R}^{n}\times\mathbb{R}^{n\times d}\times\mathcal{P}_{2}(\mathbb{R}^{n+n\times d})$. For notational convenience, for $1\le i\le n$, $p\in\mathbb{R}^{n}$, and $u\in\mathbb{R}$, we denote by $p(u;i)\in\mathbb{R}^{n}$ the vector obtained from $p$ by replacing its $i$-th component with $u$ and leaving all other components unchanged. Likewise, for $1\le i\le n$, $Q\in\mathbb{R}^{n\times d}$, and $v\in\mathbb{R}^{d}$, we denote by $Q(v;i)\in\mathbb{R}^{n\times d}$ the matrix obtained from $Q$ by replacing its $i$-th row with $v$ and leaving all other rows unchanged. For every $1\le i\le n$, we define the sign-flip operators on $\mathbb{R}^{n}$ and $\mathbb{R}^{n\times d}$ by
\begin{equation*}
\begin{aligned}
\mathcal{S}_{i}^{y}(y):=(y^{1},\cdots,y^{i-1},-y^{i},y^{i+1},\cdots,y^{n})^{\mathsf{T}},\quad y\in\mathbb{R}^{n}\qquad \text{and}\qquad \mathcal{S}_{i}^{z}(z):=z(-z^{i};i),\quad z\in\mathbb{R}^{n\times d}.
\end{aligned}
\end{equation*}
We also define $\mathcal{S}_{i}:\mathbb{R}^{n}\times\mathbb{R}^{n\times d}\to \mathbb{R}^{n}\times\mathbb{R}^{n\times d}$ by $\mathcal{S}_{i}(y,z):=\big(\mathcal{S}_{i}^{y}(y),\mathcal{S}_{i}^{z}(z)\big)$. For $\mu\in\mathcal{P}_{2}\big(\mathbb{R}^{n+n\times d}\big)$, we write $\mathcal{S}_{i\sharp}\mu:=\mu\circ \mathcal{S}_{i}^{-1}$ for the pushforward of $\mu$ under $\mathcal{S}_{i}$.

We impose the following assumptions.

\medskip
\noindent\textbf{(A1)} For every $1\le i\le n$, one of the following three alternatives holds.

\smallskip
\noindent (i) Let $g(t,y,z,\mu)$ be either $f^{i}(t,y,z,\mu)$ or $-f^{i}(t,\mathcal{S}_{i}^{y}(y),\mathcal{S}_{i}^{z}(z),\mathcal{S}_{i\sharp}\mu)$. Then, for $d\mathbb{P}\times dt\text{-}a.e.$ $(\omega,t)\in\Omega\times[0,T]$, and for all $y\in\mathbb{R}^{n}$, $z\in\mathbb{R}^{n\times d}$, and $\mu\in\mathcal{P}_{2}(\mathbb{R}^{n+n\times d})$,
\begin{equation*}
\begin{aligned}
&\frac{\widetilde{\gamma}}{2}|z^{i}|^{2}-\eta_{t}-\psi\big(|y|\vee W_{2}(\mu_{1},\delta_{0})\big)-\sum\limits_{j=i+1}^{n}\big(\rho|z^{j}|^{1+\alpha}+\kappa|z^{j}|^{2}\big)\\
&\hspace{2em}-\big(\rho W_{2}(\mu_{2},\delta_{0})^{1+\alpha}+\kappa W_{2}(\mu_{2},\delta_{0})^{2}\big)-\lambda\sum\limits_{j=1}^{i-1}|z^{j}|^{2}\\
&\hspace{-1em}\le g(t,y,z,\mu)\le \Lambda_{t}+\psi\big(|y|\vee W_{2}(\mu_{1},\delta_{0})\big)+\sum\limits_{j\neq i}\big(\rho|z^{j}|^{1+\alpha}+\kappa|z^{j}|^{2}\big)\\
&\hspace{8em}+\big(\rho W_{2}(\mu_{2},\delta_{0})^{1+\alpha}+\kappa W_{2}(\mu_{2},\delta_{0})^{2}\big)+\frac{\gamma}{2}|z^{i}|^{2}.
\end{aligned}
\end{equation*}

\smallskip
\noindent (ii) For $d\mathbb{P}\times dt\text{-}a.e.$ $(\omega,t)\in\Omega\times[0,T]$, and for all $y\in \mathbb{R}^{n},$ $z\in \mathbb{R}^{n\times d},$ and $\mu\in \mathcal{P}_{2}(\mathbb{R}^{n+n\times d}),$
\begin{equation*}
\begin{aligned}
|f^{i}(t,y,z,\mu)|\le \zeta_{t}+\psi\big(|y|\vee W_{2}(\mu_{1},\delta_{0})\big)+\frac{\gamma}{2}|z^{i}|^{2}+\Xi^{i}(t,y,z,\mu)|z^{i}|+\rho W_{2}(\mu_{2},\delta_{0})^{1+\alpha},\\
\end{aligned}
\end{equation*}
where
\begin{equation*}
\begin{aligned}
\Xi^{i}(t,y,z,\mu)&:=\theta_{t}+\psi\big(|y|\vee W_{2}(\mu_{1},\delta_{0})\big)+\lambda\sum\limits_{j=1}^{i-1}|z^{j}|\\
&\hspace{2em}+\sum\limits_{j=i+1}^{n}\big(\rho|z^{j}|^{\alpha}+\kappa|z^{j}|\big)+\rho W_{2}(\mu_{2},\delta_{0})^{\alpha}+\kappa W_{2}(\mu_{2},\delta_{0}).
\end{aligned}
\end{equation*}

\smallskip
\noindent (iii) For $d\mathbb{P}\times dt\text{-}a.e.$ $(\omega,t)\in\Omega\times[0,T]$, and for all $y\in \mathbb{R}^{n},$ $z\in \mathbb{R}^{n\times d},$ and $\mu\in \mathcal{P}_{2}(\mathbb{R}^{n+n\times d}),$
\begin{equation*}
\begin{aligned}
|f^{i}(t,y,z,\mu)|&\le \eta_{t}+\psi\big(|y|\vee W_{2}(\mu_{1},\delta_{0})\big)+\rho|z^{i}|\\
&\hspace{2em}+\sum\limits_{j\neq i}\big(\rho|z^{j}|^{1+\alpha}+\kappa|z^{j}|^{2}\big)+\big(\rho W_{2}(\mu_{2},\delta_{0})^{1+\alpha}+\kappa W_{2}(\mu_{2},\delta_{0})^{2}\big).
\end{aligned}
\end{equation*}

\noindent\textbf{(A2)} For every $1\le i\le n$, for $d\mathbb{P}\times dt\text{-}a.e.$ $(\omega,t)\in\Omega\times[0,T]$, and for all $y,\bar y\in\mathbb{R}^{n}$, $z,\bar z\in\mathbb{R}^{n\times d}$, and $\mu,\bar\mu\in\mathcal{P}_{2}(\mathbb{R}^{n+n\times d})$,
\begin{equation*}
\begin{aligned}
&\hspace{2em}|f^{i}(t,y,z,\mu)-f^{i}(t,\bar y,\bar z,\bar\mu)|\\
&\le\psi\big(\mathfrak{u}(y,\bar y,\mu,\bar\mu)\big)\bigg\{\Theta_{t,1+\alpha}(z,\bar z,\mu,\bar\mu)\Big(|y-\bar y|+W_{2}(\mu_{1},\bar\mu_{1})\Big)+\Theta_{t,1}(z,\bar z,\mu,\bar\mu)\sum\limits_{j=1}^{i}|z^{j}-\bar z^{j}|\\
&\hspace{9em}+\Big(\Theta_{t,\alpha}(z,\bar z,\mu,\bar\mu)+\kappa \Theta_{t,1}(z,\bar z,\mu,\bar\mu)\Big)\Big(\sum\limits_{j=i+1}^{n}|z^{j}-\bar z^{j}|+W_{2}(\mu_{2},\bar\mu_{2})\Big)\bigg\},
\end{aligned}
\end{equation*}
where
\begin{equation*}
\mathfrak{u}(y,\bar y,\mu,\bar\mu):=\mathfrak{v}(y,\mu)\vee\mathfrak{v}(\bar y,\bar\mu)=|y|\vee|\bar y|\vee W_{2}(\mu_{1},\delta_{0})\vee W_{2}(\bar\mu_{1},\delta_{0}),
\end{equation*}
and, for $\beta\in\{\alpha,1,1+\alpha\}$,
\begin{equation*}
\Theta_{t,\beta}(z,\bar z,\mu,\bar\mu):=|\theta_{t}|^{\beta}+|z|^{\beta}+|\bar z|^{\beta}+W_{2}(\mu_{2},\delta_{0})^{\beta}+W_{2}(\bar\mu_{2},\delta_{0})^{\beta}.
\end{equation*}


\begin{remark}\label{re 3.1}
The sign choice in \textbf{(A1)(i)} is immaterial. Indeed, whenever the negative-sign alternative in \textbf{(A1)(i)} is imposed on a component $f^{i}$, a fixed componentwise sign transformation reduces the problem to the case where \textbf{(A1)(i)} is formulated directly in terms of the transformed generator.

More precisely, let $\mathcal{I}^{(-)}\subset\{1,\dots,n\}$ be the set of indices $i$ for which the negative-sign alternative in \textbf{(A1)(i)} is used, and set $\mathcal{I}^{(+)}:=\{1,\dots,n\}\setminus\mathcal{I}^{(-)}$. Define $\chi=(\chi_{1},\dots,\chi_{n})\in\{-1,1\}^{n}$ by $\chi_{j}=1$ for $j\in\mathcal{I}^{(+)}$ and $\chi_{j}=-1$ for $j\in\mathcal{I}^{(-)}$. For $y\in\mathbb{R}^{n}$ and $z\in\mathbb{R}^{n\times d}$, set $\big(\mathcal{R}_{\chi}^{y}(y)\big)^{j}:=\chi_{j}y^{j}$ and $\big(\mathcal{R}_{\chi}^{z}(z)\big)^{j}:=\chi_{j}z^{j}$ for $1\le j\le n$, and write $\mathcal{R}_{\chi}(y,z):=\big(\mathcal{R}_{\chi}^{y}(y),\mathcal{R}_{\chi}^{z}(z)\big)$. For $\mu\in\mathcal{P}_{2}\big(\mathbb{R}^{n+n\times d}\big)$, let $\mathcal{R}_{\chi\sharp}\mu:=\mu\circ\mathcal{R}_{\chi}^{-1}$. We also define $\overline{\xi}:=\mathcal{R}_{\chi}^{y}(\xi)$ and
\begin{equation*}
\overline{f}^{j}(t,y,z,\mu):=\chi_{j}f^{j}\big(t,\mathcal{R}_{\chi}^{y}(y),\mathcal{R}_{\chi}^{z}(z),\mathcal{R}_{\chi\sharp}\mu\big),\quad 1\le j\le n.
\end{equation*}
Then $(Y,Z)$ solves \eqref{eq 3.1} if and only if $\big(\overline{Y},\overline{Z}\big):=\big(\mathcal{R}_{\chi}^{y}(Y),\mathcal{R}_{\chi}^{z}(Z)\big)$ solves
\begin{equation*}
\overline{Y}_{t}=\overline{\xi}+\int_{t}^{T}\overline{f}\big(s,\overline{Y}_{s},\overline{Z}_{s},\mathbb{P}_{(\overline{Y}_{s},\overline{Z}_{s})}\big)\,ds-\int_{t}^{T}\overline{Z}_{s}\,dW_{s},\quad t\in[0,T].
\end{equation*}
Moreover, for each $s\in[0,T]$, we have $\mathbb{P}_{(\overline{Y}_{s},\overline{Z}_{s})} = \mathcal{R}_{\chi\sharp}\mathbb{P}_{(Y_{s},Z_{s})}$. Since $\mathcal{R}_{\chi}$ is an involutive isometry on $\mathbb{R}^{n}\times\mathbb{R}^{n\times d}$, it preserves all absolute-value terms and Wasserstein distances appearing in \textbf{(A1)}--\textbf{(A2)}. Hence the transformed equation satisfies the same structural assumptions, with the same constants, as the original one. Therefore, without loss of generality, whenever \textbf{(A1)(i)} is used, we may assume that it is written in the direct form $g(t,y,z,\mu)=f^{i}(t,y,z,\mu)$.
\end{remark}

\begin{lemma}\label{le 3.2} Let $q>1$, $u>0$, $\kappa\ge0$, $1\le i\le n$, and $\overline{T}\in[0,T]$ be fixed, and set $p:=\frac{q}{q-1}$. Let $Q,\overline{Q}\in\mathcal{Z}^{2}_{\mathbb{F}}(\overline{T},T;\mathbb{R}^{n\times d})$, and assume that
\begin{equation*}\label{eq 3.3}\tag{3.3}
\begin{aligned}
2(n+1)(pu\vee 1)\kappa\Big(\sum\limits_{j=1}^{i-1}\Vert Q^{j}\Vert^{2}_{\mathcal{Z}^{2}_{\mathbb{F}}(\overline{T},T)}+\Vert \overline{Q}\Vert^{2}_{\mathcal{Z}^{2}_{\mathbb{F}}(\overline{T},T)}\Big)\le1.
\end{aligned}
\end{equation*}

\noindent (i)\ Let $\bar{\alpha}\in[0,1)$ and $\Gamma\in\mathcal{E}^{\infty}_{qu}(\overline{T},T)$, and define $\Pi=(\Pi_{s})_{s\in[\overline{T},T]}$ by
\begin{equation*}\label{eq 3.4}\tag{3.4}
\begin{aligned}
\Pi_{s}:=\Gamma_{s}+\sum\limits_{j=1}^{i-1}\big(\rho|Q_{s}^{j}|^{1+\bar{\alpha}}+\kappa|Q_{s}^{j}|^{2}\big)+\sum\limits_{j=i+1}^{n}\big(\rho|\overline{Q}_{s}^{j}|^{1+\bar{\alpha}}+\kappa|\overline{Q}_{s}^{j}|^{2}\big)+\big(\rho\Vert \overline{Q}_{s}\Vert_{L^{2}(\Omega)}^{1+\alpha}+\kappa \Vert \overline{Q}_{s}\Vert_{L^{2}(\Omega)}^{2}\big).
\end{aligned}
\end{equation*}

\noindent Then $\Pi\in\mathcal{E}^{\infty}_{u}(\overline{T},T)$, and for every $t\in[\overline{T},T]$,
\begin{equation*}\label{eq 3.5}\tag{3.5}
\begin{aligned}
\Vert \Pi\Vert_{\mathcal{E}^{\infty}_{u}(t,T)}&\le \Vert \Gamma\Vert_{\mathcal{E}^{\infty}_{qu}(t,T)}+\frac{\ln 2}{pu}+K_{n,\bar{\alpha},\rho,u,q}\sum\limits_{j=1}^{i-1}\Vert Q^{j}\Vert^{2\frac{1+\bar{\alpha}}{1-\bar{\alpha}}}_{\mathcal{Z}^{2}_{\mathbb{F}}(t,T)}(T-t)\\
&\hspace{2em}+K_{n,\bar{\alpha},\rho,u,q}\sum\limits_{j=i+1}^{n}\Vert \overline{Q}^{j}\Vert^{2\frac{1+\bar{\alpha}}{1-\bar{\alpha}}}_{\mathcal{Z}^{2}_{\mathbb{F}}(t,T)}(T-t)+\rho \Vert \overline{Q} \Vert_{\mathcal{Z}^{2}_{\mathbb{F}}(t,T)}^{1+\alpha}(T-t)^{\frac{1-\alpha}{2}},
\end{aligned}
\end{equation*}
where
\begin{equation*}\label{eq 3.6}\tag{3.6}
\begin{aligned}
K_{n,\bar{\alpha},\rho,u,q}:=\frac{\rho(1-\bar{\alpha})}{2}\Big(\frac{\rho uq(n+1)(1+\bar{\alpha})}{q-1}\Big)^{\frac{1+\bar{\alpha}}{1-\bar{\alpha}}}.
\end{aligned}
\end{equation*}


\noindent (ii)\ Let $\Gamma\in\mathcal{M}^{\infty}_{\mathbb{F}}(\overline{T},T)$ and define $\Pi=(\Pi_{s})_{s\in[\overline{T},T]}$ by
\begin{equation*}\label{eq 3.7}\tag{3.7}
\begin{aligned}
&\Pi_{s}:=\Gamma_{s}+\lambda\sum\limits_{j=1}^{i-1}|Q_{s}^{j}|^{2}+\sum\limits_{j=i+1}^{n}\big(\rho|\overline{Q}_{s}^{j}|^{1+\alpha}+\kappa|\overline{Q}_{s}^{j}|^{2}\big)+\big(\rho\Vert \overline{Q}_{s}\Vert_{L^{2}(\Omega)}^{1+\alpha}+\kappa \Vert \overline{Q}_{s}\Vert_{L^{2}(\Omega)}^{2}\big).
\end{aligned}
\end{equation*}
\noindent Then $\Pi\in\mathcal{M}^{\infty}_{\mathbb{F}}(\overline{T},T)$, and for every $t\in[\overline{T},T]$,
\begin{equation*}\label{eq 3.8}\tag{3.8}
\begin{aligned}
\Vert \Pi\Vert_{\mathcal{M}^{\infty}_{\mathbb{F}}(t,T)}\le 1+\Vert \Gamma \Vert_{\mathcal{M}^{\infty}_{\mathbb{F}}(t,T)}+\lambda\sum\limits_{j=1}^{i-1}\Vert Q^{j}\Vert^{2}_{\mathcal{Z}^{2}_{\mathbb{F}}(t,T)}+n\rho\Vert \overline{Q}\Vert^{1+\alpha}_{\mathcal{Z}^{2}_{\mathbb{F}}(t,T)}(T-t)^{\frac{1-\alpha}{2}}.
\end{aligned}
\end{equation*}

\noindent (iii)\ Let $\Gamma\in\mathcal{M}^{\infty}_{\mathbb{F}}(\overline{T},T)$ and define $\Pi=(\Pi_{s})_{s\in[\overline{T},T]}$ by
\begin{equation*}\label{eq 3.9}\tag{3.9}
\begin{aligned}
\Pi_{s}:=\Gamma_{s}+\sum\limits_{j=1}^{i-1}\big(\rho|Q_{s}^{j}|^{1+\alpha}+\kappa|Q_{s}^{j}|^{2}\big)+\sum\limits_{j=i+1}^{n}\big(\rho|\overline{Q}_{s}^{j}|^{1+\alpha}+\kappa|\overline{Q}_{s}^{j}|^{2}\big)+\rho\Vert \overline{Q}_{s}\Vert_{L^{2}(\Omega)}^{1+\alpha}+\kappa\Vert \overline{Q}_{s}\Vert_{L^{2}(\Omega)}^{2}.
\end{aligned}
\end{equation*}
\noindent Then $\Pi\in\mathcal{M}^{\infty}_{\mathbb{F}}(\overline{T},T)$, and for every $t\in[\overline{T},T]$,
\begin{equation*}\label{eq 3.10}\tag{3.10}
\begin{aligned}
\Vert \Pi\Vert_{\mathcal{M}^{\infty}_{\mathbb{F}}(t,T)}&\le 1+\Vert \Gamma \Vert_{\mathcal{M}^{\infty}_{\mathbb{F}}(t,T)}+\rho\sum\limits_{j=1}^{i-1}\Vert Q^{j}\Vert_{\mathcal{Z}^{2}_{\mathbb{F}}(t,T)}^{1+\alpha}(T-t)^{\frac{1-\alpha}{2}}\\
&\hspace{2em}+\rho\Big(\sum\limits_{j=i+1}^{n}\Vert \overline{Q}^{j}\Vert_{\mathcal{Z}^{2}_{\mathbb{F}}(t,T)}^{1+\alpha}+\Vert \overline{Q}\Vert_{\mathcal{Z}^{2}_{\mathbb{F}}(t,T)}^{1+\alpha}\Big)(T-t)^{\frac{1-\alpha}{2}}.
\end{aligned}
\end{equation*}

\end{lemma}

\begin{proof} (i) The estimate \eqref{eq 3.5} is immediate when $t=T$. Fix $t\in[\overline{T},T)$. Since $Q,\overline{Q}\in\mathcal{Z}^{2}_{\mathbb{F}}(\overline{T},T;\mathbb{R}^{n\times d})$, all norms below are finite. If $\Vert Q^{j}\Vert_{\mathcal{Z}^{2}_{\mathbb{F}}(t,T)}=0$ or $\Vert\overline{Q}^{j}\Vert_{\mathcal{Z}^{2}_{\mathbb{F}}(t,T)}=0$ for some $1\le j\le n$, then the corresponding process vanishes $d\mathbb{P}\times ds\text{-}a.e.$ on $\Omega\times[t,T]$, and its contribution to the estimates below can be omitted. Thus, it suffices to consider terms with strictly positive denominators. By Young's inequality, for $d\mathbb{P}\times ds\text{-}a.e.$ $(\omega,s)\in\Omega\times[t,T]$ and every $1\le j\le n$ for which the corresponding denominator is positive, we have
\begin{equation*}\label{eq 3.11}\tag{3.11}
\begin{aligned}
\rho |Q_{s}^{j}|^{1+\bar{\alpha}}\le \frac{q-1}{2q(n+1)u\Vert Q^{j}\Vert^{2}_{\mathcal{Z}^{2}_{\mathbb{F}}(t,T)}}|Q_{s}^{j}|^{2}+K_{n,\bar{\alpha},\rho,u,q}\Vert Q^{j}\Vert^{2\frac{1+\bar{\alpha}}{1-\bar{\alpha}}}_{\mathcal{Z}^{2}_{\mathbb{F}}(t,T)}
\end{aligned}
\end{equation*}
and
\begin{equation*}\label{eq 3.12}\tag{3.12}
\begin{aligned}
\rho |\overline{Q}_{s}^{j}|^{1+\bar{\alpha}}\le \frac{q-1}{2q(n+1)u\Vert \overline{Q}^{j}\Vert^{2}_{\mathcal{Z}^{2}_{\mathbb{F}}(t,T)}}|\overline{Q}_{s}^{j}|^{2}+K_{n,\bar{\alpha},\rho,u,q}\Vert \overline{Q}^{j}\Vert^{2\frac{1+\bar{\alpha}}{1-\bar{\alpha}}}_{\mathcal{Z}^{2}_{\mathbb{F}}(t,T)},
\end{aligned}
\end{equation*}
where
$K_{n,\bar{\alpha},\rho,u,q}$ is given by \eqref{eq 3.6}. Since $\frac{q-1}{q}=\frac{1}{p}$, it follows from \eqref{eq 3.4}, \eqref{eq 3.11}, and \eqref{eq 3.12} that
\begin{equation*}
\begin{aligned}
|\Pi_{s}|\le |\Gamma_{s}|+\Xi^{1,t}_{s}+\Xi^{2,t}_{s},\quad s\in[t,T],
\end{aligned}
\end{equation*}
where
\begin{equation*}
\begin{aligned}
&\Xi^{1,t}_{s}:=\sum\limits_{j=1}^{i-1}\frac{1}{2p(n+1)u\Vert Q^{j}\Vert^{2}_{\mathcal{Z}^{2}_{\mathbb{F}}(t,T)}}|Q_{s}^{j}|^{2}+\sum\limits_{j=i+1}^{n}\frac{1}{2p(n+1)u\Vert \overline{Q}^{j}\Vert^{2}_{\mathcal{Z}^{2}_{\mathbb{F}}(t,T)}}|\overline{Q}_{s}^{j}|^{2}\\
&\hspace{3em}+\kappa\Big(\sum\limits_{j=1}^{i-1}|Q_{s}^{j}|^{2}+|\overline{Q}_{s}|^{2}\Big)+\kappa\Vert \overline{Q}_{s}\Vert_{L^{2}(\Omega)}^{2},
\end{aligned}
\end{equation*}
and
\begin{equation*}
\begin{aligned}
\Xi^{2,t}_{s}:=K_{n,\bar{\alpha},\rho,u,q}\Big(\sum\limits_{j=1}^{i-1}\Vert Q^{j}\Vert^{2\frac{1+\bar{\alpha}}{1-\bar{\alpha}}}_{\mathcal{Z}^{2}_{\mathbb{F}}(t,T)}+\sum\limits_{j=i+1}^{n}\Vert \overline{Q}^{j}\Vert^{2\frac{1+\bar{\alpha}}{1-\bar{\alpha}}}_{\mathcal{Z}^{2}_{\mathbb{F}}(t,T)}\Big)+\rho\Vert \overline{Q}_{s}\Vert_{L^{2}(\Omega)}^{1+\alpha}.
\end{aligned}
\end{equation*}

\noindent We first estimate $\Xi^{1,t}$. For every $\tau\in\mathscr{T}[t,T]$, H\"{o}lder's inequality yields
\begin{equation*}
\begin{aligned}
\mathbb{E}_{\tau}\bigg[\exp\bigg\{pu\int_{\tau}^{T}\Xi^{1,t}_{s}\,ds\bigg\}\bigg]\le\ &\prod\limits_{j=1}^{i-1}\bigg(\mathbb{E}_{\tau}\bigg[\exp\bigg\{\frac{1}{2\Vert Q^{j}\Vert^{2}_{\mathcal{Z}^{2}_{\mathbb{F}}(t,T)}}\int_{\tau}^{T}|Q_{s}^{j}|^{2}\,ds\bigg\}\bigg]\bigg)^{\frac{1}{n+1}}\\
&\times\prod\limits_{j=i+1}^{n}\bigg(\mathbb{E}_{\tau}\bigg[\exp\bigg\{\frac{1}{2\Vert\overline{Q}^{j}\Vert^{2}_{\mathcal{Z}^{2}_{\mathbb{F}}(t,T)}}\int_{\tau}^{T}|\overline{Q}_{s}^{j}|^{2}\,ds\bigg\}\bigg]\bigg)^{\frac{1}{n+1}}\\
&\times\bigg(\mathbb{E}_{\tau}\bigg[\exp\bigg\{(n+1)pu\kappa\int_{\tau}^{T}\Big(\sum\limits_{j=1}^{i-1}|Q_{s}^{j}|^{2}+|\overline{Q}_{s}|^{2}\Big)\,ds\bigg\}\bigg]\bigg)^{\frac{1}{n+1}}\\
&\times\exp\bigg\{pu\kappa\int_{\tau}^{T}\Vert \overline{Q}_{s}\Vert_{L^{2}(\Omega)}^{2}\,ds\bigg\}.
\end{aligned}
\end{equation*}
Here the last factor can be taken outside the conditional expectation because $\int_{\tau}^{T}\Vert \overline{Q}_{s}\Vert_{L^{2}(\Omega)}^{2}\,ds$ is $\mathcal{F}_{\tau}$-measurable. The John--Nirenberg inequality shows that the products in the first two lines are bounded by $2^{\frac{i-1}{n+1}}$ and $2^{\frac{n-i}{n+1}}$, respectively. Moreover, from \eqref{eq 3.3},
\begin{equation*}
\begin{aligned}
(n+1)pu\kappa\bigg\Vert \sum\limits_{j=1}^{i-1}|Q^{j}|^{2}+|\overline{Q}|^{2}\bigg\Vert_{\mathcal{M}^{\infty}_{\mathbb{F}}(t,T)}
\le
(n+1)pu\kappa\Big(\sum\limits_{j=1}^{i-1}\Vert Q^{j}\Vert^{2}_{\mathcal{Z}^{2}_{\mathbb{F}}(t,T)}+\Vert \overline{Q}\Vert^{2}_{\mathcal{Z}^{2}_{\mathbb{F}}(t,T)}\Big)
\le \frac{1}{2},
\end{aligned}
\end{equation*}
and hence, applying the John--Nirenberg inequality to the third factor, we see that it is bounded by $2^{\frac{1}{n+1}}$. Finally, \eqref{eq 3.3} also implies
\begin{equation*}
\begin{aligned}
pu\kappa\int_{\tau}^{T}\Vert \overline{Q}_{s}\Vert_{L^{2}(\Omega)}^{2}\,ds\le pu\kappa\int_{t}^{T}\mathbb{E}\big[|\overline{Q}_{s}|^{2}\big]\,ds\le pu\kappa\Vert \overline{Q}\Vert^{2}_{\mathcal{Z}^{2}_{\mathbb{F}}(t,T)}\le\frac{1}{2(n+1)}<\frac{\ln 2}{n+1},
\end{aligned}
\end{equation*}
so the last factor is bounded by $2^{\frac{1}{n+1}}$. Combining these estimates, we get that, for every $\tau\in\mathscr{T}[t,T]$,
\begin{equation*}
\begin{aligned}
\mathbb{E}_{\tau}\bigg[\exp\bigg\{pu\int_{\tau}^{T}\Xi^{1,t}_{s}\,ds\bigg\}\bigg]\le 2.
\end{aligned}
\end{equation*}
Hence $\Xi^{1,t}\in\mathcal{E}^{\infty}_{pu}(t,T)$ and $\Vert\Xi^{1,t}\Vert_{\mathcal{E}^{\infty}_{pu}(t,T)}\le\frac{\ln 2}{pu}$. We next estimate $\Xi^{2,t}$. H\"{o}lder's inequality yields
\begin{equation*}
\begin{aligned}
\Vert\Xi^{2,t}\Vert_{\mathcal{L}^{\infty}_{\mathbb{F}}(t,T)}&\le K_{n,\bar{\alpha},\rho,u,q}\sum\limits_{j=1}^{i-1}\Vert Q^{j}\Vert^{2\frac{1+\bar{\alpha}}{1-\bar{\alpha}}}_{\mathcal{Z}^{2}_{\mathbb{F}}(t,T)}(T-t)\\
&\hspace{2em}+K_{n,\bar{\alpha},\rho,u,q}\sum\limits_{j=i+1}^{n}\Vert \overline{Q}^{j}\Vert^{2\frac{1+\bar{\alpha}}{1-\bar{\alpha}}}_{\mathcal{Z}^{2}_{\mathbb{F}}(t,T)}(T-t)
+\rho \Vert \overline{Q} \Vert_{\mathcal{Z}^{2}_{\mathbb{F}}(t,T)}^{1+\alpha}(T-t)^{\frac{1-\alpha}{2}}.
\end{aligned}
\end{equation*}

\noindent Combining this estimate with Remark \ref{re 2.1}(ii)--(iii), we conclude that
\begin{equation*}
\begin{aligned}
\Vert \Pi\Vert_{\mathcal{E}^{\infty}_{u}(t,T)}&\le \Vert \Gamma\Vert_{\mathcal{E}^{\infty}_{qu}(t,T)}+\frac{\ln 2}{pu}+K_{n,\bar{\alpha},\rho,u,q}\sum\limits_{j=1}^{i-1}\Vert Q^{j}\Vert^{2\frac{1+\bar{\alpha}}{1-\bar{\alpha}}}_{\mathcal{Z}^{2}_{\mathbb{F}}(t,T)}(T-t)\\
&\hspace{2em}+K_{n,\bar{\alpha},\rho,u,q}\sum\limits_{j=i+1}^{n}\Vert \overline{Q}^{j}\Vert^{2\frac{1+\bar{\alpha}}{1-\bar{\alpha}}}_{\mathcal{Z}^{2}_{\mathbb{F}}(t,T)}(T-t)+\rho \Vert \overline{Q} \Vert_{\mathcal{Z}^{2}_{\mathbb{F}}(t,T)}^{1+\alpha}(T-t)^{\frac{1-\alpha}{2}}.
\end{aligned}
\end{equation*}

\noindent (ii) Let $t\in[\overline{T},T]$ and $\tau\in\mathscr{T}[t,T]$. By H\"{o}lder's inequality and Fubini's theorem, for every $1\le j\le n$, we have
\begin{equation*}\label{eq 3.13}\tag{3.13}
\begin{aligned}
\mathbb{E}_{\tau}\Big[\int_{\tau}^{T}|\overline{Q}_{s}^{j}|^{1+\alpha}\,ds\Big]\le \Big(\mathbb{E}_{\tau}\Big[\int_{\tau}^{T}|\overline{Q}_{s}^{j}|^{2}\,ds\Big]\Big)^{\frac{1+\alpha}{2}}(T-t)^{\frac{1-\alpha}{2}}\le \Vert \overline{Q}^{j}\Vert^{1+\alpha}_{\mathcal{Z}^{2}_{\mathbb{F}}(t,T)}(T-t)^{\frac{1-\alpha}{2}},
\end{aligned}
\end{equation*}
and
\begin{equation*}\label{eq 3.14}\tag{3.14}
\begin{aligned}
\mathbb{E}_{\tau}\Big[\int_{\tau}^{T}\Vert \overline{Q}_{s}\Vert_{L^{2}(\Omega)}^{1+\alpha}\,ds\Big]&\le \Big(\mathbb{E}_{\tau}\Big[\int_{\tau}^{T}\mathbb{E}\big[|\overline{Q}_{s}|^{2}\big]\,ds\Big]\Big)^{\frac{1+\alpha}{2}}(T-t)^{\frac{1-\alpha}{2}}\\
&\le \Big(\mathbb{E}\Big[\int_{t}^{T}|\overline{Q}_{s}|^{2}\,ds\Big]\Big)^{\frac{1+\alpha}{2}}(T-t)^{\frac{1-\alpha}{2}}\le \Vert \overline{Q}\Vert^{1+\alpha}_{\mathcal{Z}^{2}_{\mathbb{F}}(t,T)}(T-t)^{\frac{1-\alpha}{2}}.
\end{aligned}
\end{equation*}

\noindent Therefore, \eqref{eq 3.8} follows from \eqref{eq 3.3}, \eqref{eq 3.7}, and \eqref{eq 3.13}--\eqref{eq 3.14}.

\smallskip
\noindent (iii) The estimate \eqref{eq 3.10} follows directly from \eqref{eq 3.3}, \eqref{eq 3.9}, and \eqref{eq 3.13}--\eqref{eq 3.14}.

\end{proof}

Before proving the well-posedness of local solutions, we introduce several auxiliary constants that will be used throughout the \emph{a priori} estimates. Assume that $\xi\in L^{\infty}_{\mathcal{F}_{T}}(\Omega;\mathbb{R}^{n})$, $\Lambda\in\mathcal{E}^{\infty}_{q\gamma}(0,T)$ for some $q>1$, and that the generator $f$ satisfies \textbf{(A1)}--\textbf{(A2)}. We define
\begin{equation*}
\begin{aligned}
&R_{1}:=\frac{2+\widetilde{\gamma}}{\widetilde{\gamma}}\Big(7+\frac{\ln 2}{\gamma}+3\Vert \xi\Vert_{\infty}+\Vert \Lambda\Vert_{\mathcal{E}^{\infty}_{q\gamma}(0,T)}+2\Vert \eta \Vert_{\mathcal{M}^{\infty}_{\mathbb{F}}(0,T)}+n\mathcal{K}_{n,\alpha,\rho,\gamma,q} T+2n\lambda\Big)\\
&\hspace{2.6em}+\frac{4(\gamma+1)}{\gamma^{2}}\exp\Big\{4\gamma\big(\Vert \xi\Vert_{\infty}+\Vert\zeta\Vert_{\mathcal{L}^{\infty}_{\mathbb{F}}(0,T)}+2\big)\Big\}\Big(12+\Vert\zeta\Vert_{\mathcal{L}^{\infty}_{\mathbb{F}}(0,T)}+7\Vert \theta\Vert^{2}_{\mathcal{Z}^{2}_{\mathbb{F}}(0,T)}+7n^{2}\lambda^{2}\Big)\\
&\hspace{2.6em}+1+6\exp\{2\rho^{2}T\}\Big(54+\Vert \xi\Vert_{\infty}^{2}+6\Vert \eta \Vert_{\mathcal{M}^{\infty}_{\mathbb{F}}(0,T)}^{2}+6n^{2}\rho^{2}T^{1-\alpha}\Big),
\end{aligned}
\end{equation*}
and
\begin{equation*}
\begin{aligned}
&R_{2}:=\frac{2(2+\widetilde{\gamma})}{\widetilde{\gamma}}\big(\mathcal{K}_{n,\alpha,\rho,\gamma,q} T+2\lambda\big)+\frac{28n\lambda^{2}(\gamma+1)}{\gamma^{2}}\exp\Big\{4\gamma\big(\Vert \xi\Vert_{\infty}+\Vert\zeta\Vert_{\mathcal{L}^{\infty}_{\mathbb{F}}(0,T)}+2\big)\Big\}\\
&\hspace{2.6em}+36n\rho^{2}T^{1-\alpha}\exp\{2\rho^{2}T\},\\
\end{aligned}
\end{equation*}
where
\begin{equation*}\label{eq 3.15}\tag{3.15}
\begin{aligned}
\mathcal{K}_{n,\alpha,\rho,\gamma,q}:=\frac{\rho(1-\alpha)}{2}\Big(\frac{\rho \gamma q(n+1)(1+\alpha)}{q-1}\Big)^{\frac{1+\alpha}{1-\alpha}}+1.
\end{aligned}
\end{equation*}

\noindent We also set $R^{(0)}:=0$ and define recursively, for $1\le i\le n$,
\begin{equation*}\label{eq 3.16}\tag{3.16}
\begin{aligned}
R^{(i)}=R^{(i-1)}+R_{1}+R_{2}(R^{(i-1)})^{\frac{1+\alpha}{1-\alpha}}.
\end{aligned}
\end{equation*}

\noindent Finally, set $C:=R^{(n)}$ and choose $\varepsilon>0$ such that
\begin{equation*}\label{eq 3.17}\tag{3.17}
\begin{aligned}
&0<\varepsilon\le \text{min}\bigg\{T,\quad\frac{1}{\big(1+\psi(C)\big)^{2}},\quad\frac{1}{n\mathcal{K}_{n,\alpha,\rho,\gamma,q}C^{\frac{1+\alpha}{1-\alpha}}},\quad\Big(\frac{1}{1+(2n+1)\rho C^{\frac{1+\alpha}{2}}}\Big)^{\frac{2}{1-\alpha}},\\
&\hspace{8em}\Big(\frac{1}{1+\lambda C^{\frac{1+\alpha}{2}}}\Big)^{\frac{2}{1-\alpha}},\quad\Big(\frac{1}{1+7(n^{2}+1)\rho^{2}C^{\alpha}}\Big)^{\frac{1}{1-\alpha}}\bigg\}.
\end{aligned}
\end{equation*}

\noindent For notational convenience, we view vectors in $\mathbb{R}^{d}$ as row vectors. For $z^{1}, \dots, z^{n}\in\mathbb{R}^{d}$, define the stacking map
\begin{equation*}
\begin{aligned}
\mathfrak{M}(z^{1}, \dots, z^{n}):=
\begin{pmatrix}
z^{1} \\
\vdots \\
z^{n}
\end{pmatrix}
\in \mathbb{R}^{n\times d}.
\end{aligned}
\end{equation*}

\begin{proposition}\label{prop 3.3}
Let $\xi\in L^{\infty}_{\mathcal{F}_{T}}(\Omega;\mathbb{R}^{n})$ and $\Lambda\in\mathcal{E}^{\infty}_{q\gamma}(0,T)$ for some $q>1$, and assume that \textbf{(A1)}--\textbf{(A2)} hold. Let $\varepsilon>0$ satisfy \eqref{eq 3.17}, and let $(\Phi,\Psi)\in \mathcal{S}^{\infty}_{\mathbb{F}}(T-\varepsilon,T;\mathbb{R}^{n})\times \mathcal{Z}^{2}_{\mathbb{F}}(T-\varepsilon,T;\mathbb{R}^{n\times d})$. Assume further that
\begin{equation*}\label{eq 3.18}\tag{3.18}
\begin{aligned}
\Vert \Phi\Vert_{\mathcal{S}^{\infty}_{\mathbb{F}}(T-\varepsilon,T)}+\Vert \Psi\Vert^{2}_{\mathcal{Z}^{2}_{\mathbb{F}}(T-\varepsilon,T)}\le C,\qquad
0\le \kappa\le \frac{1}{4(n+1)(p\gamma\vee1)C},
\end{aligned}
\end{equation*}
where $C:=R^{(n)}$ is defined by \eqref{eq 3.16} and $p:=\frac{q}{q-1}$. Then, for every $1\le i\le n$, the one-dimensional BSDE
\begin{equation*}\label{eq 3.19}\tag{3.19}
\begin{aligned}
Y_{t}^{i}=\xi^{i}+\int_{t}^{T}F^{i}(s,Z_{s}^{i})\,ds-\int_{t}^{T}Z_{s}^{i}\,dW_{s},\quad t\in[T-\varepsilon,T],
\end{aligned}
\end{equation*}
admits a unique solution $(Y^{i},Z^{i})\in \mathcal{S}^{\infty}_{\mathbb{F}}(T-\varepsilon,T;\mathbb{R})\times \mathcal{Z}^{2}_{\mathbb{F}}(T-\varepsilon,T;\mathbb{R}^{d})$, where the generators $F^{i}:\Omega\times[T-\varepsilon,T]\times\mathbb{R}^{d}\to\mathbb{R}$, $1\le i\le n$, are defined recursively by
\begin{equation*}\label{eq 3.20}\tag{3.20}
F^{i}(t,z):=f^{i}\big(t,\Phi_{t},\mathfrak{M}(Z_{t}^{1},\dots,Z_{t}^{i-1},z,\Psi_{t}^{i+1},\dots,\Psi_{t}^{n}),\mathbb{P}_{(\Phi_{t},\Psi_{t})}\big),\quad 1\le i\le n,
\end{equation*}
where empty blocks of rows are omitted from $\mathfrak{M}$.

Moreover, for every $1\le i\le n$, the following estimates hold:
\begin{equation*}\label{eq 3.21}\tag{3.21}
\begin{aligned}
\Vert Y^{i}\Vert_{\mathcal{S}^{\infty}_{\mathbb{F}}(T-\varepsilon,T)}+\Vert Z^{i}\Vert^{2}_{\mathcal{Z}^{2}_{\mathbb{F}}(T-\varepsilon,T)}
\le R_{1}+R_{2}\sum\limits_{j=1}^{i-1}\Vert Z^{j}\Vert^{2\frac{1+\alpha}{1-\alpha}}_{\mathcal{Z}^{2}_{\mathbb{F}}(T-\varepsilon,T)},
\end{aligned}
\end{equation*}
\begin{equation*}\label{eq 3.22}\tag{3.22}
\begin{aligned}
\sum\limits_{j=1}^{i}\Big(\Vert Y^{j}\Vert_{\mathcal{S}^{\infty}_{\mathbb{F}}(T-\varepsilon,T)}+\Vert Z^{j}\Vert^{2}_{\mathcal{Z}^{2}_{\mathbb{F}}(T-\varepsilon,T)}\Big)\le R^{(i)}\le C,
\end{aligned}
\end{equation*}
and
\begin{equation*}\label{eq 3.23}\tag{3.23}
\begin{aligned}
2(n+1)(p\gamma\vee1)\kappa\Big(\sum\limits_{j=1}^{i}\Vert Z^{j}\Vert^{2}_{\mathcal{Z}^{2}_{\mathbb{F}}(T-\varepsilon,T)}+\Vert \Psi\Vert^{2}_{\mathcal{Z}^{2}_{\mathbb{F}}(T-\varepsilon,T)}\Big)\le1.
\end{aligned}
\end{equation*}

\noindent In particular, setting $Y:=(Y^{1},\dots,Y^{n})^{\mathsf{T}}$ and $Z:=\mathfrak{M}(Z^{1},\dots,Z^{n})$, we obtain from \eqref{eq 3.22} with $i=n$ that
\begin{equation*}\label{eq 3.24}\tag{3.24}
\begin{aligned}
\Vert Y\Vert_{\mathcal{S}^{\infty}_{\mathbb{F}}(T-\varepsilon,T)}+\Vert Z\Vert^{2}_{\mathcal{Z}^{2}_{\mathbb{F}}(T-\varepsilon,T)}\le C.
\end{aligned}
\end{equation*}

\end{proposition}

\begin{proof}
We argue by induction on $i$. It is enough to prove the following two assertions.

\smallskip
\noindent \textbf{(a)}\ For $i=1$, BSDE \eqref{eq 3.19} admits a unique solution $(Y^{1},Z^{1})\in \mathcal{S}^{\infty}_{\mathbb{F}}(T-\varepsilon,T;\mathbb{R})\times \mathcal{Z}^{2}_{\mathbb{F}}(T-\varepsilon,T;\mathbb{R}^{d})$, and the estimates \eqref{eq 3.21}--\eqref{eq 3.23} hold.

\smallskip
\noindent \textbf{(b)}\ Let $2\le i\le n$, and assume that for every $1\le k\le i-1$, the BSDE
\begin{equation*}\label{eq 3.25}\tag{3.25}
\begin{aligned}
Y_{t}^{k}=\xi^{k}+\int_{t}^{T}F^{k}(s,Z_{s}^{k})\,ds-\int_{t}^{T}Z_{s}^{k}\,dW_{s},\quad t\in[T-\varepsilon,T],
\end{aligned}
\end{equation*}
admits a unique solution $(Y^{k},Z^{k})\in \mathcal{S}^{\infty}_{\mathbb{F}}(T-\varepsilon,T;\mathbb{R})\times \mathcal{Z}^{2}_{\mathbb{F}}(T-\varepsilon,T;\mathbb{R}^{d})$, and that the estimates
\begin{equation*}\label{eq 3.26}\tag{3.26}
\begin{aligned}
\sum\limits_{j=1}^{k}\Big(\Vert Y^{j}\Vert_{\mathcal{S}^{\infty}_{\mathbb{F}}(T-\varepsilon,T)}+\Vert Z^{j}\Vert^{2}_{\mathcal{Z}^{2}_{\mathbb{F}}(T-\varepsilon,T)}\Big)\le R^{(k)}\le C
\end{aligned}
\end{equation*}
and
\begin{equation*}\label{eq 3.27}\tag{3.27}
\begin{aligned}
2(n+1)(p\gamma\vee1)\kappa\Big(\sum\limits_{j=1}^{k}\Vert Z^{j}\Vert^{2}_{\mathcal{Z}^{2}_{\mathbb{F}}(T-\varepsilon,T)}+\Vert \Psi\Vert^{2}_{\mathcal{Z}^{2}_{\mathbb{F}}(T-\varepsilon,T)}\Big)\le1
\end{aligned}
\end{equation*}

\noindent hold. Then BSDE \eqref{eq 3.19} admits a unique solution $(Y^{i},Z^{i})\in \mathcal{S}^{\infty}_{\mathbb{F}}(T-\varepsilon,T;\mathbb{R})\times \mathcal{Z}^{2}_{\mathbb{F}}(T-\varepsilon,T;\mathbb{R}^{d})$, and the estimates \eqref{eq 3.21}--\eqref{eq 3.23} hold as well.

\smallskip
We first verify assertion \textbf{(b)}. Fix $i\in\{2,\dots,n\}$ and suppose that, for every $1\le k\le i-1$, BSDE \eqref{eq 3.25} admits a unique solution $(Y^{k},Z^{k})\in \mathcal{S}^{\infty}_{\mathbb{F}}(T-\varepsilon,T;\mathbb{R})\times \mathcal{Z}^{2}_{\mathbb{F}}(T-\varepsilon,T;\mathbb{R}^{d})$, and that the estimates \eqref{eq 3.26}--\eqref{eq 3.27} hold. From \textbf{(A2)} and the definition of $F^{i}$ in \eqref{eq 3.20}, we deduce that, for $d\mathbb{P}\times dt\text{-}a.e.$ $(\omega,t)\in\Omega\times[T-\varepsilon,T]$ and all $z,\bar z\in\mathbb{R}^{d}$,
\begin{equation*}\label{eq 3.28}\tag{3.28}
\begin{aligned}
|F^{i}(t,z)-F^{i}(t,\bar{z})|\le \psi\big(\Vert \Phi\Vert_{\mathcal{S}^{\infty}_{\mathbb{F}}(T-\varepsilon,T)}\big)\Big(\theta_{t}+2\sum\limits_{j=1}^{i-1}|Z_{t}^{j}|+2|\Psi_{t}|+|z|+|\bar{z}|+2\Vert \Psi_{t}\Vert_{L^{2}(\Omega)}\Big)|z-\bar{z}|.
\end{aligned}
\end{equation*}

\noindent Hence, in view of \eqref{eq 3.18} and \eqref{eq 3.26}, the generator $F^{i}$ satisfies \textbf{(D5)} in the Appendix with $L=0$,
\begin{equation*}
\begin{aligned}
M=\psi\big(\Vert \Phi\Vert_{\mathcal{S}^{\infty}_{\mathbb{F}}(T-\varepsilon,T)}\big),\qquad \theta^{(G)}=\theta+2\sum\limits_{j=1}^{i-1}|Z^{j}|+2|\Psi|+2\Vert \Psi\Vert_{L^{2}(\Omega)}\in \mathcal{Z}^{2}_{\mathbb{F}}(T-\varepsilon,T;\mathbb{R}_{+}).
\end{aligned}
\end{equation*}
Moreover, by Remark \ref{re 3.1}, we may adopt the canonical sign convention in \textbf{(A1)(i)}. It therefore remains to consider, for the $i$-th component, the three alternatives in \textbf{(A1)}, which we treat separately below.

\smallskip
\noindent \textbf{Case (i).} Assume that $f^{i}$ satisfies \textbf{(A1)\,(i)}. Then, from the definition of $F^{i}$ in \eqref{eq 3.20}, we have, for $d\mathbb{P}\times dt\text{-}a.e.$ $(\omega,t)\in\Omega\times[T-\varepsilon,T]$ and all $z\in\mathbb{R}^{d}$,
\begin{equation*}\label{eq 3.29}\tag{3.29}
\begin{aligned}
\frac{\widetilde{\gamma}}{2}|z|^{2}-\Theta_{t}\le F^{i}(t,z)\le \Upsilon_{t}+\frac{\gamma}{2}|z|^{2},
\end{aligned}
\end{equation*}
where
\begin{equation*}
\begin{aligned}
&\Upsilon_{t}:=\Lambda_{t}+\psi\big(|\Phi_{t}|\vee \Vert \Phi_{t}\Vert_{L^{2}(\Omega)}\big)+\sum\limits_{j=1}^{i-1}\big(\rho|Z_{t}^{j}|^{1+\alpha}+\kappa|Z_{t}^{j}|^{2}\big)\\
&\hspace{3em}+\sum\limits_{j=i+1}^{n}\big(\rho|\Psi_{t}^{j}|^{1+\alpha}+\kappa|\Psi_{t}^{j}|^{2}\big)+\big(\rho\Vert \Psi_{t}\Vert_{L^{2}(\Omega)}^{1+\alpha}+\kappa \Vert \Psi_{t}\Vert_{L^{2}(\Omega)}^{2}\big)\\
\end{aligned}
\end{equation*}
and
\begin{equation*}
\begin{aligned}
&\Theta_{t}:=\eta_{t}+\psi\big(|\Phi_{t}|\vee \Vert \Phi_{t}\Vert_{L^{2}(\Omega)}\big)+\lambda\sum\limits_{j=1}^{i-1}|Z_{t}^{j}|^{2}\\
&\hspace{3em}+\sum\limits_{j=i+1}^{n}\big(\rho|\Psi_{t}^{j}|^{1+\alpha}+\kappa|\Psi_{t}^{j}|^{2}\big)+\big(\rho\Vert \Psi_{t}\Vert_{L^{2}(\Omega)}^{1+\alpha}+\kappa \Vert \Psi_{t}\Vert_{L^{2}(\Omega)}^{2}\big).
\end{aligned}
\end{equation*}

\noindent Since $\Lambda\in\mathcal{E}^{\infty}_{q\gamma}(T-\varepsilon,T)$, $\eta\in\mathcal{M}^{\infty}_{\mathbb{F}}(T-\varepsilon,T)$, and $\psi\big(|\Phi|\vee \Vert \Phi\Vert_{L^{2}(\Omega)}\big)\in\mathcal{L}^{\infty}_{\mathbb{F}}(T-\varepsilon,T)$, we may apply Remark \ref{re 2.1}(i)--(ii), Lemma \ref{le 3.2}\textup{(i)} with $\bar{\alpha}=\alpha$ and $u=\gamma$, and Lemma \ref{le 3.2}\textup{(ii)}, together with \eqref{eq 3.18} and \eqref{eq 3.27} with $k=i-1$. This gives, for all $t\in[T-\varepsilon,T]$,

\begin{equation*}\label{eq 3.30}\tag{3.30}
\begin{aligned}
\Vert \Upsilon\Vert_{\mathcal{E}^{\infty}_{\gamma}(t,T)}&\le \Vert \Lambda\Vert_{\mathcal{E}^{\infty}_{q\gamma}(t,T)}+\psi(C)(T-t)+\frac{\ln 2}{p\gamma}+n\mathcal{K}_{n,\alpha,\rho,\gamma,q}C^{\frac{1+\alpha}{1-\alpha}}(T-t)\\
&\hspace{2em}+\rho C^{\frac{1+\alpha}{2}}(T-t)^{\frac{1-\alpha}{2}}+\mathcal{K}_{n,\alpha,\rho,\gamma,q} T\sum\limits_{j=1}^{i-1}\Vert Z^{j}\Vert^{2\frac{1+\alpha}{1-\alpha}}_{\mathcal{Z}^{2}_{\mathbb{F}}(t,T)}
\end{aligned}
\end{equation*}
\noindent and
\begin{equation*}\label{eq 3.31}\tag{3.31}
\begin{aligned}
\Vert \Theta\Vert_{\mathcal{M}^{\infty}_{\mathbb{F}}(t,T)}\le 1+\Vert \eta \Vert_{\mathcal{M}^{\infty}_{\mathbb{F}}(t,T)}+\psi(C)(T-t)+n\rho C^{\frac{1+\alpha}{2}}(T-t)^{\frac{1-\alpha}{2}}+\lambda\sum\limits_{j=1}^{i-1}\Vert Z^{j}\Vert^{2}_{\mathcal{Z}^{2}_{\mathbb{F}}(t,T)}.
\end{aligned}
\end{equation*}
Here $\mathcal{K}_{n,\alpha,\rho,\gamma,q}$ is defined by \eqref{eq 3.15}. In view of \eqref{eq 3.29}--\eqref{eq 3.31}, the generator $F^{i}$ satisfies \textbf{(D1)} in the Appendix with $\gamma^{\ast}=\widetilde{\gamma}$, $L=0$, $\varphi(\cdot)\equiv0$, $\eta^{(G)}=\Theta$, and $\Lambda^{(G)}=\Upsilon$. In addition, \eqref{eq 3.28} shows that $F^{i}$ also satisfies \textbf{(D5)}. Therefore, Lemma \ref{le C.1}\textup{(iii)} ensures that BSDE \eqref{eq 3.19} admits a unique solution $(Y^{i},Z^{i})\in \mathcal{S}^{\infty}_{\mathbb{F}}(T-\varepsilon,T;\mathbb{R})\times \mathcal{Z}^{2}_{\mathbb{F}}(T-\varepsilon,T;\mathbb{R}^{d})$. Furthermore, Lemma \ref{le C.1}\textup{(i)} gives, for all $t\in[T-\varepsilon,T]$,
\begin{equation*}\label{eq 3.32}\tag{3.32}
\begin{aligned}
&\hspace{2em}\Vert Y^{i}\Vert_{\mathcal{S}^{\infty}_{\mathbb{F}}(t,T)}+\Vert Z^{i}\Vert^{2}_{\mathcal{Z}^{2}_{\mathbb{F}}(t,T)}\\
&\le \frac{2+\widetilde{\gamma}}{\widetilde{\gamma}}\bigg\{2+\frac{\ln 2}{p\gamma}+3\Vert \xi^{i}\Vert_{\infty}+\Vert \Lambda\Vert_{\mathcal{E}^{\infty}_{q\gamma}(t,T)}+2\Vert \eta \Vert_{\mathcal{M}^{\infty}_{\mathbb{F}}(t,T)}+\big(3\psi(C)+n\mathcal{K}_{n,\alpha,\rho,\gamma,q}C^{\frac{1+\alpha}{1-\alpha}}\big)(T-t)\\
&\hspace{4.5em}+(2n+1)\rho C^{\frac{1+\alpha}{2}}(T-t)^{\frac{1-\alpha}{2}}+\big(\mathcal{K}_{n,\alpha,\rho,\gamma,q} T+2\lambda\big)\sum\limits_{j=1}^{i-1}\Big(\Vert Z^{j}\Vert^{2\frac{1+\alpha}{1-\alpha}}_{\mathcal{Z}^{2}_{\mathbb{F}}(t,T)}+\Vert Z^{j}\Vert^{2}_{\mathcal{Z}^{2}_{\mathbb{F}}(t,T)}\Big)\bigg\}.
\end{aligned}
\end{equation*}

\noindent Since $x^{2}\le 1+x^{2\frac{1+\alpha}{1-\alpha}}$ for all $x\ge0$, \eqref{eq 3.21} follows from \eqref{eq 3.17}, \eqref{eq 3.32}, and the definitions of $R_{1}$ and $R_{2}$. Next, using $\sum_{j=1}^{m}x_{j}^{\frac{1+\alpha}{1-\alpha}}\le \big(\sum_{j=1}^{m}x_{j}\big)^{\frac{1+\alpha}{1-\alpha}}$ for $m\ge1$ and $x_{j}\ge0$, and combining \eqref{eq 3.21}, \eqref{eq 3.26} with $k=i-1$, and \eqref{eq 3.16}, we obtain \eqref{eq 3.22}. Finally, \eqref{eq 3.23} follows directly from \eqref{eq 3.18} and \eqref{eq 3.22}. Therefore, assertion \textbf{(b)} is proved in \textbf{Case (i)}.

\smallskip
\noindent \textbf{Case (ii).} Assume that $f^{i}$ satisfies \textbf{(A1)\,(ii)}. From the definition of $F^{i}$ in \eqref{eq 3.20}, we have, for $d\mathbb{P}\times dt\text{-}a.e.$ $(\omega,t)\in\Omega\times[T-\varepsilon,T]$ and all $z\in\mathbb{R}^{d}$,
\begin{equation*}\label{eq 3.33}\tag{3.33}
\begin{aligned}
|F^{i}(t,z)|\le \overline{\zeta}_{t}+\overline{\theta}_{t}|z|+\frac{\gamma}{2}|z|^{2},
\end{aligned}
\end{equation*}
where $\overline{\zeta}_{t}:=\zeta_{t}+\psi\big(|\Phi_{t}|\vee \Vert \Phi_{t}\Vert_{L^{2}(\Omega)}\big)+\rho\Vert \Psi_{t}\Vert_{L^{2}(\Omega)}^{1+\alpha}$, and $\overline{\theta}_{t}:=\theta_{t}+\psi\big(|\Phi_{t}|\vee \Vert \Phi_{t}\Vert_{L^{2}(\Omega)}\big)+\lambda\sum_{j=1}^{i-1}|Z_{t}^{j}|+\sum_{j=i+1}^{n}\big(\rho|\Psi_{t}^{j}|^{\alpha}+\kappa|\Psi_{t}^{j}|\big)+\rho \Vert \Psi_{t}\Vert_{L^{2}(\Omega)}^{\alpha}+\kappa \Vert \Psi_{t}\Vert_{L^{2}(\Omega)}.$ Using H\"{o}lder's inequality together with \eqref{eq 3.17}--\eqref{eq 3.18} and the definition of $\overline{\zeta}$, we obtain, for all $t\in[T-\varepsilon,T]$,
\begin{equation*}\label{eq 3.34}\tag{3.34}
\begin{aligned}
\Vert\overline{\zeta}\Vert_{\mathcal{L}^{\infty}_{\mathbb{F}}(t,T)}\le \Vert\zeta\Vert_{\mathcal{L}^{\infty}_{\mathbb{F}}(t,T)}+\psi\big(\Vert \Phi\Vert_{\mathcal{S}^{\infty}_{\mathbb{F}}(T-\varepsilon,T)}\big)(T-t)+\rho\Vert \Psi \Vert_{\mathcal{Z}^{2}_{\mathbb{F}}(t,T)}^{1+\alpha}(T-t)^{\frac{1-\alpha}{2}}\le \Vert\zeta\Vert_{\mathcal{L}^{\infty}_{\mathbb{F}}(t,T)}+2.
\end{aligned}
\end{equation*}

\noindent Applying H\"{o}lder's inequality once more, for all $t\in[T-\varepsilon,T]$ and $\tau\in\mathscr{T}[t,T]$, we get
\begin{equation*}
\begin{aligned}
\mathbb{E}_{\tau}\Big[\int_{\tau}^{T}|\overline{\theta}_{s}|^{2}ds\Big]
&\le 7\mathbb{E}_{\tau}\Big[\int_{\tau}^{T}|\theta_{s}|^{2}ds\Big]+7\varepsilon\psi\big(\Vert \Phi\Vert_{\mathcal{S}^{\infty}_{\mathbb{F}}(T-\varepsilon,T)}\big)^{2}+7n\lambda^{2}\sum_{j=1}^{i-1}\mathbb{E}_{\tau}\Big[\int_{\tau}^{T}|Z_{s}^{j}|^{2}ds\Big]\\
&\hspace{-7em}+7\rho^{2}\varepsilon^{1-\alpha}\Big\{n\sum_{j=i+1}^{n}\Big(\mathbb{E}_{\tau}\Big[\int_{\tau}^{T}|\Psi_{s}^{j}|^{2}ds\Big]\Big)^{\alpha}+\Vert \Psi \Vert_{\mathcal{Z}^{2}_{\mathbb{F}}(t,T)}^{2\alpha}\Big\}+7\kappa^{2}\Big\{n\mathbb{E}_{\tau}\Big[\int_{\tau}^{T}|\Psi_{s}|^{2}ds\Big]+\Vert \Psi \Vert_{\mathcal{Z}^{2}_{\mathbb{F}}(t,T)}^{2}\Big\}.
\end{aligned}
\end{equation*}

\noindent Consequently, \eqref{eq 3.17}--\eqref{eq 3.18} imply that, for all $t\in[T-\varepsilon,T]$,
\begin{equation*}\label{eq 3.35}\tag{3.35}
\begin{aligned}
\Vert \overline{\theta}\Vert^{2}_{\mathcal{Z}^{2}_{\mathbb{F}}(t,T)}&\le 9+7\Vert \theta\Vert^{2}_{\mathcal{Z}^{2}_{\mathbb{F}}(t,T)}+7n\lambda^{2}\sum_{j=1}^{i-1}\Vert Z^{j}\Vert^{2}_{\mathcal{Z}^{2}_{\mathbb{F}}(t,T)}.
\end{aligned}
\end{equation*}
\noindent Therefore, \eqref{eq 3.33}--\eqref{eq 3.35} show that the generator $F^{i}$ satisfies \textbf{(D3)} in the Appendix with $L=0$, $\varphi(\cdot)\equiv0$, $\zeta^{(G)}=\overline{\zeta}$, and $\theta^{(G)}=\overline{\theta}$. In addition, \eqref{eq 3.28} shows that $F^{i}$ also satisfies \textbf{(D5)}. Hence, by Lemma \ref{le C.2}\textup{(iii)}, BSDE \eqref{eq 3.19} admits a unique solution $(Y^{i},Z^{i})\in \mathcal{S}^{\infty}_{\mathbb{F}}(T-\varepsilon,T;\mathbb{R})\times \mathcal{Z}^{2}_{\mathbb{F}}(T-\varepsilon,T;\mathbb{R}^{d})$. Furthermore, Lemma \ref{le C.2}\textup{(i)}, together with \eqref{eq 3.34}--\eqref{eq 3.35}, yields, for all $t\in[T-\varepsilon,T]$,
\begin{equation*}\label{eq 3.36}\tag{3.36}
\begin{aligned}
&\hspace{2em}\Vert Y^{i}\Vert_{\mathcal{S}^{\infty}_{\mathbb{F}}(t,T)}+\Vert Z^{i}\Vert^{2}_{\mathcal{Z}^{2}_{\mathbb{F}}(t,T)}\le \frac{4(\gamma+1)}{\gamma^{2}}\exp\Big\{4\gamma\big(\Vert \xi^{i}\Vert_{\infty}+\Vert\zeta\Vert_{\mathcal{L}^{\infty}_{\mathbb{F}}(t,T)}+2\big)\Big\}\\
&\hspace{15em}\times\Big(12+\Vert\zeta\Vert_{\mathcal{L}^{\infty}_{\mathbb{F}}(t,T)}+7\Vert \theta\Vert^{2}_{\mathcal{Z}^{2}_{\mathbb{F}}(t,T)}+7n\lambda^{2}\sum_{j=1}^{i-1}\Vert Z^{j}\Vert^{2}_{\mathcal{Z}^{2}_{\mathbb{F}}(t,T)}\Big).
\end{aligned}
\end{equation*}
Since $x^{2}\le 1+x^{2\frac{1+\alpha}{1-\alpha}}$ for all $x\ge0$, the estimate \eqref{eq 3.21} follows from \eqref{eq 3.36} and the definitions of $R_{1}$ and $R_{2}$. Arguing exactly as in \textbf{Case (i)}, we further obtain \eqref{eq 3.22} and \eqref{eq 3.23}. Therefore, assertion \textbf{(b)} holds in \textbf{Case (ii)}.

\smallskip
\noindent \textbf{Case (iii).} Assume that $f^{i}$ satisfies \textbf{(A1)\,(iii)}. From the definition of $F^{i}$ in \eqref{eq 3.20}, we have, for $d\mathbb{P}\times dt\text{-}a.e.$ $(\omega,t)\in\Omega\times[T-\varepsilon,T]$ and all $z\in\mathbb{R}^{d}$,
\begin{equation*}\label{eq 3.37}\tag{3.37}
\begin{aligned}
|F^{i}(t,z)|\le \overline{\eta}_{t}+\rho|z|,
\end{aligned}
\end{equation*}
where
\begin{equation*}
\begin{aligned}
\overline{\eta}_{t}&:=\eta_{t}+\psi\big(|\Phi_{t}|\vee \Vert \Phi_{t}\Vert_{L^{2}(\Omega)}\big)+\sum_{j=1}^{i-1}\big(\rho|Z_{t}^{j}|^{1+\alpha}+\kappa|Z_{t}^{j}|^{2}\big)\\
&\hspace{2em}+\sum_{j=i+1}^{n}\big(\rho|\Psi_{t}^{j}|^{1+\alpha}+\kappa|\Psi_{t}^{j}|^{2}\big)+\rho\Vert \Psi_{t}\Vert_{L^{2}(\Omega)}^{1+\alpha}+\kappa\Vert \Psi_{t}\Vert_{L^{2}(\Omega)}^{2}.
\end{aligned}
\end{equation*}

\noindent Since $\eta\in\mathcal{M}^{\infty}_{\mathbb{F}}(T-\varepsilon,T)$ and $\psi\big(|\Phi|\vee \Vert \Phi\Vert_{L^{2}(\Omega)}\big)\in\mathcal{L}^{\infty}_{\mathbb{F}}(T-\varepsilon,T)$, and in view of \eqref{eq 3.17}, \eqref{eq 3.18}, and \eqref{eq 3.27} with $k=i-1$, we may apply Lemma \ref{le 3.2}\textup{(iii)} to deduce that, for all $t\in[T-\varepsilon,T]$,
\begin{equation*}\label{eq 3.38}\tag{3.38}
\begin{aligned}
\Vert \overline{\eta}\Vert_{\mathcal{M}^{\infty}_{\mathbb{F}}(t,T)}
&\le 1+\Vert \eta \Vert_{\mathcal{M}^{\infty}_{\mathbb{F}}(t,T)}+\psi(C)(T-t)+\rho T^{\frac{1-\alpha}{2}}\sum\limits_{j=1}^{i-1}\Vert Z^{j}\Vert_{\mathcal{Z}^{2}_{\mathbb{F}}(t,T)}^{1+\alpha}+n\rho C^{\frac{1+\alpha}{2}}(T-t)^{\frac{1-\alpha}{2}}\\
&\le 3+\Vert \eta \Vert_{\mathcal{M}^{\infty}_{\mathbb{F}}(t,T)}+\rho T^{\frac{1-\alpha}{2}}\sum\limits_{j=1}^{i-1}\Vert Z^{j}\Vert_{\mathcal{Z}^{2}_{\mathbb{F}}(t,T)}^{1+\alpha}.
\end{aligned}
\end{equation*}

\noindent Therefore, in view of \eqref{eq 3.37}--\eqref{eq 3.38}, the generator $F^{i}$ satisfies \textbf{(D4)} in the Appendix with $L=0$, $\varphi(\cdot)\equiv0$, $\varrho=\rho$, and $\eta^{(G)}=\overline{\eta}$. Moreover, \eqref{eq 3.28} implies that $F^{i}$ also satisfies \textbf{(D5)}. Lemma \ref{le C.3}\textup{(iii)} then guarantees that BSDE \eqref{eq 3.19} admits a unique solution $(Y^{i},Z^{i})\in \mathcal{S}^{\infty}_{\mathbb{F}}(T-\varepsilon,T;\mathbb{R})\times \mathcal{Z}^{2}_{\mathbb{F}}(T-\varepsilon,T;\mathbb{R}^{d})$. Combining Lemma \ref{le C.3}\textup{(i)} with \eqref{eq 3.38}, we obtain, for all $t\in[T-\varepsilon,T]$,
\begin{equation*}\label{eq 3.39}\tag{3.39}
\begin{aligned}
\Vert Y^{i}\Vert_{\mathcal{S}^{\infty}_{\mathbb{F}}(t,T)}+\Vert Z^{i}\Vert^{2}_{\mathcal{Z}^{2}_{\mathbb{F}}(t,T)}&\le 1+6\exp\{2\rho^{2}T\}\Big(54+\Vert \xi^{i}\Vert_{\infty}^{2}+6\Vert \eta \Vert_{\mathcal{M}^{\infty}_{\mathbb{F}}(t,T)}^{2}\Big)\\
&\hspace{2em}+36n\rho^{2}T^{1-\alpha}\exp\{2\rho^{2}T\}\sum\limits_{j=1}^{i-1}\Vert Z^{j}\Vert_{\mathcal{Z}^{2}_{\mathbb{F}}(t,T)}^{2(1+\alpha)}.
\end{aligned}
\end{equation*}

\noindent Since $x^{2(1+\alpha)}\le 1+x^{2\frac{1+\alpha}{1-\alpha}}$ for all $x\ge0$, \eqref{eq 3.39}, together with the definitions of $R_{1}$ and $R_{2}$, implies \eqref{eq 3.21}. Proceeding exactly as in \textbf{Case (i)}, we further obtain \eqref{eq 3.22} and \eqref{eq 3.23}. Therefore, assertion \textbf{(b)} holds in \textbf{Case (iii)}.

Finally, it remains to verify assertion \textbf{(a)}. Applying the corresponding argument above to the case $i=1$, with the convention that the sums over $j=1,\dots,i-1$ vanish, and using \eqref{eq 3.18}, we obtain that BSDE \eqref{eq 3.19} admits a unique solution $(Y^{1},Z^{1})\in \mathcal{S}^{\infty}_{\mathbb{F}}(T-\varepsilon,T;\mathbb{R})\times \mathcal{Z}^{2}_{\mathbb{F}}(T-\varepsilon,T;\mathbb{R}^{d})$, and that \eqref{eq 3.21} holds. Moreover, when $i=1$, \eqref{eq 3.22} coincides with \eqref{eq 3.21}, whereas \eqref{eq 3.23} follows directly from \eqref{eq 3.18} and \eqref{eq 3.22}. Therefore, assertion \textbf{(a)} holds as well. This completes the proof of Proposition \ref{prop 3.3}.
\end{proof}

We next introduce a closed convex constraint set in $\mathcal{S}^{\infty}_{\mathbb{F}}(T-\varepsilon,T;\mathbb{R}^{n})\times \mathcal{Z}^{2}_{\mathbb{F}}(T-\varepsilon,T;\mathbb{R}^{n\times d})$, which will be used to prove the existence and the uniqueness for the mean-field BSDE \eqref{eq 3.1}. Let $C:=R^{(n)}$, where $R^{(n)}$ is defined by \eqref{eq 3.16}, and define
\begin{equation*}
\begin{aligned}
\mathbb{B}_{\varepsilon}(C):=\Big\{(Y,Z)\in \mathcal{S}^{\infty}_{\mathbb{F}}(T-\varepsilon,T;\mathbb{R}^{n})\times \mathcal{Z}^{2}_{\mathbb{F}}(T-\varepsilon,T;\mathbb{R}^{n\times d}):\Vert Y\Vert_{\mathcal{S}^{\infty}_{\mathbb{F}}(T-\varepsilon,T)}+\Vert Z\Vert^{2}_{\mathcal{Z}^{2}_{\mathbb{F}}(T-\varepsilon,T)}\le C\Big\}.
\end{aligned}
\end{equation*}
Then $\mathbb{B}_{\varepsilon}(C)$ is a nonempty closed convex subset of the Banach space $\mathcal{S}^{\infty}_{\mathbb{F}}(T-\varepsilon,T;\mathbb{R}^{n})\times \mathcal{Z}^{2}_{\mathbb{F}}(T-\varepsilon,T;\mathbb{R}^{n\times d})$, equipped with the product norm
\begin{equation*}
\begin{aligned}
\Vert (Y,Z)\Vert:=\Big( \Vert Y\Vert^{2}_{\mathcal{S}^{\infty}_{\mathbb{F}}(T-\varepsilon,T)}+\Vert Z\Vert^{2}_{\mathcal{Z}^{2}_{\mathbb{F}}(T-\varepsilon,T)}\Big)^{\frac{1}{2}}.
\end{aligned}
\end{equation*}

\begin{theorem}\label{th 3.4}
Let $\xi\in L^{\infty}_{\mathcal{F}_{T}}(\Omega;\mathbb{R}^{n})$, and assume that \textbf{(A1)}--\textbf{(A2)} hold. Then there exist constants $\varepsilon_{0}>0$ and $\kappa_{0}>0$, depending only on $n,q,\alpha,\lambda,\rho,\gamma,\widetilde{\gamma},T,\Vert\xi\Vert_{\infty}$, $\Vert\Lambda\Vert_{\mathcal{E}^{\infty}_{q\gamma}(0,T)}$, $\Vert\eta\Vert_{\mathcal{M}^{\infty}_{\mathbb{F}}(0,T)}$, $\Vert\zeta\Vert_{\mathcal{L}^{\infty}_{\mathbb{F}}(0,T)}$, $\Vert\theta\Vert_{\mathcal{Z}^{2}_{\mathbb{F}}(0,T)}$, and the function $\psi(\cdot)$, such that, whenever the parameter $\kappa$ in \textbf{(A1)}--\textbf{(A2)} satisfies $0\le\kappa\le\kappa_{0}$, the mean-field BSDE \eqref{eq 3.1} admits a unique local solution $(Y,Z)\in\mathbb{B}_{\varepsilon_{0}}(C)$ on $[T-\varepsilon_{0},T]$.
\end{theorem}

\begin{proof}
Let $\varepsilon>0$ satisfy \eqref{eq 3.17}, and let $0\le \kappa\le \frac{1}{4(n+1)(p\gamma\vee1)C}$. For any $(\Phi,\Psi)\in \mathbb{B}_{\varepsilon}(C)$, consider the following system of one-dimensional quadratic BSDEs
\begin{equation*}\label{eq 3.40}\tag{3.40}
Y_{t}^{i}=\xi^{i}+\int_{t}^{T}F^{i}(s,Z_{s}^{i})\,ds-\int_{t}^{T}Z_{s}^{i}\,dW_{s},\quad t\in[T-\varepsilon,T],\quad 1\le i\le n,
\end{equation*}

\noindent where the generators $F^{i}$ are defined recursively as in \eqref{eq 3.20}. By Proposition \ref{prop 3.3}, the system \eqref{eq 3.40} admits a unique solution $(Y,Z)\in \mathbb{B}_{\varepsilon}(C)$. Accordingly, we define a mapping
\begin{equation*}
\Theta:\mathbb{B}_{\varepsilon}(C)\longrightarrow \mathbb{B}_{\varepsilon}(C),\qquad \Theta(\Phi,\Psi):=(Y,Z).
\end{equation*}

\noindent It remains to show that $\Theta$ is a contraction on $\mathbb{B}_{\varepsilon}(C)$. To this end, take $(\Phi,\Psi),(\widetilde{\Phi},\widetilde{\Psi})\in\mathbb{B}_{\varepsilon}(C)$. Set
\begin{equation*}
(Y,Z):=\Theta(\Phi,\Psi),\qquad (\widetilde{Y},\widetilde{Z}):=\Theta(\widetilde{\Phi},\widetilde{\Psi}),
\end{equation*}
and, for $t\in[T-\varepsilon,T]$, define
\begin{equation*}
\Delta Y_{t}:=Y_{t}-\widetilde{Y}_{t},\quad \Delta Z_{t}:=Z_{t}-\widetilde{Z}_{t},\quad \Delta \Phi_{t}:=\Phi_{t}-\widetilde{\Phi}_{t},\quad \Delta \Psi_{t}:=\Psi_{t}-\widetilde{\Psi}_{t}.
\end{equation*}

\noindent For later use, given $w\in\mathbb{R}^{d}$ and $H,\widetilde{H}\in\mathbb{R}^{n\times d}$, define $\mathbf{R}(H,\widetilde{H},w;i)\in\mathbb{R}^{n\times d}$ by
\begin{equation*}
\begin{aligned}
\mathbf{R}(H,\widetilde{H},w;i)^{j}:=
\begin{cases}
w, & j=i,\\
H^{j}, & 1\le j\le i-1,\\
\widetilde{H}^{j}, & i+1\le j\le n,
\end{cases}
\end{aligned}
\end{equation*}
that is, the $i$-th row of $\mathbf{R}(H,\widetilde{H},w;i)$ is equal to $w$, while its rows $1,\dots,i-1$ coincide with those of $H$ and its rows $i+1,\dots,n$ coincide with those of $\widetilde{H}$.

Then, for every $1\le i\le n$ and $\tau\in\mathscr{T}[T-\varepsilon,T]$, we have
\begin{equation*}\label{eq 3.41}\tag{3.41}
\Delta Y_{\tau}^{i}=\int_{\tau}^{T}\big(V_{s}^{1,i}+V_{s}^{2,i}\big)\,ds-\int_{\tau}^{T}\Delta Z_{s}^{i}\,dW_{s},
\end{equation*}
where
\begin{equation*}
\begin{aligned}
V_{s}^{1,i}&:=f^{i}\big(s,\Phi_{s},\mathbf{R}(Z_{s},\Psi_{s},Z_{s}^{i};i),\mathbb{P}_{(\Phi_{s},\Psi_{s})}\big)-f^{i}\big(s,\Phi_{s},\mathbf{R}(Z_{s},\Psi_{s},\widetilde{Z}_{s}^{i};i),\mathbb{P}_{(\Phi_{s},\Psi_{s})}\big),\\
V_{s}^{2,i}&:=f^{i}\big(s,\Phi_{s},\mathbf{R}(Z_{s},\Psi_{s},\widetilde{Z}_{s}^{i};i),\mathbb{P}_{(\Phi_{s},\Psi_{s})}\big)-f^{i}\big(s,\widetilde{\Phi}_{s},\mathbf{R}(\widetilde{Z}_{s},\widetilde{\Psi}_{s},\widetilde{Z}_{s}^{i};i),\mathbb{P}_{(\widetilde{\Phi}_{s},\widetilde{\Psi}_{s})}\big).
\end{aligned}
\end{equation*}

\noindent We next note that, for every $1\le i\le n$, the term $V_{s}^{1,i}$ admits the factorization $V_{s}^{1,i}=\Delta Z_{s}^{i}\varpi_{s}^{i}$, where
\begin{equation*}
\varpi_{s}^{i}:=
\begin{cases}
\begin{aligned}
\frac{\big(f^{i}(s,\Phi_{s},\mathbf{R}(Z_{s},\Psi_{s},Z_{s}^{i};i),\mathbb{P}_{(\Phi_{s},\Psi_{s})})-f^{i}(s,\Phi_{s},\mathbf{R}(Z_{s},\Psi_{s},\widetilde{Z}_{s}^{i};i),\mathbb{P}_{(\Phi_{s},\Psi_{s})})\big)(\Delta Z_{s}^{i})^{\mathsf{T}}}{|\Delta Z_{s}^{i}|^{2}}\\
\hspace{2em}\text{if }\ \Delta Z_{s}^{i}\neq 0,
\end{aligned}
\\[0.3em]
0, \hspace{2em}\text{if }\ \Delta Z_{s}^{i}=0.
\end{cases}
\end{equation*}

\noindent Assumption \textbf{(A2)} implies that, for every $1\le i\le n$ and for $d\mathbb{P}\times dt\text{-}a.e.$ $(\omega,s)\in\Omega\times[T-\varepsilon,T]$,
\begin{equation*}
|\varpi_{s}^{i}|\le \psi(|\Phi_{s}|\vee\Vert \Phi_{s}\Vert_{L^{2}(\Omega)})\big(\theta_{s}+2|Z_{s}|+|\widetilde{Z}_{s}|+2|\Psi_{s}|+2\Vert \Psi_{s}\Vert_{L^{2}(\Omega)}\big).
\end{equation*}

\noindent By H\"{o}lder's inequality and the definition of $\mathbb{B}_{\varepsilon}(C)$, we obtain
\begin{equation*}\label{eq 3.42}\tag{3.42}
\Vert\varpi^{i}\Vert_{\mathcal{Z}^{2}_{\mathbb{F}}(T-\varepsilon,T)}^{2}\le \overline{C}:=5\psi(C)^{2}\big(\Vert \theta\Vert_{\mathcal{Z}^{2}_{\mathbb{F}}(0,T)}^{2}+13C\big).
\end{equation*}

\noindent For $1\le i\le n$, define
\begin{equation*}\label{eq 3.43}\tag{3.43}
\widetilde{W}_{t}^{i}:=W_{t}-\int_{0}^{t}\varpi_{s}^{i}{\bm{1}}_{[T-\varepsilon,T]}(s)\,ds,\qquad d\mathbb{Q}^{i}:=\mathscr{E}(\varpi^{i}{\bm{1}}_{[T-\varepsilon,T]}\cdot W)_{0}^{T}\,d\mathbb{P}.
\end{equation*}
Since $\mathbb{E}^{\mathbb{P}}\big[\mathscr{E}(\varpi^{i}{\bm{1}}_{[T-\varepsilon,T]}\cdot W)_{0}^{T}\big]=1$ (see \cite[Theorem 2.3]{K94}), the measure $\mathbb{Q}^{i}$ is a probability measure equivalent to $\mathbb{P}$, and $\widetilde{W}^{i}$ is a Brownian motion under $\mathbb{Q}^{i}$. Therefore, \eqref{eq 3.41} can be rewritten under $\mathbb{Q}^{i}$ as
\begin{equation*}\label{eq 3.44}\tag{3.44}
\Delta Y_{\tau}^{i}+\int_{\tau}^{T}\Delta Z_{s}^{i}\,d\widetilde{W}_{s}^{i}=\int_{\tau}^{T}V_{s}^{2,i}\,ds,\quad \tau\in\mathscr{T}[T-\varepsilon,T],\quad 1\le i\le n.
\end{equation*}

\noindent Since $\Delta Z^{i}\in\mathcal{Z}^{2}_{\mathbb{F}}(T-\varepsilon,T;\mathbb{R}^{d})$, it follows from \eqref{eq 3.42} and Lemma \ref{le 2.6} that $\int_{T-\varepsilon}^{\cdot}\Delta Z_{s}^{i}\,d\widetilde{W}_{s}^{i}$ is a BMO martingale under $\mathbb{Q}^{i}$, and hence square-integrable. Therefore, squaring both sides of \eqref{eq 3.44} and taking conditional expectation under $\mathbb{Q}^{i}$, we obtain
\begin{equation*}\label{eq 3.45}\tag{3.45}
|\Delta Y_{\tau}^{i}|^{2}+\mathbb{E}_{\tau}^{\mathbb{Q}^{i}}\Big[\int_{\tau}^{T}|\Delta Z_{s}^{i}|^{2}\,ds\Big]=\mathbb{E}_{\tau}^{\mathbb{Q}^{i}}\Big[\Big(\int_{\tau}^{T}V_{s}^{2,i}\,ds\Big)^{2}\Big].
\end{equation*}

\noindent Using \textbf{(A2)} and the fact that $(\Phi,\Psi),(\widetilde{\Phi},\widetilde{\Psi})\in\mathbb{B}_{\varepsilon}(C)$, we have, for every $1\le i\le n$ and for $d\mathbb{P}\times dt\text{-}a.e.$ $(\omega,s)\in\Omega\times[T-\varepsilon,T]$,
\begin{equation*}\label{eq 3.46}\tag{3.46}
\begin{aligned}
|V_{s}^{2,i}|\le\psi(C)\Big(2I_{s}^{1,i}\Vert \Delta \Phi\Vert_{\mathcal{S}^{\infty}_{\mathbb{F}}(T-\varepsilon,T)}+I_{s}^{2,i}\sum\limits_{j=1}^{i-1}|\Delta Z_{s}^{j}|+\sqrt{n}\big(I_{s}^{3,i}+\kappa I_{s}^{2,i}\big)\big(|\Delta \Psi_{s}|+\Vert \Delta \Psi_{s}\Vert_{L^{2}(\Omega)}\big)\Big),
\end{aligned}
\end{equation*}
where
\begin{equation*}\label{eq 3.47}\tag{3.47}
\begin{aligned}
I_{s}^{1,i}:=|\theta_{s}|^{1+\alpha}+3|Z_{s}|^{1+\alpha}+5|\widetilde{Z}_{s}|^{1+\alpha}+3|\Psi_{s}|^{1+\alpha}+2|\widetilde{\Psi}_{s}|^{1+\alpha}+\Vert \Psi_{s}\Vert_{L^{2}(\Omega)}^{1+\alpha}+\Vert \widetilde{\Psi}_{s}\Vert_{L^{2}(\Omega)}^{1+\alpha},
\end{aligned}
\end{equation*}
\begin{equation*}\label{eq 3.48}\tag{3.48}
\begin{aligned}
I_{s}^{2,i}:=\theta_{s}+|Z_{s}|+2|\widetilde{Z}_{s}|+|\Psi_{s}|+|\widetilde{\Psi}_{s}|+\Vert \Psi_{s}\Vert_{L^{2}(\Omega)}+\Vert \widetilde{\Psi}_{s}\Vert_{L^{2}(\Omega)},
\end{aligned}
\end{equation*}
and
\begin{equation*}\label{eq 3.49}\tag{3.49}
\begin{aligned}
I_{s}^{3,i}:=|\theta_{s}|^{\alpha}+|Z_{s}|^{\alpha}+2|\widetilde{Z}_{s}|^{\alpha}+|\Psi_{s}|^{\alpha}+|\widetilde{\Psi}_{s}|^{\alpha}+\Vert \Psi_{s}\Vert_{L^{2}(\Omega)}^{\alpha}+\Vert \widetilde{\Psi}_{s}\Vert_{L^{2}(\Omega)}^{\alpha}.
\end{aligned}
\end{equation*}

\noindent Combining \eqref{eq 3.45} and \eqref{eq 3.46}, and then applying H\"{o}lder's and Young's inequalities, we arrive at
\begin{equation*}\label{eq 3.50}\tag{3.50}
\begin{aligned}
&\hspace{2em}|\Delta Y_{\tau}^{i}|^{2}+\mathbb{E}_{\tau}^{\mathbb{Q}^{i}}\Big[\int_{\tau}^{T}|\Delta Z_{s}^{i}|^{2}\,ds\Big]\\
&\le 12\psi(C)^{2}\mathbb{E}_{\tau}^{\mathbb{Q}^{i}}\Big[\Big(\int_{\tau}^{T}I_{s}^{1,i}\,ds\Big)^{2}\Big]\cdot\Vert\Delta \Phi\Vert_{\mathcal{S}^{\infty}_{\mathbb{F}}(T-\varepsilon,T)}^{2}\\
&\hspace{1em}+3n\psi(C)^{2}\mathbb{E}_{\tau}^{\mathbb{Q}^{i}}\Big[\Big(\int_{\tau}^{T}|I_{s}^{2,i}|^{2}\,ds\Big)^{2}\Big]^{\frac{1}{2}}\cdot\sum\limits_{j=1}^{i-1}\mathbb{E}_{\tau}^{\mathbb{Q}^{i}}\Big[\Big(\int_{\tau}^{T}|\Delta Z_{s}^{j}|^{2}\,ds\Big)^{2}\Big]^{\frac{1}{2}}\\
&\hspace{1em}+3n\psi(C)^{2}\mathbb{E}_{\tau}^{\mathbb{Q}^{i}}\Big[\Big(\int_{\tau}^{T}\big(I_{s}^{3,i}+\kappa I_{s}^{2,i}\big)^{2}\,ds\Big)^{2}\Big]^{\frac{1}{2}}\cdot\mathbb{E}_{\tau}^{\mathbb{Q}^{i}}\Big[\Big(\int_{\tau}^{T}\big(|\Delta \Psi_{s}|+\Vert \Delta \Psi_{s}\Vert_{L^{2}(\Omega)}\big)^{2}\,ds\Big)^{2}\Big]^{\frac{1}{2}}\\
&=:A_{1}+A_{2}+A_{3}.
\end{aligned}
\end{equation*}

\noindent We first estimate $A_{1}$. Using \eqref{eq 3.47}, H\"{o}lder's and Young's inequalities, together with Lemmas \ref{le 2.5}--\ref{le 2.6}, there exists a constant $c_{2}>0$, depending only on $\overline{C}$ defined in \eqref{eq 3.42}, such that
\begin{equation*}
\begin{aligned}
&\hspace{2em}\mathbb{E}_{\tau}^{\mathbb{Q}^{i}}\Big[\Big(\int_{\tau}^{T}I_{s}^{1,i}\,ds\Big)^{2}\Big]\\
&\le  \varepsilon^{1-\alpha}\mathbb{E}_{\tau}^{\mathbb{Q}^{i}}\Big[\Big\{\Big(\int_{\tau}^{T}|\theta_{s}|^{2}\,ds\Big)^{\frac{1+\alpha}{2}}+3\Big(\int_{\tau}^{T}|Z_{s}|^{2}\,ds\Big)^{\frac{1+\alpha}{2}}+5\Big(\int_{\tau}^{T}|\widetilde{Z}_{s}|^{2}\,ds\Big)^{\frac{1+\alpha}{2}}+3\Big(\int_{\tau}^{T}|\Psi_{s}|^{2}\,ds\Big)^{\frac{1+\alpha}{2}}\\
&\hspace{6em}+2\Big(\int_{\tau}^{T}|\widetilde{\Psi}_{s}|^{2}\,ds\Big)^{\frac{1+\alpha}{2}}+\Big(\int_{\tau}^{T}\Vert \Psi_{s}\Vert_{L^{2}(\Omega)}^{2}\,ds\Big)^{\frac{1+\alpha}{2}}+\Big(\int_{\tau}^{T}\Vert \widetilde{\Psi}_{s}\Vert_{L^{2}(\Omega)}^{2}\,ds\Big)^{\frac{1+\alpha}{2}}\Big\}^{2}\Big]\\
&\le\varepsilon^{1-\alpha}\Big(350+7\mathbb{E}_{\tau}^{\mathbb{Q}^{i}}\Big[\Big(\int_{\tau}^{T}|\theta_{s}|^{2}\,ds\Big)^{2}\Big]+63\mathbb{E}_{\tau}^{\mathbb{Q}^{i}}\Big[\Big(\int_{\tau}^{T}|Z_{s}|^{2}\,ds\Big)^{2}\Big]+175\mathbb{E}_{\tau}^{\mathbb{Q}^{i}}\Big[\Big(\int_{\tau}^{T}|\widetilde{Z}_{s}|^{2}\,ds\Big)^{2}\Big]\\
&\hspace{2.6em}+63\mathbb{E}_{\tau}^{\mathbb{Q}^{i}}\Big[\Big(\int_{\tau}^{T}|\Psi_{s}|^{2}\,ds\Big)^{2}\Big]+28\mathbb{E}_{\tau}^{\mathbb{Q}^{i}}\Big[\Big(\int_{\tau}^{T}|\widetilde{\Psi}_{s}|^{2}\,ds\Big)^{2}\Big]+7\Vert \Psi\Vert^{4}_{\mathcal{Z}^{2}_{\mathbb{F}}(T-\varepsilon,T)}+7\Vert \widetilde{\Psi}\Vert^{4}_{\mathcal{Z}^{2}_{\mathbb{F}}(T-\varepsilon,T)}\Big)\\
&\le \varepsilon^{1-\alpha}\Big(350+14c_{2}^{4}\Vert\theta\Vert_{\mathcal{Z}^{2}_{\mathbb{F}}(0,T)}^{4}+658c_{2}^{4}C^{2}+14C^{2}\Big).
\end{aligned}
\end{equation*}

\noindent Therefore,
\begin{equation*}\label{eq 3.51}\tag{3.51}
\begin{aligned}
A_{1}\le 168\psi(C)^{2}\varepsilon^{1-\alpha}\Big(25+c_{2}^{4}\Vert\theta\Vert_{\mathcal{Z}^{2}_{\mathbb{F}}(0,T)}^{4}+47c_{2}^{4}C^{2}+C^{2}\Big)\Vert\Delta \Phi\Vert_{\mathcal{S}^{\infty}_{\mathbb{F}}(T-\varepsilon,T)}^{2}.
\end{aligned}
\end{equation*}

\noindent We next estimate $A_{2}$. From \eqref{eq 3.48} and Lemmas \ref{le 2.5}--\ref{le 2.6}, we obtain
\begin{equation*}\label{eq 3.52}\tag{3.52}
\begin{aligned}
&\hspace{2em}\mathbb{E}_{\tau}^{\mathbb{Q}^{i}}\Big[\Big(\int_{\tau}^{T}|I_{s}^{2,i}|^{2}\,ds\Big)^{2}\Big]^{\frac{1}{2}}\\
&\le 7\mathbb{E}_{\tau}^{\mathbb{Q}^{i}}\Big[\Big(\int_{\tau}^{T}|\theta_{s}|^{2}\,ds\Big)^{2}\Big]^{\frac{1}{2}}+7\mathbb{E}_{\tau}^{\mathbb{Q}^{i}}\Big[\Big(\int_{\tau}^{T}|Z_{s}|^{2}\,ds\Big)^{2}\Big]^{\frac{1}{2}}+28\mathbb{E}_{\tau}^{\mathbb{Q}^{i}}\Big[\Big(\int_{\tau}^{T}|\widetilde{Z}_{s}|^{2}\,ds\Big)^{2}\Big]^{\frac{1}{2}}\\
&\hspace{1em}+7\mathbb{E}_{\tau}^{\mathbb{Q}^{i}}\Big[\Big(\int_{\tau}^{T}|\Psi_{s}|^{2}ds\Big)^{2}\Big]^{\frac{1}{2}}+7\mathbb{E}_{\tau}^{\mathbb{Q}^{i}}\Big[\Big(\int_{\tau}^{T}|\widetilde{\Psi}_{s}|^{2}ds\Big)^{2}\Big]^{\frac{1}{2}}+7\Vert \Psi\Vert^{2}_{\mathcal{Z}^{2}_{\mathbb{F}}(T-\varepsilon,T)}+7\Vert \widetilde{\Psi}\Vert^{2}_{\mathcal{Z}^{2}_{\mathbb{F}}(T-\varepsilon,T)}\\
&\le 7\sqrt{2}c_{2}^{2}\Vert\theta\Vert_{\mathcal{Z}^{2}_{\mathbb{F}}(0,T)}^{2}+49\sqrt{2}c_{2}^{2}C+14C.
\end{aligned}
\end{equation*}

\noindent In addition, Lemmas \ref{le 2.5}--\ref{le 2.6} imply
\begin{equation*}\label{eq 3.53}\tag{3.53}
\begin{aligned}
\sum\limits_{j=1}^{i-1}\mathbb{E}_{\tau}^{\mathbb{Q}^{i}}\Big[\Big(\int_{\tau}^{T}|\Delta Z_{s}^{j}|^{2}\,ds\Big)^{2}\Big]^{\frac{1}{2}}\le\sqrt{2}c_{2}^{2}\sum\limits_{j=1}^{i-1}\Vert \Delta Z^{j}\Vert^{2}_{\mathcal{Z}^{2}_{\mathbb{F}}(T-\varepsilon,T)}.
\end{aligned}
\end{equation*}

\noindent Combining \eqref{eq 3.52} and \eqref{eq 3.53}, we conclude that
\begin{equation*}\label{eq 3.54}\tag{3.54}
\begin{aligned}
A_{2}\le 42nc_{2}^{2}\psi(C)^{2}\Big(c_{2}^{2}\Vert\theta\Vert_{\mathcal{Z}^{2}_{\mathbb{F}}(0,T)}^{2}+7c_{2}^{2}C+\sqrt{2}C\Big)\cdot\sum\limits_{j=1}^{i-1}\Vert \Delta Z^{j}\Vert^{2}_{\mathcal{Z}^{2}_{\mathbb{F}}(T-\varepsilon,T)}.
\end{aligned}
\end{equation*}

\noindent It remains to estimate the last term $A_{3}$. From the definition of $I^{3,i}$ in \eqref{eq 3.49}, together with H\"{o}lder's and Young's inequalities, the elementary inequality $x^{2\alpha}\le 1+x^{2}$ for $x\ge0$, and Lemmas \ref{le 2.5}--\ref{le 2.6}, we obtain, with the same constant $c_{2}$ as above,
\begin{equation*}\label{eq 3.55}\tag{3.55}
\begin{aligned}
&\hspace{2em}\mathbb{E}_{\tau}^{\mathbb{Q}^{i}}\Big[\Big(\int_{\tau}^{T}|I_{s}^{3,i}|^{2}\,ds\Big)^{2}\Big]^{\frac{1}{2}}\\
&\le 7\varepsilon^{1-\alpha}\bigg(\mathbb{E}_{\tau}^{\mathbb{Q}^{i}}\Big[\Big(\int_{\tau}^{T}|\theta_{s}|^{2}\,ds\Big)^{2\alpha}\Big]^{\frac{1}{2}}+\mathbb{E}_{\tau}^{\mathbb{Q}^{i}}\Big[\Big(\int_{\tau}^{T}|Z_{s}|^{2}\,ds\Big)^{2\alpha}\Big]^{\frac{1}{2}}+4\mathbb{E}_{\tau}^{\mathbb{Q}^{i}}\Big[\Big(\int_{\tau}^{T}|\widetilde{Z}_{s}|^{2}\,ds\Big)^{2\alpha}\Big]^{\frac{1}{2}}\\
&\hspace{2em}+\mathbb{E}_{\tau}^{\mathbb{Q}^{i}}\Big[\Big(\int_{\tau}^{T}|\Psi_{s}|^{2}\,ds\Big)^{2\alpha}\Big]^{\frac{1}{2}}+\mathbb{E}_{\tau}^{\mathbb{Q}^{i}}\Big[\Big(\int_{\tau}^{T}|\widetilde{\Psi}_{s}|^{2}\,ds\Big)^{2\alpha}\Big]^{\frac{1}{2}}+\Vert \Psi\Vert^{2\alpha}_{\mathcal{Z}^{2}_{\mathbb{F}}(T-\varepsilon,T)}+\Vert \widetilde{\Psi}\Vert^{2\alpha}_{\mathcal{Z}^{2}_{\mathbb{F}}(T-\varepsilon,T)}\bigg)\\
&\le 7\varepsilon^{1-\alpha}\bigg(10+\mathbb{E}_{\tau}^{\mathbb{Q}^{i}}\Big[\Big(\int_{\tau}^{T}|\theta_{s}|^{2}\,ds\Big)^{2}\Big]^{\frac{1}{2}}+\mathbb{E}_{\tau}^{\mathbb{Q}^{i}}\Big[\Big(\int_{\tau}^{T}|Z_{s}|^{2}\,ds\Big)^{2}\Big]^{\frac{1}{2}}+4\mathbb{E}_{\tau}^{\mathbb{Q}^{i}}\Big[\Big(\int_{\tau}^{T}|\widetilde{Z}_{s}|^{2}\,ds\Big)^{2}\Big]^{\frac{1}{2}}\\
&\hspace{2em}+\mathbb{E}_{\tau}^{\mathbb{Q}^{i}}\Big[\Big(\int_{\tau}^{T}|\Psi_{s}|^{2}\,ds\Big)^{2}\Big]^{\frac{1}{2}}+\mathbb{E}_{\tau}^{\mathbb{Q}^{i}}\Big[\Big(\int_{\tau}^{T}|\widetilde{\Psi}_{s}|^{2}\,ds\Big)^{2}\Big]^{\frac{1}{2}}+\Vert \Psi\Vert^{2}_{\mathcal{Z}^{2}_{\mathbb{F}}(T-\varepsilon,T)}+\Vert \widetilde{\Psi}\Vert^{2}_{\mathcal{Z}^{2}_{\mathbb{F}}(T-\varepsilon,T)}\bigg)\\
&\le 7\varepsilon^{1-\alpha}\big(10+\sqrt{2}c_{2}^{2}\Vert\theta\Vert_{\mathcal{Z}^{2}_{\mathbb{F}}(0,T)}^{2}+7\sqrt{2}c_{2}^{2}C+2C\big).
\end{aligned}
\end{equation*}

\noindent Combining \eqref{eq 3.55} with \eqref{eq 3.52}, we deduce
\begin{equation*}\label{eq 3.56}\tag{3.56}
\begin{aligned}
&\hspace{2em}\mathbb{E}_{\tau}^{\mathbb{Q}^{i}}\Big[\Big(\int_{\tau}^{T}\big(I_{s}^{3,i}+\kappa I_{s}^{2,i}\big)^{2}\,ds\Big)^{2}\Big]^{\frac{1}{2}}\\
&\le 2\mathbb{E}_{\tau}^{\mathbb{Q}^{i}}\Big[\Big(\int_{\tau}^{T}|I_{s}^{3,i}|^{2}\,ds\Big)^{2}\Big]^{\frac{1}{2}}+2\kappa^{2}\mathbb{E}_{\tau}^{\mathbb{Q}^{i}}\Big[\Big(\int_{\tau}^{T}|I_{s}^{2,i}|^{2}\,ds\Big)^{2}\Big]^{\frac{1}{2}}\\
&\le 14\varepsilon^{1-\alpha}\big(10+\sqrt{2}c_{2}^{2}\Vert\theta\Vert_{\mathcal{Z}^{2}_{\mathbb{F}}(0,T)}^{2}+7\sqrt{2}c_{2}^{2}C+2C\big)+2\kappa^{2}\big(7\sqrt{2}c_{2}^{2}\Vert\theta\Vert_{\mathcal{Z}^{2}_{\mathbb{F}}(0,T)}^{2}+49\sqrt{2}c_{2}^{2}C+14C\big).
\end{aligned}
\end{equation*}

\noindent Similarly, arguing as in \eqref{eq 3.53}, we have
\begin{equation*}\label{eq 3.57}\tag{3.57}
\begin{aligned}
\mathbb{E}_{\tau}^{\mathbb{Q}^{i}}\Big[\Big(\int_{\tau}^{T}\big(|\Delta \Psi_{s}|+\Vert \Delta \Psi_{s}\Vert_{L^{2}(\Omega)}\big)^{2}\,ds\Big)^{2}\Big]^{\frac{1}{2}}\le 2(\sqrt{2}c_{2}^{2}+1)\Vert \Delta\Psi\Vert^{2}_{\mathcal{Z}^{2}_{\mathbb{F}}(T-\varepsilon,T)}.
\end{aligned}
\end{equation*}

\noindent Substituting \eqref{eq 3.56} and \eqref{eq 3.57} into the definition of $A_{3}$ in \eqref{eq 3.50} yields
\begin{equation*}\label{eq 3.58}\tag{3.58}
\begin{aligned}
A_{3}&\le 84\sqrt{2}n\psi(C)^{2}\varepsilon^{1-\alpha}\big(5\sqrt{2}+c_{2}^{2}\Vert\theta\Vert_{\mathcal{Z}^{2}_{\mathbb{F}}(0,T)}^{2}+7\sqrt{2}c_{2}^{2}C+\sqrt{2}C\big)(\sqrt{2}c_{2}^{2}+1)\Vert \Delta\Psi\Vert^{2}_{\mathcal{Z}^{2}_{\mathbb{F}}(T-\varepsilon,T)}\\
&\hspace{2em}+84\sqrt{2}n\psi(C)^{2}\kappa^{2}\big(c_{2}^{2}\Vert\theta\Vert_{\mathcal{Z}^{2}_{\mathbb{F}}(0,T)}^{2}+7c_{2}^{2}C+\sqrt{2}C\big)(\sqrt{2}c_{2}^{2}+1)\Vert \Delta\Psi\Vert^{2}_{\mathcal{Z}^{2}_{\mathbb{F}}(T-\varepsilon,T)}.
\end{aligned}
\end{equation*}

\noindent Substituting \eqref{eq 3.51}, \eqref{eq 3.54}, and \eqref{eq 3.58} into \eqref{eq 3.50}, we obtain, for every $1\le i\le n$ and $\tau\in\mathscr{T}[T-\varepsilon,T]$,
\begin{equation*}
\begin{aligned}
&\hspace{2em}|\Delta Y_{\tau}^{i}|^{2}+\mathbb{E}_{\tau}^{\mathbb{Q}^{i}}\Big[\int_{\tau}^{T}|\Delta Z_{s}^{i}|^{2}\,ds\Big]\\
&\le R_{3}\varepsilon^{1-\alpha}\Big(\Vert\Delta \Phi\Vert_{\mathcal{S}^{\infty}_{\mathbb{F}}(T-\varepsilon,T)}^{2}+\Vert \Delta\Psi\Vert^{2}_{\mathcal{Z}^{2}_{\mathbb{F}}(T-\varepsilon,T)}\Big)+R_{4}\kappa^{2}\Vert \Delta\Psi\Vert^{2}_{\mathcal{Z}^{2}_{\mathbb{F}}(T-\varepsilon,T)}+R_{5}\sum\limits_{j=1}^{i-1}\Vert \Delta Z^{j}\Vert^{2}_{\mathcal{Z}^{2}_{\mathbb{F}}(T-\varepsilon,T)},
\end{aligned}
\end{equation*}
where
\begin{equation*}
\begin{aligned}
R_{3}&:=168\psi(C)^{2}\Big(25+c_{2}^{4}\Vert\theta\Vert_{\mathcal{Z}^{2}_{\mathbb{F}}(0,T)}^{4}+47c_{2}^{4}C^{2}+C^{2}\\
&\hspace{7em}+n\big(5\sqrt{2}+c_{2}^{2}\Vert\theta\Vert_{\mathcal{Z}^{2}_{\mathbb{F}}(0,T)}^{2}+7\sqrt{2}c_{2}^{2}C+\sqrt{2}C\big)(\sqrt{2}c_{2}^{2}+1)\Big),
\end{aligned}
\end{equation*}
\begin{equation*}
\begin{aligned}
R_{4}:=84\sqrt{2}n\psi(C)^{2}\Big(c_{2}^{2}\Vert\theta\Vert_{\mathcal{Z}^{2}_{\mathbb{F}}(0,T)}^{2}+7c_{2}^{2}C+\sqrt{2}C\Big)(\sqrt{2}c_{2}^{2}+1),
\end{aligned}
\end{equation*}
and
\begin{equation*}
\begin{aligned}
R_{5}:=42nc_{2}^{2}\psi(C)^{2}\Big(c_{2}^{2}\Vert\theta\Vert_{\mathcal{Z}^{2}_{\mathbb{F}}(0,T)}^{2}+7c_{2}^{2}C+\sqrt{2}C\Big).
\end{aligned}
\end{equation*}

\noindent In view of \eqref{eq 3.42}, Lemma \ref{le 2.6} shows that there exists a constant $c_{1}>0$, depending only on $\overline{C}$, such that, for every $1\le i\le n$,
\begin{equation*}\label{eq 3.59}\tag{3.59}
\begin{aligned}
&\hspace{2em}\Vert\Delta Y^{i}\Vert_{\mathcal{S}^{\infty}_{\mathbb{F}}(T-\varepsilon,T)}^{2}+\Vert \Delta Z^{i}\Vert^{2}_{\mathcal{Z}^{2}_{\mathbb{F}}(T-\varepsilon,T)}\\
&\le (1+c_{1}^{-2})\Big[(R_{3}\varepsilon^{1-\alpha}+R_{4}\kappa^{2})\Big(\Vert\Delta \Phi\Vert_{\mathcal{S}^{\infty}_{\mathbb{F}}(T-\varepsilon,T)}^{2}+\Vert \Delta\Psi\Vert^{2}_{\mathcal{Z}^{2}_{\mathbb{F}}(T-\varepsilon,T)}\Big)+R_{5}\sum\limits_{j=1}^{i-1}\Vert \Delta Z^{j}\Vert^{2}_{\mathcal{Z}^{2}_{\mathbb{F}}(T-\varepsilon,T)}\Big].
\end{aligned}
\end{equation*}

\noindent Proceeding by induction on $i$ and using \eqref{eq 3.59}, we obtain, for every $1\le i\le n$,
\begin{equation*}\label{eq 3.60}\tag{3.60}
\begin{aligned}
&\hspace{2em}\sum\limits_{j=1}^{i}\Vert\Delta Y^{j}\Vert_{\mathcal{S}^{\infty}_{\mathbb{F}}(T-\varepsilon,T)}^{2}+\sum\limits_{j=1}^{i}\Vert \Delta Z^{j}\Vert^{2}_{\mathcal{Z}^{2}_{\mathbb{F}}(T-\varepsilon,T)}\\
&\le R_{6}^{(i)}(1+c_{1}^{-2})(R_{3}\varepsilon^{1-\alpha}+R_{4}\kappa^{2})\Big(\Vert\Delta \Phi\Vert_{\mathcal{S}^{\infty}_{\mathbb{F}}(T-\varepsilon,T)}^{2}+\Vert \Delta\Psi\Vert^{2}_{\mathcal{Z}^{2}_{\mathbb{F}}(T-\varepsilon,T)}\Big),
\end{aligned}
\end{equation*}
where $\{R_{6}^{(i)}\}_{i=1}^{n}$ is defined recursively by
\begin{equation*}
\begin{aligned}
R_{6}^{(1)}:=1,\quad \text{and}\quad R_{6}^{(i)}:=R_{6}^{(i-1)}+1+(1+c_{1}^{-2})R_{5}R_{6}^{(i-1)},\quad 2\le i\le n.
\end{aligned}
\end{equation*}

\noindent In particular, taking $i=n$ in \eqref{eq 3.60}, we conclude that
\begin{equation*}
\begin{aligned}
&\hspace{2em}\Vert\Delta Y\Vert_{\mathcal{S}^{\infty}_{\mathbb{F}}(T-\varepsilon,T)}^{2}+\Vert \Delta Z\Vert^{2}_{\mathcal{Z}^{2}_{\mathbb{F}}(T-\varepsilon,T)}\\
&\le R_{6}^{(n)}(1+c_{1}^{-2})(R_{3}\varepsilon^{1-\alpha}+R_{4}\kappa^{2})\Big(\Vert\Delta \Phi\Vert_{\mathcal{S}^{\infty}_{\mathbb{F}}(T-\varepsilon,T)}^{2}+\Vert \Delta\Psi\Vert^{2}_{\mathcal{Z}^{2}_{\mathbb{F}}(T-\varepsilon,T)}\Big).
\end{aligned}
\end{equation*}

\noindent We now choose $\varepsilon_{0}>0$ and $\kappa_{0}>0$ sufficiently small so that $\varepsilon_{0}$ satisfies \eqref{eq 3.17}, $\kappa_{0}$ satisfies the upper bound on $\kappa$ in \eqref{eq 3.18}, and, for every $\kappa\in[0,\kappa_{0}]$, the contraction constant $R_{6}^{(n)}(1+c_{1}^{-2})(R_{3}\varepsilon_{0}^{1-\alpha}+R_{4}\kappa^{2})$ is strictly less than $1$. Hence, the mapping $\Theta$ is a contraction on $\mathbb{B}_{\varepsilon_{0}}(C)$. Therefore, by the Banach fixed-point theorem, $\Theta$ admits a unique fixed point in $\mathbb{B}_{\varepsilon_{0}}(C)$. This fixed point is the unique solution of the mean-field BSDE \eqref{eq 3.1} in $\mathbb{B}_{\varepsilon_{0}}(C)$ on $[T-\varepsilon_{0},T]$. This completes the proof.

\end{proof}

The proof of Theorem \ref{th 3.4} also yields the following uniform version, which will be used in the continuation arguments below. More precisely, for each $R>0$, the constants $\varepsilon_R$, $\kappa_R$, and $C_R$ can be chosen uniformly over all deterministic terminal times and all terminal values with essential-supremum norm at most $R$.

\begin{corollary}\label{cor 3.5}
Assume that \textbf{(A1)}--\textbf{(A2)} hold. Then, for every $R>0$, there exist constants $\varepsilon_R>0$, $\kappa_R>0$, and $C_R>0$, depending only on $n,q,\alpha,\lambda,\rho,\gamma,\widetilde{\gamma},T,R$, $\Vert\Lambda\Vert_{\mathcal{E}^{\infty}_{q\gamma}(0,T)}$, $\Vert\eta\Vert_{\mathcal{M}^{\infty}_{\mathbb{F}}(0,T)}$, $\Vert\zeta\Vert_{\mathcal{L}^{\infty}_{\mathbb{F}}(0,T)}$, $\Vert\theta\Vert_{\mathcal{Z}^{2}_{\mathbb{F}}(0,T)}$, and the function $\psi(\cdot)$, such that, for every deterministic terminal time $\overline{T}\in(0,T]$, every $\chi\in L^{\infty}_{\mathcal{F}_{\overline{T}}}(\Omega;\mathbb{R}^{n})$ satisfying $\Vert\chi\Vert_{\infty}\le R$, every $0<\varepsilon\le\varepsilon_R\wedge\overline{T}$, and every $0\le\kappa\le\kappa_R$, the mean-field BSDE
\begin{equation*}
Y_t=\chi+\int_t^{\overline{T}}f\big(s,Y_s,Z_s,\mathbb{P}_{(Y_s,Z_s)}\big)\,ds-\int_t^{\overline{T}}Z_s\,dW_s,\quad t\in[\overline{T}-\varepsilon,\overline{T}],
\end{equation*}
admits a unique solution $(Y,Z)\in\mathbb{B}^{\overline{T}}_{\varepsilon}(C_R)$, where
\begin{equation*}
\mathbb{B}^{\overline{T}}_{\varepsilon}(C_R):=\Big\{(Y,Z)\in\mathcal{S}^{\infty}_{\mathbb{F}}(\overline{T}-\varepsilon,\overline{T};\mathbb{R}^{n})\times\mathcal{Z}^{2}_{\mathbb{F}}(\overline{T}-\varepsilon,\overline{T};\mathbb{R}^{n\times d}) :\Vert Y\Vert_{\mathcal{S}^{\infty}_{\mathbb{F}}(\overline{T}-\varepsilon,\overline{T})}+\Vert Z\Vert^{2}_{\mathcal{Z}^{2}_{\mathbb{F}}(\overline{T}-\varepsilon,\overline{T})}\le C_R \Big\}.
\end{equation*}
\end{corollary}

The constants in the proof of Theorem \ref{th 3.4} depend on the terminal condition only through its essential-supremum norm. Replacing $\Vert\xi\Vert_{\infty}$ by $R$ and restricting the estimates to any interval $[\overline{T}-\varepsilon,\overline{T}]\subset[0,T]$ does not increase the time-horizon factors or the norms of the structural processes. Hence $\varepsilon_R$, $\kappa_R$, and $C_R$ may be chosen uniformly for all $\overline{T}\in(0,T]$ and all terminal conditions $\chi$ satisfying $\Vert\chi\Vert_{\infty}\le R$.

\medskip
The following three examples illustrate the three alternatives in \textbf{(A1)}, respectively. They also show that the local theory allows nonlinear dependence on $y$ and the law of $Y$, together with structured subquadratic and quadratic interactions involving the other rows of $z$ and the law of $Z$.

\begin{example}\label{ex local-strict}
A strictly self-quadratic mean-field example of type \textbf{(A1)\,(i)}.

For $0\le\kappa\le1$ and $(\omega,t,y,z,\mu)\in\Omega\times[0,T]\times\mathbb{R}^{n}\times\mathbb{R}^{n\times d}\times\mathcal{P}_{2}(\mathbb{R}^{n+n\times d})$, define
\begin{equation*}
\begin{aligned}
f^{i}(t,y,z,\mu):={}&\frac{|W_{t}|}{1+|W_{t}|}+\exp\big(1+|y|^{2}+|m(\mu)|^{2}\big)+\sin\big(y^{i}+m_{i}(\mu)\big)+|z^{i}|^{2}\\
&-\sum\limits_{j=1}^{i-1}|z^{j}|^{2}+\sum\limits_{j=i+1}^{n}\big(|z^{j}|^{\frac{3}{2}}+\kappa|z^{j}|^{2}\big)+r(\mu)^{\frac{3}{2}}+\kappa r(\mu)^{2},\quad 1\le i\le n.
\end{aligned}
\end{equation*}

\noindent Let $\mathfrak{v}:=\mathfrak{v}(y,\mu)$. By \eqref{eq 2.1}, $|m(\mu)|\le\mathfrak{v}$, and hence $\exp\big(1+|y|^{2}+|m(\mu)|^{2}\big)\le\exp\big(1+2\mathfrak{v}^{2}\big)$. Moreover,
\begin{equation*}
\begin{aligned}
e-1\le\frac{|W_{t}|}{1+|W_{t}|}+\exp\big(1+|y|^{2}+|m(\mu)|^{2}\big)+\sin\big(y^{i}+m_{i}(\mu)\big)\le 2+\exp\big(1+2\mathfrak{v}^{2}\big).
\end{aligned}
\end{equation*}
Therefore, \textbf{(A1)\,(i)} holds with $g=f^{i}$, $\alpha=\frac{1}{2}$, $\widetilde{\gamma}=\gamma=2$, $\rho=1$, $\lambda=1$, $\eta_{t}\equiv0$, $\Lambda_{t}\equiv2$, and $\psi(s):=2(1+s)\exp\big(1+2s^{2}\big)$, $s\ge0$.

To verify \textbf{(A2)}, set $\mathfrak{u}:=\mathfrak{u}(y,\bar y,\mu,\bar\mu)$. By \eqref{eq 2.1} and the mean-value theorem,
\begin{equation*}
\begin{aligned}
&\hspace{2em}\big|\exp\big(1+|y|^{2}+|m(\mu)|^{2}\big)-\exp\big(1+|\bar y|^{2}+|m(\bar\mu)|^{2}\big)\big|\\
&\le 2\mathfrak{u}\exp\big(1+2\mathfrak{u}^{2}\big)\Big(|y-\bar y|+W_{2}(\mu_{1},\bar\mu_{1})\Big),
\end{aligned}
\end{equation*}
while
\begin{equation*}
\big|\sin\big(y^{i}+m_{i}(\mu)\big)-\sin\big(\bar y^{i}+m_{i}(\bar\mu)\big)\big|\le|y-\bar y|+W_{2}(\mu_{1},\bar\mu_{1}).
\end{equation*}
Taking $\theta_{t}\equiv1$, write $\Theta_{t,\beta}:=\Theta_{t,\beta}(z,\bar z,\mu,\bar\mu)$ for $\beta\in\{\frac{1}{2},1,\frac{3}{2}\}$, for brevity. By \eqref{eq 2.1}--\eqref{eq 2.3}, using also $\big||a|^{2}-|b|^{2}\big|\le(|a|+|b|)|a-b|$, we obtain
\begin{equation*}
\begin{aligned}
&\hspace{2em}|f^{i}(t,y,z,\mu)-f^{i}(t,\bar y,\bar z,\bar\mu)|\\
&\le\Big(2\mathfrak{u}\exp\big(1+2\mathfrak{u}^{2}\big)+1\Big)\Big(|y-\bar y|+W_{2}(\mu_{1},\bar\mu_{1})\Big)+\Theta_{t,1}\sum\limits_{j=1}^{i}|z^{j}-\bar z^{j}|\\
&\hspace{2em}+\Big(\frac{3}{2}\Theta_{t,\frac{1}{2}}+\kappa\Theta_{t,1}\Big)\Big(\sum\limits_{j=i+1}^{n}|z^{j}-\bar z^{j}|+W_{2}(\mu_{2},\bar\mu_{2})\Big).
\end{aligned}
\end{equation*}
Since $\psi(\mathfrak{u})\ge2\mathfrak{u}\exp\big(1+2\mathfrak{u}^{2}\big)+1$, $\psi(\mathfrak{u})\ge\frac{3}{2}$, and $\Theta_{t,\frac{3}{2}}\ge1$, the preceding estimate implies that $f=(f^{1},\dots,f^{n})^{\mathsf{T}}$ satisfies \textbf{(A2)} with $\alpha=\frac{1}{2}$, uniformly for $0\le\kappa\le1$.

Consequently, for every $\xi\in L^{\infty}_{\mathcal{F}_{T}}(\Omega;\mathbb{R}^{n})$, Theorem \ref{th 3.4} yields constants $\varepsilon_{0}>0$ and $\kappa_{0}\in(0,1]$ such that, for every $0\le\kappa\le\kappa_{0}$, the corresponding mean-field BSDE \eqref{eq 3.1} admits a unique solution in $\mathbb{B}_{\varepsilon_{0}}(C)$ on $[T-\varepsilon_{0},T]$.
\end{example}

\begin{example}\label{ex local-general}
A generally self-quadratic mean-field example of type \textbf{(A1)\,(ii)}.

For $0\le\kappa\le1$ and $(\omega,t,y,z,\mu)\in\Omega\times[0,T]\times\mathbb{R}^{n}\times\mathbb{R}^{n\times d}\times\mathcal{P}_{2}(\mathbb{R}^{n+n\times d})$, define
\begin{equation*}
\begin{aligned}
f^{i}(t,y,z,\mu):={}&\arctan(|W_{t}|)+\cosh\big(1+|y|^{2}+|m(\mu)|^{2}\big)+2|z^{i}|^{2}+2r(\mu)^{\frac{4}{3}}\\
&+\Big(1+\cosh\big(1+|y|^{2}+|m(\mu)|^{2}\big)+\sum\limits_{j=1}^{i-1}|z^{j}|+\kappa\sum\limits_{j=i+1}^{n}|z^{j}|+\kappa r(\mu)\Big)|z^{i}|,\quad 1\le i\le n.
\end{aligned}
\end{equation*}

\noindent Let $\mathfrak{v}:=\mathfrak{v}(y,\mu)$. Since $\arctan(|W_{t}|)\le\frac{\pi}{2}$ and $|m(\mu)|\le\mathfrak{v}$ by \eqref{eq 2.1}, condition \textbf{(A1)\,(ii)} holds with $\alpha=\frac{1}{3}$, $\gamma=4$, $\rho=2$, $\lambda=1$, $\zeta_{t}\equiv2$, $\theta_{t}\equiv1$, and
\begin{equation*}
\psi(s):=(6+\sqrt{n})(1+s)\Big(1+\cosh\big(1+3s^{2}\big)\Big),\quad s\ge0.
\end{equation*}
Indeed, the terms independent of $z$ are bounded by $\zeta_{t}+\psi(\mathfrak{v})+\rho r(\mu)^{1+\alpha}$, and the coefficient multiplying $|z^{i}|$ is bounded by $\Xi^{i}(t,y,z,\mu)$.

To verify \textbf{(A2)}, set $\mathfrak{u}:=\mathfrak{u}(y,\bar y,\mu,\bar\mu)$. By \eqref{eq 2.1} and the mean-value theorem,
\begin{equation*}
\begin{aligned}
&\hspace{2em}\big|\cosh\big(1+|y|^{2}+|m(\mu)|^{2}\big)-\cosh\big(1+|\bar y|^{2}+|m(\bar\mu)|^{2}\big)\big|\\
&\le 2\mathfrak{u}\sinh\big(1+2\mathfrak{u}^{2}\big)\Big(|y-\bar y|+W_{2}(\mu_{1},\bar\mu_{1})\Big).
\end{aligned}
\end{equation*}
Moreover, \eqref{eq 2.1} and \eqref{eq 2.3} give
\begin{equation*}
\big|r(\mu)^{\frac{4}{3}}-r(\bar\mu)^{\frac{4}{3}}\big|\le\frac{4}{3}\Big(r(\mu)^{\frac{1}{3}}+r(\bar\mu)^{\frac{1}{3}}\Big)W_{2}(\mu_{2},\bar\mu_{2}).
\end{equation*}
For brevity, write $\Theta_{t,\beta}:=\Theta_{t,\beta}(z,\bar z,\mu,\bar\mu)$ for $\beta\in\{\frac{1}{3},1,\frac{4}{3}\}$. Since $x\le1+x^{\frac{4}{3}}$ for $x\ge0$, we have $1+|z^{i}|\le2\Theta_{t,\frac{4}{3}}$. Using also $\sum_{j\ne i}|\bar z^{j}|\le\sqrt{n}|\bar z|$ and $0\le\kappa\le1$, we obtain
\begin{equation*}
\begin{aligned}
&\hspace{2em}|f^{i}(t,y,z,\mu)-f^{i}(t,\bar y,\bar z,\bar\mu)|\\
&\le 4\mathfrak{u}\sinh\big(1+2\mathfrak{u}^{2}\big)\Theta_{t,\frac{4}{3}}\Big(|y-\bar y|+W_{2}(\mu_{1},\bar\mu_{1})\Big)+\Big(4+\cosh\big(1+2\mathfrak{u}^{2}\big)+\sqrt{n}\Big)\Theta_{t,1}\sum\limits_{j=1}^{i}|z^{j}-\bar z^{j}|\\
&\hspace{1em}+\Big(\frac{8}{3}\Theta_{t,\frac{1}{3}}+\kappa\Theta_{t,1}\Big)\Big(\sum\limits_{j=i+1}^{n}|z^{j}-\bar z^{j}|+W_{2}(\mu_{2},\bar\mu_{2})\Big).
\end{aligned}
\end{equation*}
Since the chosen $\psi$ satisfies $\psi(\mathfrak{u})\ge4\mathfrak{u}\sinh\big(1+2\mathfrak{u}^{2}\big)$, $\psi(\mathfrak{u})\ge4+\cosh\big(1+2\mathfrak{u}^{2}\big)+\sqrt{n}$, and $\psi(\mathfrak{u})\ge\frac{8}{3}$, these estimates show that $f=(f^{1},\dots,f^{n})^{\mathsf{T}}$ satisfies \textbf{(A2)} with $\alpha=\frac{1}{3}$ and $\theta_{t}\equiv1$, uniformly for $0\le\kappa\le1$.

Consequently, for every $\xi\in L^{\infty}_{\mathcal{F}_{T}}(\Omega;\mathbb{R}^{n})$, Theorem \ref{th 3.4} yields constants $\varepsilon_{0}>0$ and $\kappa_{0}\in(0,1]$ such that, for every $0\le\kappa\le\kappa_{0}$, the corresponding mean-field BSDE \eqref{eq 3.1} admits a unique solution in $\mathbb{B}_{\varepsilon_{0}}(C)$ on $[T-\varepsilon_{0},T]$.
\end{example}

\begin{example}\label{ex local-linear}
A mean-field example of type \textbf{(A1)\,(iii)} with linear growth in $z^{i}$.

For $0\le\kappa\le1$ and $(\omega,t,y,z,\mu)\in\Omega\times[0,T]\times\mathbb{R}^{n}\times\mathbb{R}^{n\times d}\times\mathcal{P}_{2}(\mathbb{R}^{n+n\times d})$, define
\begin{equation*}
\begin{aligned}
f^{i}(t,y,z,\mu):={}&\tanh(|W_{t}|)+1+|y|^{6}+|m(\mu)|^{6}+\frac{y^{i}+m_{i}(\mu)}{1+\big|y^{i}+m_{i}(\mu)\big|}+2|z^{i}|\\
&+\sum\limits_{j\ne i}\big(2|z^{j}|^{\frac{5}{3}}+\kappa|z^{j}|^{2}\big)+2r(\mu)^{\frac{5}{3}}+\kappa r(\mu)^{2},\quad 1\le i\le n.
\end{aligned}
\end{equation*}

\noindent Let $\mathfrak{v}:=\mathfrak{v}(y,\mu)$. Since $0\le\tanh(|W_{t}|)\le1$, $\big|x/(1+|x|)\big|\le1$, and $|m(\mu)|\le\mathfrak{v}$ by \eqref{eq 2.1}, we have
\begin{equation*}
\begin{aligned}
|f^{i}(t,y,z,\mu)|\le 3+2\mathfrak{v}^{6}+2|z^{i}|+\sum\limits_{j\ne i}\big(2|z^{j}|^{\frac{5}{3}}+\kappa|z^{j}|^{2}\big)+2r(\mu)^{\frac{5}{3}}+\kappa r(\mu)^{2}.
\end{aligned}
\end{equation*}
Hence \textbf{(A1)\,(iii)} holds with $\alpha=\frac{2}{3}$, $\rho=2$, $\eta_{t}\equiv3$, and $\psi(s):=8(1+s^{6})$, $s\ge0$.

To verify \textbf{(A2)}, set $\mathfrak{u}:=\mathfrak{u}(y,\bar y,\mu,\bar\mu)$. By \eqref{eq 2.1} and the mean-value theorem,
\begin{equation*}
\begin{aligned}
\big||y|^{6}-|\bar y|^{6}\big|+\big||m(\mu)|^{6}-|m(\bar\mu)|^{6}\big|\le6\mathfrak{u}^{5}\big(|y-\bar y|+W_{2}(\mu_{1},\bar\mu_{1})\big).
\end{aligned}
\end{equation*}
Moreover, since the function $x\mapsto x/(1+|x|)$ is $1$-Lipschitz, the difference of the corresponding fractional terms is bounded by $|y-\bar y|+W_{2}(\mu_{1},\bar\mu_{1})$.

Taking $\theta_{t}\equiv1$, we suppress the arguments $(z,\bar z,\mu,\bar\mu)$ of $\Theta_{t,\beta}$ for brevity. By \eqref{eq 2.1}--\eqref{eq 2.3}, using also $x^{\frac{2}{3}}\le1+x$ and $\big||a|^{2}-|b|^{2}\big|\le(|a|+|b|)|a-b|$, we obtain
\begin{equation*}
\begin{aligned}
&\hspace{2em}|f^{i}(t,y,z,\mu)-f^{i}(t,\bar y,\bar z,\bar\mu)|\\
&\le(6\mathfrak{u}^{5}+1)\Big(|y-\bar y|+W_{2}(\mu_{1},\bar\mu_{1})\Big)+\Big(\frac{20}{3}+\kappa\Big)\Theta_{t,1}\sum\limits_{j=1}^{i-1}|z^{j}-\bar z^{j}|+2\Theta_{t,1}|z^{i}-\bar z^{i}|\\
&\hspace{2em}+\Big(\frac{10}{3}\Theta_{t,\frac{2}{3}}+\kappa\Theta_{t,1}\Big)\Big(\sum\limits_{j=i+1}^{n}|z^{j}-\bar z^{j}|+W_{2}(\mu_{2},\bar\mu_{2})\Big).
\end{aligned}
\end{equation*}
Since $6\mathfrak{u}^{5}+1\le8(1+\mathfrak{u}^{6})=\psi(\mathfrak{u})$, $\frac{20}{3}+\kappa\le\frac{23}{3}<8$, and $\Theta_{t,\frac{5}{3}}\ge1$, these estimates show that $f=(f^{1},\dots,f^{n})^{\mathsf{T}}$ satisfies \textbf{(A2)} with $\alpha=\frac{2}{3}$, uniformly for $0\le\kappa\le1$.

Consequently, for every $\xi\in L^{\infty}_{\mathcal{F}_{T}}(\Omega;\mathbb{R}^{n})$, Theorem \ref{th 3.4} yields constants $\varepsilon_{0}>0$ and $\kappa_{0}\in(0,1]$ such that, for every $0\le\kappa\le\kappa_{0}$, the corresponding mean-field BSDE \eqref{eq 3.1} admits a unique solution in $\mathbb{B}_{\varepsilon_{0}}(C)$ on $[T-\varepsilon_{0},T]$.
\end{example}

\section{Global well-posedness with bounded terminal values}

In this section, we establish several global well-posedness results for the mean-field BSDE \eqref{eq 3.1} with a bounded terminal value. We first introduce a Lyapunov condition for the full system, which yields the uniform \emph{a priori} estimate needed to continue the local solutions obtained in Section~3. Let $\xi\in L^{\infty}_{\mathcal{F}_{T}}(\Omega;\mathbb{R}^{n})$, and let the generator $f=f(\omega,t,y,z,\mu):\Omega\times[0,T]\times\mathbb{R}^{n}\times\mathbb{R}^{n\times d}\times\mathcal{P}_{2}(\mathbb{R}^{n+n\times d})\rightarrow\mathbb{R}^{n}$ be $\mathbb{F}$-progressively measurable for every fixed $(y,z,\mu)\in\mathbb{R}^{n}\times\mathbb{R}^{n\times d}\times\mathcal{P}_{2}(\mathbb{R}^{n+n\times d})$.

Motivated by the Lyapunov approach to multi-dimensional quadratic BSDE systems (see, e.g., \cite{XZ18}), we impose the following condition adapted to the present mean-field setting.

\medskip
\noindent\textbf{(B1)} There exist a function $H\in C^{2}(\mathbb{R}^{n};[0,+\infty))$, constants $c_{H}>0$, $C_{H}\ge0$, $\delta_{H}>0$, and $K_{H}\ge0$, and a process $\ell^{H}\in\mathcal{M}^{\infty}_{\mathbb{F}}(0,T)$ such that the following conditions hold.

\smallskip
\noindent (i) $H(y)\ge c_{H}|y|^{2}-C_{H}$ for all $y\in\mathbb{R}^{n}$.

\smallskip
\noindent (ii) For $d\mathbb{P}\times dt\text{-}a.e.$ $(\omega,t)\in\Omega\times[0,T]$, and for all $y\in\mathbb{R}^{n}$, $z\in\mathbb{R}^{n\times d}$, and $\mu\in\mathcal{P}_{2}(\mathbb{R}^{n+n\times d})$ satisfying $\int_{\mathbb{R}^{n}}H(x)\,\mu_{1}(dx)<+\infty$,
\begin{equation*}
\begin{aligned}
&\hspace{2em}\frac{1}{2}D^{2}H(y):zz^{\mathsf{T}}-DH(y)\cdot f(t,y,z,\mu)\\
&\ge\delta_{H}|z|^{2}-\ell^{H}_{t}-K_{H}\Big(H(y)+\int_{\mathbb{R}^{n}}H(x)\,\mu_{1}(dx)\Big).
\end{aligned}
\end{equation*}
Here $DH$ and $D^{2}H$ denote the gradient and the Hessian of $H$, respectively, and $D^{2}H(y):zz^{\mathsf{T}}:=\sum_{i,j=1}^{n}\partial_{ij}H(y)\,z^{i}(z^{j})^{\mathsf{T}}$.

\medskip
Before establishing our first global well-posedness result, we derive the following uniform \emph{a priori} estimate under \textbf{(B1)}, which provides the bounds needed for the continuation argument.

\begin{proposition}\label{prop 4.1}
Let $\xi\in L^{\infty}_{\mathcal{F}_{T}}(\Omega;\mathbb{R}^{n})$, and assume that \textbf{(B1)} holds. For $r\in(0,T]$, suppose that the mean-field BSDE \eqref{eq 3.1} admits a solution $(Y,Z)\in\mathcal{S}^{\infty}_{\mathbb{F}}(T-r,T;\mathbb{R}^{n})\times\mathcal{Z}^{2}_{\mathbb{F}}(T-r,T;\mathbb{R}^{n\times d})$ on $[T-r,T]$. Set
\begin{equation*}\label{eq 4.1}\tag{4.1}
\begin{aligned}
&K_{\xi}^{H}:=\Vert H(\xi)\Vert_{\infty},\qquad K_{\ell}^{H}:=\Vert\ell^{H}\Vert_{\mathcal{M}^{\infty}_{\mathbb{F}}(0,T)},\qquad K_{0}^{H}:=\big(K_{\xi}^{H}+K_{\ell}^{H}\big)e^{2K_{H}T},\\
&J_{Y}^{H}:=\frac{K_{0}^{H}+C_{H}}{c_{H}},\qquad J_{Z}^{H}:=\frac{K_{\xi}^{H}+K_{\ell}^{H}+2K_{H}TK_{0}^{H}}{\delta_{H}},\qquad J^{H}:=\sqrt{J_{Y}^{H}}+J_{Z}^{H}.
\end{aligned}
\end{equation*}
Then
\begin{equation*}\label{eq 4.2}\tag{4.2}
\begin{aligned}
\Vert Y\Vert_{\mathcal{S}^{\infty}_{\mathbb{F}}(T-r,T)}^{2}\le J_{Y}^{H},\qquad \Vert Z\Vert_{\mathcal{Z}^{2}_{\mathbb{F}}(T-r,T)}^{2}\le J_{Z}^{H},\qquad \Vert Y\Vert_{\mathcal{S}^{\infty}_{\mathbb{F}}(T-r,T)}+\Vert Z\Vert_{\mathcal{Z}^{2}_{\mathbb{F}}(T-r,T)}^{2}\le J^{H}.
\end{aligned}
\end{equation*}
In particular, the bounds in \eqref{eq 4.2} are independent of $r$.
\end{proposition}

\begin{proof}
For brevity, write $f_{s}:=f\big(s,Y_{s},Z_{s},\mathbb{P}_{(Y_{s},Z_{s})}\big)$. Since $Y$ is bounded and $H\in C^{2}(\mathbb{R}^{n})$, both $DH$ and $D^{2}H$ are bounded on the range of $Y$. In particular, setting $M_{H}:=\sup_{|y|\le\Vert Y\Vert_{\mathcal{S}^{\infty}_{\mathbb{F}}(T-r,T)}}|DH(y)|$, we have
\begin{equation*}
\mathbb{E}\Big[\int_{T-r}^{T}|DH(Y_{s})Z_{s}|^{2}\,ds\Big]\le M_{H}^{2}\mathbb{E}\Big[\int_{T-r}^{T}|Z_{s}|^{2}\,ds\Big]<+\infty.
\end{equation*}
Consequently, the process $\big(\int_{T-r}^{t}DH(Y_{s})Z_{s}\,dW_{s}\big)_{t\in[T-r,T]}$ is a square-integrable martingale.

Let $\tau\in\mathscr{T}[T-r,T]$. Applying It\^{o}'s formula to $H(Y)$ on $[\tau,T]$ and taking conditional expectations with respect to $\mathcal{F}_{\tau}$, we obtain
\begin{equation*}\label{eq 4.3}\tag{4.3}
H(Y_{\tau})+\mathbb{E}_{\tau}\Bigg[\int_{\tau}^{T}\Big\{\frac{1}{2}D^{2}H(Y_{s}):Z_{s}Z_{s}^{\mathsf{T}}-DH(Y_{s})\cdot f_{s}\Big\}\,ds\Bigg]=\mathbb{E}_{\tau}[H(\xi)].
\end{equation*}
Since $Y$ is bounded, the first marginal $\mathbb{P}_{Y_{s}}$ of $\mathbb{P}_{(Y_{s},Z_{s})}$ has a finite $H$-moment, and $\int_{\mathbb{R}^{n}}H(x)\,\mathbb{P}_{Y_{s}}(dx)=\mathbb{E}[H(Y_{s})]$. Therefore, by \textbf{(B1)(ii)} and the definitions of $K_{\xi}^{H}$ and $K_{\ell}^{H}$,
\begin{equation*}\label{eq 4.4}\tag{4.4}
H(Y_{\tau})+\delta_{H}\mathbb{E}_{\tau}\Big[\int_{\tau}^{T}|Z_{s}|^{2}\,ds\Big]\le K_{\xi}^{H}+K_{\ell}^{H}+K_{H}\mathbb{E}_{\tau}\Big[\int_{\tau}^{T}H(Y_{s})\,ds\Big]+K_{H}\int_{\tau}^{T}\mathbb{E}[H(Y_{s})]\,ds.
\end{equation*}

For $t\in[T-r,T]$, set $u(t):=\sup_{s\in[t,T]}\Vert H(Y_{s})\Vert_{\infty}$. Taking $\tau=t$ in \eqref{eq 4.4}, dropping the nonnegative term involving $Z$, and using $\mathbb{E}_{t}[H(Y_{s})]\le\Vert H(Y_{s})\Vert_{\infty}\le u(s)$ and $\mathbb{E}[H(Y_{s})]\le u(s)$, we obtain
\begin{equation*}
\Vert H(Y_{t})\Vert_{\infty}\le K_{\xi}^{H}+K_{\ell}^{H}+2K_{H}\int_{t}^{T}u(s)\,ds.
\end{equation*}
Taking the supremum over $t'\in[t,T]$ and applying the backward Gronwall inequality, we obtain
\begin{equation*}\label{eq 4.5}\tag{4.5}
u(t)\le\big(K_{\xi}^{H}+K_{\ell}^{H}\big)e^{2K_{H}(T-t)}\le K_{0}^{H},\quad t\in[T-r,T].
\end{equation*}
By \textbf{(B1)(i)}, $|Y_{t}|^{2}\le\big(H(Y_{t})+C_{H}\big)/c_{H}$. Hence \eqref{eq 4.5}, together with the continuity of $Y$, yields
\begin{equation*}
\Vert Y\Vert_{\mathcal{S}^{\infty}_{\mathbb{F}}(T-r,T)}^{2}\le\frac{K_{0}^{H}+C_{H}}{c_{H}}=J_{Y}^{H}.
\end{equation*}

Finally, returning to \eqref{eq 4.4}, dropping $H(Y_{\tau})\ge0$, and using \eqref{eq 4.5}, we obtain, for every $\tau\in\mathscr{T}[T-r,T]$,
\begin{equation*}\label{eq 4.6}\tag{4.6}
\delta_{H}\mathbb{E}_{\tau}\Big[\int_{\tau}^{T}|Z_{s}|^{2}\,ds\Big]\le K_{\xi}^{H}+K_{\ell}^{H}+2K_{H}K_{0}^{H}(T-\tau)\le K_{\xi}^{H}+K_{\ell}^{H}+2K_{H}TK_{0}^{H}.
\end{equation*}
Taking the $L^{\infty}$-norm and then the supremum over $\tau\in\mathscr{T}[T-r,T]$ gives
\begin{equation*}
\Vert Z\Vert_{\mathcal{Z}^{2}_{\mathbb{F}}(T-r,T)}^{2}\le\frac{K_{\xi}^{H}+K_{\ell}^{H}+2K_{H}TK_{0}^{H}}{\delta_{H}}=J_{Z}^{H}.
\end{equation*}
The last estimate in \eqref{eq 4.2} follows directly from the definitions of $J_{Y}^{H}$, $J_{Z}^{H}$, and $J^{H}$. This completes the proof.
\end{proof}

Combining Corollary \ref{cor 3.5} with Proposition \ref{prop 4.1}, we obtain the following global well-posedness result.

\begin{theorem}\label{th 4.2}
Let $\xi\in L^{\infty}_{\mathcal{F}_{T}}(\Omega;\mathbb{R}^{n})$, and assume that \textbf{(A1)}--\textbf{(A2)} and \textbf{(B1)} hold. Suppose, moreover, that there exists $\kappa_{H}>0$ such that the Lyapunov data $H,c_{H},C_{H},\delta_{H},K_{H},\ell^{H}$ in \textbf{(B1)} can be chosen independently of $\kappa\in[0,\kappa_{H}]$. Then there exists $\kappa_{1}\in(0,\kappa_{H}]$, depending only on $q$, the data in \textbf{(A1)}--\textbf{(A2)}, the Lyapunov data in \textbf{(B1)}, $\kappa_{H}$, and $\Vert\xi\Vert_{\infty}$, such that, for every $0\le\kappa\le\kappa_{1}$, the mean-field BSDE \eqref{eq 3.1} admits a unique global solution $(Y,Z)\in\mathcal{S}^{\infty}_{\mathbb{F}}(0,T;\mathbb{R}^{n})\times\mathcal{Z}^{2}_{\mathbb{F}}(0,T;\mathbb{R}^{n\times d})$. Moreover, the estimates in \eqref{eq 4.2} hold with $r=T$.
\end{theorem}

\begin{proof}
Let $J_{Y}^{H}$, $J_{Z}^{H}$, and $J^{H}$ denote the uniform constants provided by Proposition \ref{prop 4.1}. By the assumption that the Lyapunov data can be chosen independently of $\kappa$, these constants are independent of both the continuation interval and $\kappa\in[0,\kappa_{H}]$. Set $R_{H}:=1+\sqrt{J_{Y}^{H}}$. By \textbf{(B1)(i)} and \eqref{eq 4.1},
\begin{equation*}
\Vert\xi\Vert_{\infty}^{2}\le\frac{K_{\xi}^{H}+C_{H}}{c_{H}}\le J_{Y}^{H},
\end{equation*}
so that $\Vert\xi\Vert_{\infty}<R_{H}$. Applying Corollary \ref{cor 3.5} with terminal bound $R_{H}$, let $\varepsilon_{R_{H}}>0$ and $\kappa_{R_{H}}>0$ be the corresponding constants, and set $\kappa_{\mathrm{e}}:=\kappa_{H}\wedge\kappa_{R_{H}}$.

We first prove the existence. Fix $0\le\kappa\le\kappa_{\mathrm{e}}$, let $N:=\lceil T/\varepsilon_{R_{H}}\rceil$, and set $t_{k}:=(T-k\varepsilon_{R_{H}})\vee0$ for $0\le k\le N$. Then $t_{0}=T$, $t_{N}=0$, and $t_{k-1}-t_{k}\le\varepsilon_{R_{H}}$ for every $1\le k\le N$.

Since $\Vert\xi\Vert_{\infty}<R_{H}$, Corollary \ref{cor 3.5} gives a solution on $[t_{1},T]$. Proposition \ref{prop 4.1} then yields $\Vert Y_{t_{1}}\Vert_{\infty}\le\sqrt{J_{Y}^{H}}<R_{H}$. Suppose that, for some $1\le k\le N-1$, a solution has been constructed on $[t_{k},T]$. Applying Proposition \ref{prop 4.1} on this interval gives $\Vert Y_{t_{k}}\Vert_{\infty}\le\sqrt{J_{Y}^{H}}<R_{H}$. Hence Corollary \ref{cor 3.5}, with terminal time $t_{k}$ and terminal value $Y_{t_{k}}$, yields a solution on $[t_{k+1},t_{k}]$. Pasting this local solution with the previously constructed one gives a solution on $[t_{k+1},T]$. Since the extended solution belongs to $\mathcal{S}^{\infty}_{\mathbb{F}}(t_{k+1},T;\mathbb{R}^{n})\times\mathcal{Z}^{2}_{\mathbb{F}}(t_{k+1},T;\mathbb{R}^{n\times d})$, Proposition \ref{prop 4.1} applies again and yields the same uniform bound at $t_{k+1}$. Proceeding inductively, we obtain a solution on $[t_{N},T]=[0,T]$. Proposition \ref{prop 4.1} with $r=T$ yields the estimates in \eqref{eq 4.2} on the whole interval.

We now prove the uniqueness. Let $(Y,Z)$ and $(\widetilde{Y},\widetilde{Z})$ be two global solutions in $\mathcal{S}^{\infty}_{\mathbb{F}}(0,T;\mathbb{R}^{n})\times\mathcal{Z}^{2}_{\mathbb{F}}(0,T;\mathbb{R}^{n\times d})$. By Proposition \ref{prop 4.1},
\begin{equation*}
\begin{aligned}
\Vert Y\Vert_{\mathcal{S}^{\infty}_{\mathbb{F}}(0,T)}+\Vert Z\Vert_{\mathcal{Z}^{2}_{\mathbb{F}}(0,T)}^{2}\le J^{H},\qquad \Vert\widetilde{Y}\Vert_{\mathcal{S}^{\infty}_{\mathbb{F}}(0,T)}+\Vert\widetilde{Z}\Vert_{\mathcal{Z}^{2}_{\mathbb{F}}(0,T)}^{2}\le J^{H}.
\end{aligned}
\end{equation*}
The same estimates therefore hold on every subinterval of $[0,T]$.

Repeating the difference estimates \eqref{eq 3.41}--\eqref{eq 3.60} on an arbitrary interval $[a,b]\subset[0,T]$, with $(\Phi,\Psi)=(Y,Z)$, $(\widetilde{\Phi},\widetilde{\Psi})=(\widetilde{Y},\widetilde{Z})$, and the common bound $C$ in those estimates replaced by $J^{H}$, we obtain a constant $\Gamma_{H}>0$, depending only on $J^{H}$ and the fixed data in \textbf{(A2)}, such that, whenever $b-a\le1$ and $Y_{b}=\widetilde{Y}_{b}$,
\begin{equation*}\label{eq 4.7}\tag{4.7}
D_{a,b}\le\Gamma_{H}\Big((b-a)^{1-\alpha}+\kappa^{2}\Big)D_{a,b},
\end{equation*}
where $D_{a,b}:=\Vert Y-\widetilde{Y}\Vert_{\mathcal{S}^{\infty}_{\mathbb{F}}(a,b)}^{2}+\Vert Z-\widetilde{Z}\Vert_{\mathcal{Z}^{2}_{\mathbb{F}}(a,b)}^{2}$. Indeed, the process norms entering the difference estimates on $[a,b]$ are bounded by their corresponding norms on $[0,T]$, and $\kappa$ enters the resulting bound only through the explicit term $\kappa^{2}$. Thus $\Gamma_{H}$ is independent of $a$, $b$, and $\kappa\in[0,\kappa_{\mathrm{e}}]$.

Choose $\varepsilon_{\mathrm{u}}\in(0,1]$ and $\kappa_{\mathrm{u}}>0$ sufficiently small such that $\Gamma_{H}\big(\varepsilon_{\mathrm{u}}^{1-\alpha}+\kappa_{\mathrm{u}}^{2}\big)<1$, and define $\kappa_{1}:=\kappa_{\mathrm{e}}\wedge\kappa_{\mathrm{u}}$. Fix $0\le\kappa\le\kappa_{1}$, let $M:=\lceil T/\varepsilon_{\mathrm{u}}\rceil$, and set $s_{j}:=(T-j\varepsilon_{\mathrm{u}})\vee0$ for $0\le j\le M$.

On $[s_{1},T]$, the two solutions have the same terminal value $\xi$, and hence \eqref{eq 4.7} implies $D_{s_{1},T}=0$. Thus they coincide on $[s_{1},T]$. Suppose that they coincide on $[s_{j},T]$ for some $1\le j\le M-1$. Then $Y_{s_{j}}=\widetilde{Y}_{s_{j}}$, and another application of \eqref{eq 4.7} on $[s_{j+1},s_{j}]$ shows that they coincide on this interval as well. By backward induction, $(Y,Z)=(\widetilde{Y},\widetilde{Z})$ on $[0,T]$. This completes the proof.
\end{proof}

The following two-dimensional example illustrates Theorem \ref{th 4.2} with an explicit Lyapunov function.

\begin{example}\label{ex lyapunov}
Let $n=2$ and $d=1$, and set $\sigma(x):=\tanh(x)$. For $\mu\in\mathcal{P}_{2}(\mathbb{R}^{2+2\times1})$ and $1\le i\le2$, define
\begin{equation*}
m_{i}^{\sigma}(\mu):=\int_{\mathbb{R}}\sigma(x)\,\mu_{1}^{i}(dx),\qquad r_{i}^{\sigma}(\mu):=\int_{\mathbb{R}}\sigma(v)\,\mu_{2}^{i}(dv).
\end{equation*}
For $i\in\{1,2\}$, write $\bar{i}:=3-i$. Let $a_{i}\ge0$ and $\gamma_{i}>0$, and let $c_{i},\delta_{i},b_{ij},d_{ij},u_{ij},v_{ij},w_{i}\in\mathbb{R}$, $1\le i,j\le2$, be constants. Let $\vartheta^{1}$ and $\vartheta^{2}$ be bounded real-valued $\mathbb{F}$-progressively measurable processes. For $0\le\kappa\le1$, define
\begin{equation*}
\begin{aligned}
f_{\kappa}^{i}(t,y,z,\mu):={}&-a_{i}y^{i}+c_{i}\sigma(y^{\bar{i}})+\sum\limits_{j=1}^{2}\Big(b_{ij}m_{j}^{\sigma}(\mu)+d_{ij}r_{j}^{\sigma}(\mu)\Big)+\delta_{i}\sigma(z^{\bar{i}})\\
&+\Big(\vartheta_{t}^{i}+\sum\limits_{j=1}^{2}u_{ij}m_{j}^{\sigma}(\mu)+\kappa\sum\limits_{j=1}^{2}v_{ij}r_{j}^{\sigma}(\mu)+\kappa w_{i}\sigma(z^{\bar{i}})\Big)z^{i}+\frac{\gamma_{i}}{2}|z^{i}|^{2},\quad 1\le i\le2.
\end{aligned}
\end{equation*}

\noindent Since $|\sigma|\le1$ and $\sigma$ is $1$-Lipschitz, for all $\mu,\bar{\mu}\in\mathcal{P}_{2}(\mathbb{R}^{2+2\times1})$ and $1\le i\le2$,
\begin{equation*}
\begin{aligned}
|m_{i}^{\sigma}(\mu)|\vee|r_{i}^{\sigma}(\mu)|\le1,\qquad |m_{i}^{\sigma}(\mu)-m_{i}^{\sigma}(\bar{\mu})|\le W_{2}(\mu_{1},\bar{\mu}_{1}),\qquad |r_{i}^{\sigma}(\mu)-r_{i}^{\sigma}(\bar{\mu})|\le W_{2}(\mu_{2},\bar{\mu}_{2}).
\end{aligned}
\end{equation*}

Let $\gamma:=\gamma_{1}\vee\gamma_{2}$ and $\vartheta_{\ast}:=\max_{1\le i\le2}\mathop{\rm esssup}_{(\omega,t)\in\Omega\times[0,T]}|\vartheta_{t}^{i}|$. For $1\le i\le2$, write
\begin{equation*}
f_{\kappa}^{i}(t,y,z,\mu)=-a_{i}y^{i}+B_{i}(t,y,z,\mu)+L_{i}(t,y,z,\mu)z^{i}+\frac{\gamma_{i}}{2}|z^{i}|^{2},
\end{equation*}
where
\begin{equation*}
\begin{aligned}
B_{i}(t,y,z,\mu)&:=c_{i}\sigma(y^{\bar{i}})+\sum\limits_{j=1}^{2}\Big(b_{ij}m_{j}^{\sigma}(\mu)+d_{ij}r_{j}^{\sigma}(\mu)\Big)+\delta_{i}\sigma(z^{\bar{i}}),\\
L_{i}(t,y,z,\mu)&:=\vartheta_{t}^{i}+\sum\limits_{j=1}^{2}u_{ij}m_{j}^{\sigma}(\mu)+\kappa\sum\limits_{j=1}^{2}v_{ij}r_{j}^{\sigma}(\mu)+\kappa w_{i}\sigma(z^{\bar{i}}).
\end{aligned}
\end{equation*}
Set
\begin{equation*}
\begin{aligned}
&A_{\ast}:=\max_{1\le i\le2}a_{i},\qquad B_{\ast}:=\max_{1\le i\le2}\Big\{|c_{i}|+|\delta_{i}|+\sum\limits_{j=1}^{2}\big(|b_{ij}|+|d_{ij}|\big)\Big\},\\
&L_{\ast}:=\vartheta_{\ast}+\max_{1\le i\le2}\Big\{\sum\limits_{j=1}^{2}\big(|u_{ij}|+|v_{ij}|\big)+|w_{i}|\Big\}.
\end{aligned}
\end{equation*}
Then $|B_{i}|\le B_{\ast}$ and $|L_{i}|\le L_{\ast}$ for $d\mathbb{P}\times dt\text{-}a.e.$ $(\omega,t)$, uniformly for $0\le\kappa\le1$. Set $C:=1+A_{\ast}+B_{\ast}+L_{\ast}+\gamma$.

Let $\mathfrak{v}:=\mathfrak{v}(y,\mu)$. Since $|y^{i}|\le\mathfrak{v}$, we have
\begin{equation*}
|f_{\kappa}^{i}(t,y,z,\mu)|\le A_{\ast}\mathfrak{v}+B_{\ast}+L_{\ast}|z^{i}|+\frac{\gamma}{2}|z^{i}|^{2}.
\end{equation*}
Take $\alpha=\frac{1}{2}$, $\lambda=0$, $\rho=1$, $\zeta_{t}\equiv C$, $\theta_{t}\equiv1$, and $\psi(s):=C(1+s)$ for $s\ge0$. Since $B_{\ast}+A_{\ast}\mathfrak{v}\le\zeta_{t}+\psi(\mathfrak{v})$ and $L_{\ast}\le\psi(\mathfrak{v})\le\Xi^{i}(t,y,z,\mu)$, the preceding bound gives \textbf{(A1)\,(ii)}.

To verify \textbf{(A2)}, set $\mathfrak{u}:=\mathfrak{u}(y,\bar y,\mu,\bar\mu)$ and $D_{k}:=W_{2}(\mu_{k},\bar\mu_{k})$ for $k=1,2$. Write $\Theta_{t,\nu}:=\Theta_{t,\nu}(z,\bar z,\mu,\bar\mu)$ for $\nu\in\{\frac{1}{2},1,\frac{3}{2}\}$. Since $\theta_{t}\equiv1$, we have $\Theta_{t,\nu}\ge1$ and $\Theta_{t,1}\ge|z|+|\bar z|$. Also, $|\bar z^{i}|\le\Theta_{t,\frac{3}{2}}$ by $x\le1+x^{\frac{3}{2}}$ for $x\ge0$.

Write $B_{i},L_{i}$ and $\bar B_{i},\bar L_{i}$ for the coefficients evaluated at $(t,y,z,\mu)$ and $(t,\bar y,\bar z,\bar\mu)$, respectively. The Lipschitz bounds give $|B_{i}-\bar B_{i}|\le B_{\ast}\big(|y-\bar y|+D_{1}+D_{2}+|z^{\bar{i}}-\bar z^{\bar{i}}|\big)$ and $|L_{i}-\bar L_{i}|\le L_{\ast}\big(D_{1}+\kappa(D_{2}+|z^{\bar{i}}-\bar z^{\bar{i}}|)\big)$. Using $L_{i}z^{i}-\bar L_{i}\bar z^{i}=L_{i}(z^{i}-\bar z^{i})+(L_{i}-\bar L_{i})\bar z^{i}$ and $\big||z^{i}|^{2}-|\bar z^{i}|^{2}\big|\le(|z^{i}|+|\bar z^{i}|)|z^{i}-\bar z^{i}|$, we obtain
\begin{equation*}
\begin{aligned}
&\hspace{2em}|f_{\kappa}^{i}(t,y,z,\mu)-f_{\kappa}^{i}(t,\bar y,\bar z,\bar\mu)|\\
&\le(A_{\ast}+B_{\ast}+L_{\ast})\Theta_{t,\frac{3}{2}}\big(|y-\bar y|+D_{1}\big)+\Big(B_{\ast}+L_{\ast}+\frac{\gamma}{2}\Big)\Theta_{t,1}\sum\limits_{j=1}^{i}|z^{j}-\bar z^{j}|\\
&\hspace{1em}+(B_{\ast}+L_{\ast})\big(\Theta_{t,\frac{1}{2}}+\kappa\Theta_{t,1}\big)\Big(\sum\limits_{j=i+1}^{2}|z^{j}-\bar z^{j}|+D_{2}\Big).
\end{aligned}
\end{equation*}
The increment in $z^{\bar{i}}$ belongs to the sum over $j\le i$ when $i=2$, where we use $\kappa\le1$, and to the sum over $j>i$ when $i=1$. Since $C\le\psi(\mathfrak{u})$ and $C$ bounds the three constants multiplying the weighted increments, \textbf{(A2)} holds uniformly for $0\le\kappa\le1$.

To verify \textbf{(B1)}, fix $\beta>\gamma$ and set $H_{\beta}(y):=\cosh(\beta y^{1})+\cosh(\beta y^{2})-2$. Since $\cosh(x)-1\ge x^{2}/2$, we have $H_{\beta}(y)\ge\frac{\beta^{2}}{2}|y|^{2}$ for every $y\in\mathbb{R}^{2}$. Hence \textbf{(B1)(i)} holds with $c_{H}=\beta^{2}/2$ and $C_{H}=0$.

A direct computation gives
\begin{equation*}
\begin{aligned}
&\hspace{2em}\frac{1}{2}D^{2}H_{\beta}(y):zz^{\mathsf{T}}-DH_{\beta}(y)\cdot f_{\kappa}(t,y,z,\mu)\\
&=\sum\limits_{i=1}^{2}\Bigg[\Big(\frac{\beta^{2}}{2}\cosh(\beta y^{i})-\frac{\beta\gamma_{i}}{2}\sinh(\beta y^{i})\Big)|z^{i}|^{2}+\beta a_{i}y^{i}\sinh(\beta y^{i})-\beta\sinh(\beta y^{i})B_{i}-\beta\sinh(\beta y^{i})L_{i}z^{i}\Bigg].
\end{aligned}
\end{equation*}
Set $c_{\beta}:=\frac{\beta}{2}(\beta-\gamma)>0$. Using $a_{i}y^{i}\sinh(\beta y^{i})\ge0$, $|\sinh(\beta y^{i})|\le\cosh(\beta y^{i})$, and Young's inequality, we obtain
\begin{equation*}
\begin{aligned}
&\hspace{2em}\frac{1}{2}D^{2}H_{\beta}(y):zz^{\mathsf{T}}-DH_{\beta}(y)\cdot f_{\kappa}(t,y,z,\mu)\\
&\ge c_{\beta}\sum\limits_{i=1}^{2}\cosh(\beta y^{i})|z^{i}|^{2}-\beta B_{\ast}\sum\limits_{i=1}^{2}\cosh(\beta y^{i})-\beta L_{\ast}\sum\limits_{i=1}^{2}\cosh(\beta y^{i})|z^{i}|\\
&\ge \frac{c_{\beta}}{2}\sum\limits_{i=1}^{2}\cosh(\beta y^{i})|z^{i}|^{2}-\Big(\beta B_{\ast}+\frac{\beta^{2}L_{\ast}^{2}}{2c_{\beta}}\Big)\sum\limits_{i=1}^{2}\cosh(\beta y^{i})\\
&\ge \frac{c_{\beta}}{2}|z|^{2}-\mathfrak{C}_{\beta}\big(H_{\beta}(y)+2\big),
\end{aligned}
\end{equation*}
where $\mathfrak{C}_{\beta}:=\beta B_{\ast}+\frac{\beta^{2}L_{\ast}^{2}}{2c_{\beta}}$. Since $H_{\beta}\ge0$, the last estimate implies \textbf{(B1)(ii)} with $\delta_{H}:=c_{\beta}/2$, $K_{H}:=\mathfrak{C}_{\beta}$, and $\ell_{t}^{H}:=2\mathfrak{C}_{\beta}$ for $t\in[0,T]$. The process $\ell^{H}$ is constant, hence belongs to $\mathcal{M}^{\infty}_{\mathbb{F}}(0,T)$, and all the Lyapunov data are independent of $\kappa\in[0,1]$.

By Theorem \ref{th 4.2} with $\kappa_{H}=1$, for every $\xi\in L^{\infty}_{\mathcal{F}_{T}}(\Omega;\mathbb{R}^{2})$ there exists $\kappa_{1}\in(0,1]$ such that, for every $0\le\kappa\le\kappa_{1}$, the mean-field BSDE \eqref{eq 3.1} with generator $f_{\kappa}$ admits a unique global solution $(Y,Z)\in\mathcal{S}^{\infty}_{\mathbb{F}}(0,T;\mathbb{R}^{2})\times\mathcal{Z}^{2}_{\mathbb{F}}(0,T;\mathbb{R}^{2\times1})$.
\end{example}

\smallskip
We next consider a different structural condition leading to global solvability, under which different components of the system may satisfy different one-sided growth conditions.

\medskip
\noindent\textbf{(B2)} There exist three pairwise disjoint subsets $\mathcal{I}_{1},\mathcal{I}_{2},\mathcal{I}_{3}\subset\{1,\dots,n\}$, any of which may be empty, such that $\mathcal{I}_{1}\,{\cup}\,\mathcal{I}_{2}\,{\cup}\,\mathcal{I}_{3}=\{1,\dots,n\}.$ Moreover, for every $1\le i\le n$, the following condition corresponding to the class containing $i$ holds.

\smallskip
\noindent (i) If $i\in\mathcal{I}_{1}$, let $g(t,y,z,\mu)$ be either $f^{i}(t,y,z,\mu)$ or $-f^{i}(t,\mathcal{S}_{i}^{y}(y),\mathcal{S}_{i}^{z}(z),\mathcal{S}_{i\sharp}\mu)$. Then, for $d\mathbb{P}\times dt\text{-}a.e.$ $(\omega,t)\in\Omega\times[0,T]$, and for all $y\in\mathbb{R}^{n}$, $z\in\mathbb{R}^{n\times d}$, and $\mu\in\mathcal{P}_{2}(\mathbb{R}^{n+n\times d})$,
\begin{equation*}
\begin{aligned}
&\frac{\widetilde{\gamma}}{2}|z^{i}|^{2}-\zeta_{t}-L\big(|y|\vee W_{2}(\mu_{1},\delta_{0})\big)-\rho\sum\limits_{j\in\mathcal{I}_{1}}\big(|z^{j}|^{1+\alpha}+ W_{2}(\mu_{2}^{j},\delta_{0})^{1+\alpha}\big)\\
&\hspace{-1em}\le g(t,y,z,\mu)\le \zeta_{t}+L\big(|y|\vee W_{2}(\mu_{1},\delta_{0})\big){\mathbf{1}}_{\{y^{i}>0\}}+\psi\big(|y|\vee W_{2}(\mu_{1},\delta_{0})\big){\mathbf{1}}_{\{y^{i}<0\}}\\
&\hspace{7em}+\rho\sum\limits_{j\in\mathcal{I}_{1}}\big(|z^{j}|^{1+\alpha}+ W_{2}(\mu_{2}^{j},\delta_{0})^{1+\alpha}\big)+\frac{\gamma}{2}|z^{i}|^{2}.
\end{aligned}
\end{equation*}

\noindent (ii) If $i\in \mathcal{I}_{2}$, then, for $d\mathbb{P}\times dt\text{-}a.e.$ $(\omega,t)\in\Omega\times[0,T]$, and for all $y\in \mathbb{R}^{n},$ $z\in \mathbb{R}^{n\times d},$ and $\mu\in \mathcal{P}_{2}(\mathbb{R}^{n+n\times d}),$
\begin{equation*}
\begin{aligned}
&-L\big(|y|\vee W_{2}(\mu_{1},\delta_{0})\big){\mathbf{1}}_{\{y^{i}<0\}}-\psi\big(|y|\vee W_{2}(\mu_{1},\delta_{0})\big){\mathbf{1}}_{\{y^{i}>0\}}-\widetilde{\chi}^{i}(t,y,z,\mu)\\
&\hspace{2em}\le f^{i}(t,y,z,\mu)\le L\big(|y|\vee W_{2}(\mu_{1},\delta_{0})\big){\mathbf{1}}_{\{y^{i}>0\}}+\psi\big(|y|\vee W_{2}(\mu_{1},\delta_{0})\big){\mathbf{1}}_{\{y^{i}<0\}}+\widetilde{\chi}^{i}(t,y,z,\mu),
\end{aligned}
\end{equation*}
where
\begin{equation*}
\begin{aligned}
\widetilde{\chi}^{i}(t,y,z,\mu):=\zeta_{t}+\!\Big(\theta_{t}+\psi\big(|y|\vee W_{2}(\mu_{1},\delta_{0})\big)+\!\lambda\sum\limits_{j=1}^{i-1}|z^{j}|+\!\rho\!\!\!\sum_{j=i+1}^{n}|z^{j}|^{\alpha}\!+\rho W_{2}(\mu_{2},\delta_{0})^{\alpha}\Big)|z^{i}|+\frac{\gamma}{2}|z^{i}|^{2}.
\end{aligned}
\end{equation*}

\noindent (iii) If $i\in \mathcal{I}_{3}$, then, for $d\mathbb{P}\times dt\text{-}a.e.$ $(\omega,t)\in\Omega\times[0,T]$, and for all $y\in \mathbb{R}^{n},$ $z\in \mathbb{R}^{n\times d},$ and $\mu\in \mathcal{P}_{2}(\mathbb{R}^{n+n\times d}),$
\begin{equation*}
\begin{aligned}
&-L\big(|y|\vee W_{2}(\mu_{1},\delta_{0})\big){\mathbf{1}}_{\{y^{i}<0\}}-\psi\big(|y|\vee W_{2}(\mu_{1},\delta_{0})\big){\mathbf{1}}_{\{y^{i}>0\}}-\widetilde{\aleph}^{i}(t,z,\mu)\\
&\hspace{2em}\le f^{i}(t,y,z,\mu)\le L\big(|y|\vee W_{2}(\mu_{1},\delta_{0})\big){\mathbf{1}}_{\{y^{i}>0\}}+\psi\big(|y|\vee W_{2}(\mu_{1},\delta_{0})\big){\mathbf{1}}_{\{y^{i}<0\}}+\widetilde{\aleph}^{i}(t,z,\mu),
\end{aligned}
\end{equation*}
where
\begin{equation*}
\begin{aligned}
\widetilde{\aleph}^{i}(t,z,\mu):=\zeta_{t}+\rho\sum\limits_{j\in\mathcal{I}_{3}}|z^{j}|+\rho \sum\limits_{j\in\mathcal{I}_{3}}W_{2}(\mu^{j}_{2},\delta_{0}).
\end{aligned}
\end{equation*}

The next proposition provides the uniform estimate for $Y$ needed in the corresponding continuation argument.

\begin{proposition}\label{prop 4.3}
Let $\xi\in L^{\infty}_{\mathcal{F}_{T}}(\Omega;\mathbb{R}^{n})$ and assume that \textbf{(B2)} holds. Let $r\in(0,T]$ and suppose that the mean-field BSDE \eqref{eq 3.1} admits a solution $(Y,Z)\in\mathcal{S}^{\infty}_{\mathbb{F}}(T-r,T;\mathbb{R}^{n})\times\mathcal{Z}^{2}_{\mathbb{F}}(T-r,T;\mathbb{R}^{n\times d})$ on $[T-r,T]$. Then there exists a constant $\widetilde{J}>0$, depending only on $n,\alpha,\lambda,L,\rho,\gamma,\widetilde{\gamma},T,\Vert\xi\Vert_{\infty}$, and $\Vert\zeta\Vert_{\mathcal{L}^{\infty}_{\mathbb{F}}(0,T)}$, but not on $r$, such that
\begin{equation*}
\Vert Y\Vert_{\mathcal{S}^{\infty}_{\mathbb{F}}(T-r,T)}\le \widetilde{J}.
\end{equation*}
\end{proposition}

\begin{proof}
Set $J_{1}:=\Vert\xi\Vert_{\infty}$ and $J_{2}:=\Vert\zeta\Vert_{\mathcal{L}^{\infty}_{\mathbb{F}}(0,T)}$. Let $n_{k}:=|\mathcal{I}_{k}|$ for $k=1,2,3$, so that $n_{1}+n_{2}+n_{3}=n$. For $k=1,2,3$, let $Y^{\mathcal{I}_{k}}:=(Y^{j})_{j\in\mathcal{I}_{k}}$ denote the corresponding subvector of $Y$, with the convention that all sums and norms associated with an empty set vanish. By the componentwise sign transformation in Remark \ref{re 3.1}, we may assume, without loss of generality, that \textbf{(B2)(i)} is written in the direct form $g=f^{i}$.

\smallskip
\noindent\textbf{(a)} Suppose first that $n_{1}\ge1$ and fix $i\in\mathcal{I}_{1}$. By \textbf{(B2)(i)}, for $d\mathbb{P}\times dt\text{-}a.e.$ $(\omega,t)\in\Omega\times[T-r,T]$,
\begin{equation*}\label{eq 4.8}\tag{4.8}
\begin{aligned}
\operatorname{sgn}(Y_{t}^{i})f^{i}(t,Y_{t},Z_{t},\mathbb{P}_{(Y_{t},Z_{t})})\le \zeta_{t}+L|Y_{t}|+L\Vert Y_{t}\Vert_{L^{2}(\Omega)}+\rho\sum\limits_{j\in\mathcal{I}_{1}}\big(|Z_{t}^{j}|^{1+\alpha}+ \Vert Z_{t}^{j}\Vert_{L^{2}(\Omega)}^{1+\alpha}\big)+\frac{\gamma}{2}|Z_{t}^{i}|^{2},
\end{aligned}
\end{equation*}
and
\begin{equation*}\label{eq 4.9}\tag{4.9}
\begin{aligned}
f^{i}(t,Y_{t},Z_{t},\mathbb{P}_{(Y_{t},Z_{t})})\ge \frac{\widetilde{\gamma}}{2}|Z_{t}^{i}|^{2}-\zeta_{t}-L|Y_{t}|-L\Vert Y_{t}\Vert_{L^{2}(\Omega)}-\rho\sum\limits_{j\in\mathcal{I}_{1}}\big(|Z_{t}^{j}|^{1+\alpha}+ \Vert Z_{t}^{j}\Vert_{L^{2}(\Omega)}^{1+\alpha}\big).
\end{aligned}
\end{equation*}

\noindent Applying the corresponding exponential estimate from \cite[Lemma A.2\,(i)]{FH23} to \eqref{eq 4.8}, we obtain, for every $i\in\mathcal{I}_{1}$ and every $t\in[T-r,T]$,
\begin{equation*}\label{eq 4.10}\tag{4.10}
\begin{aligned}
\exp\big(\gamma|Y_{t}^{i}|\big)&\le\exp\Big(\gamma(J_{1}+J_{2}) + 2L\gamma\int_{t}^{T}\Vert Y\Vert_{\mathcal{S}^{\infty}_{\mathbb{F}}(s,T)}\,ds\Big)\\
&\hspace{1em}\times\mathbb{E}_{t}\Big[\exp\Big(\rho\gamma\sum_{j\in\mathcal{I}_{1}}\int_{t}^{T}|Z_{s}^{j}|^{1+\alpha}\,ds\Big)\Big]\exp\Big(\rho\gamma\sum_{j\in\mathcal{I}_{1}}\int_{t}^{T}\Vert Z_{s}^{j}\Vert_{L^{2}(\Omega)}^{1+\alpha}\,ds\Big).
\end{aligned}
\end{equation*}

\noindent Set $\vartheta:=\frac{\widetilde{\gamma}}{9}\wedge\frac{\gamma}{48n_{1}}>0$. Starting from \eqref{eq 4.9} and arguing as in \cite[Lemma A.2\,(ii)]{FH23}, we obtain, for every $i\in\mathcal{I}_{1}$ and every $t\in[T-r,T]$,
\begin{equation*}
\begin{aligned}
\mathbb{E}_{t}\Big[\exp\Big(\frac{\widetilde{\gamma}\vartheta}{2}\int_{t}^{T}|Z_{s}^{i}|^{2}\,ds\Big)\Big]&\le\exp\Big(6\vartheta\Vert Y^{i}\Vert_{\mathcal{S}^{\infty}_{\mathbb{F}}(t,T)}+3\vartheta J_{2}+6\vartheta L\int_{t}^{T}\Vert Y\Vert_{\mathcal{S}^{\infty}_{\mathbb{F}}(s,T)}\,ds\Big)\\
&\hspace{0.5em}\times\mathbb{E}_{t}\Big[\exp\Big(3\vartheta\rho\sum_{j\in\mathcal{I}_{1}}\int_{t}^{T}|Z_{s}^{j}|^{1+\alpha}\,ds\Big)\Big]\exp\Big(3\vartheta\rho\sum_{j\in\mathcal{I}_{1}}\int_{t}^{T}\Vert Z_{s}^{j}\Vert_{L^{2}(\Omega)}^{1+\alpha}\,ds\Big).
\end{aligned}
\end{equation*}

\noindent By H\"{o}lder's inequality,
\begin{equation*}\label{eq 4.11}\tag{4.11}
\begin{aligned}
\mathbb{E}_{t}\Big[\exp\Big(\frac{\widetilde{\gamma}\vartheta}{2n_{1}}\sum_{j\in\mathcal{I}_{1}}\int_{t}^{T}|Z_{s}^{j}|^{2}\,ds\Big)\Big]&\le\exp\Big(6\vartheta\sum_{j\in\mathcal{I}_{1}}\Vert Y^{j}\Vert_{\mathcal{S}^{\infty}_{\mathbb{F}}(t,T)}+3\vartheta J_{2}+6\vartheta L\int_{t}^{T}\Vert Y\Vert_{\mathcal{S}^{\infty}_{\mathbb{F}}(s,T)}\,ds\Big)\\
&\hspace{-1.7em}\times\mathbb{E}_{t}\Big[\exp\Big(3\vartheta\rho\sum_{j\in\mathcal{I}_{1}}\int_{t}^{T}|Z_{s}^{j}|^{1+\alpha}\,ds\Big)\Big]\exp\Big(3\vartheta\rho\sum_{j\in\mathcal{I}_{1}}\int_{t}^{T}\Vert Z_{s}^{j}\Vert_{L^{2}(\Omega)}^{1+\alpha}\,ds\Big).
\end{aligned}
\end{equation*}

\noindent By Young's inequality, for every $j\in\mathcal{I}_{1}$ and every $s\in[t,T]$,
\begin{equation*}\label{eq 4.12}\tag{4.12}
\begin{aligned}
3\vartheta\rho\,|Z_{s}^{j}|^{1+\alpha}\le\frac{\widetilde{\gamma}\vartheta}{8n_{1}}\,|Z_{s}^{j}|^{2}+\widetilde{C}_{n_{1},\vartheta,\rho,\alpha,\widetilde{\gamma}}\quad\text{and}\quad3\vartheta\rho\,\Vert Z_{s}^{j}\Vert_{L^{2}(\Omega)}^{1+\alpha}\le\frac{\widetilde{\gamma}\vartheta}{8n_{1}}\,\Vert Z_{s}^{j}\Vert_{L^{2}(\Omega)}^{2}+\widetilde{C}_{n_{1},\vartheta,\rho,\alpha,\widetilde{\gamma}},
\end{aligned}
\end{equation*}
where
\begin{equation*}
\widetilde{C}_{n_{1},\vartheta,\rho,\alpha,\widetilde{\gamma}}:=\frac{1-\alpha}{2}\Big(\frac{1+\alpha}{2}\Big)^{\frac{1+\alpha}{1-\alpha}}(3\vartheta\rho)^{\frac{2}{1-\alpha}}\Big(\frac{8n_{1}}{\widetilde{\gamma}\vartheta}\Big)^{\frac{1+\alpha}{1-\alpha}}.
\end{equation*}

\noindent Since $Y$ is bounded, $Z\in\mathcal{Z}^{2}_{\mathbb{F}}(T-r,T;\mathbb{R}^{n\times d})$, and $0\le\alpha<1$, Young's inequality and Lemma \ref{le 2.3} ensure that the exponential moment on the left-hand side of \eqref{eq 4.11} is finite. Taking expectations in \eqref{eq 4.11} and using \eqref{eq 4.12} together with Jensen's and H\"{o}lder's inequalities, we absorb the resulting moment term and obtain, for every $t\in[T-r,T]$,
\begin{equation*}\label{eq 4.13}\tag{4.13}
\begin{aligned}
&\hspace{2em}\mathbb{E}\Big[\exp\Big(\frac{\widetilde{\gamma}\vartheta}{2n_{1}}\sum_{j\in\mathcal{I}_{1}}\int_{t}^{T}|Z_{s}^{j}|^{2}\,ds\Big)\Big]\\
&\le\exp\Big(12\vartheta\sum_{j\in\mathcal{I}_{1}}\Vert Y^{j}\Vert_{\mathcal{S}^{\infty}_{\mathbb{F}}(t,T)}+6\vartheta J_{2}+4n_{1}\widetilde{C}_{n_{1},\vartheta,\rho,\alpha,\widetilde{\gamma}}T+12\vartheta L\int_{t}^{T}\Vert Y\Vert_{\mathcal{S}^{\infty}_{\mathbb{F}}(s,T)}\,ds\Big).
\end{aligned}
\end{equation*}

\noindent Returning to \eqref{eq 4.11} and using \eqref{eq 4.12}--\eqref{eq 4.13} together with H\"{o}lder's and Jensen's inequalities, we obtain the corresponding conditional estimate by the same absorption argument
\begin{equation*}\label{eq 4.14}\tag{4.14}
\begin{aligned}
&\hspace{2em}\mathbb{E}_{t}\Big[\exp\Big(\frac{\widetilde{\gamma}\vartheta}{2n_{1}}\sum_{j\in\mathcal{I}_{1}}\int_{t}^{T}|Z_{s}^{j}|^{2}\,ds\Big)\Big]\\
&\le\exp\Big(12\vartheta\sum_{j\in\mathcal{I}_{1}}\Vert Y^{j}\Vert_{\mathcal{S}^{\infty}_{\mathbb{F}}(t,T)}+6\vartheta J_{2}+4n_{1}\widetilde{C}_{n_{1},\vartheta,\rho,\alpha,\widetilde{\gamma}}T+12\vartheta L\int_{t}^{T}\Vert Y\Vert_{\mathcal{S}^{\infty}_{\mathbb{F}}(s,T)}\,ds\Big).
\end{aligned}
\end{equation*}

\noindent Multiplying \eqref{eq 4.10} over all indices in $\mathcal{I}_{1}$ and applying Jensen's inequality to the conditional expectation yield
\begin{equation*}\label{eq 4.15}\tag{4.15}
\begin{aligned}
\exp\Big(\gamma\sum_{j\in\mathcal{I}_{1}}|Y_{t}^{j}|\Big)&\le\exp\Big(n_{1}\gamma(J_{1}+J_{2}) + 2n_{1}L\gamma\int_{t}^{T}\Vert Y\Vert_{\mathcal{S}^{\infty}_{\mathbb{F}}(s,T)}\,ds\Big)\\
&\hspace{1em}\times\mathbb{E}_{t}\Big[\exp\Big(n_{1}\rho\gamma\sum_{j\in\mathcal{I}_{1}}\int_{t}^{T}|Z_{s}^{j}|^{1+\alpha}\,ds\Big)\Big]\exp\Big(n_{1}\rho\gamma\sum_{j\in\mathcal{I}_{1}}\int_{t}^{T}\Vert Z_{s}^{j}\Vert_{L^{2}(\Omega)}^{1+\alpha}\,ds\Big).
\end{aligned}
\end{equation*}

\noindent Again by Young's inequality, for every $j\in\mathcal{I}_{1}$ and every $s\in[t,T]$,
\begin{equation*}\label{eq 4.16}\tag{4.16}
\begin{aligned}
n_{1}\rho\gamma\,|Z_{s}^{j}|^{1+\alpha}\le\frac{\widetilde{\gamma}\vartheta}{2n_{1}}\,|Z_{s}^{j}|^{2}+\widehat{C}_{n_{1},\vartheta,\rho,\alpha,\widetilde{\gamma},\gamma}\quad\text{and}\quad
n_{1}\rho\gamma\,\Vert Z_{s}^{j}\Vert_{L^{2}(\Omega)}^{1+\alpha}\le\frac{\widetilde{\gamma}\vartheta}{2n_{1}}\,\Vert Z_{s}^{j}\Vert_{L^{2}(\Omega)}^{2}+\widehat{C}_{n_{1},\vartheta,\rho,\alpha,\widetilde{\gamma},\gamma},
\end{aligned}
\end{equation*}
where
\begin{equation*}
\widehat{C}_{n_{1},\vartheta,\rho,\alpha,\widetilde{\gamma},\gamma}:=\frac{1-\alpha}{2}\Big(\frac{1+\alpha}{2}\Big)^{\frac{1+\alpha}{1-\alpha}}(n_{1}\rho\gamma)^{\frac{2}{1-\alpha}}\Big(\frac{2n_{1}}{\widetilde{\gamma}\vartheta}\Big)^{\frac{1+\alpha}{1-\alpha}}.
\end{equation*}

\noindent Combining \eqref{eq 4.14}--\eqref{eq 4.16}, we obtain, for every $t\in[T-r,T]$,
\begin{equation*}
\begin{aligned}
\sum_{j\in\mathcal{I}_{1}}|Y_{t}^{j}|&\le n_{1}(J_{1}+J_{2}) +\frac{12\vartheta J_{2}+8n_{1}\widetilde{C}_{n_{1},\vartheta,\rho,\alpha,\widetilde{\gamma}}T+2n_{1}\widehat{C}_{n_{1},\vartheta,\rho,\alpha,\widetilde{\gamma},\gamma}T}{\gamma}\\
&\hspace{1em}+ \frac{24\vartheta}{\gamma}\sum_{j\in\mathcal{I}_{1}}\Vert Y^{j}\Vert_{\mathcal{S}^{\infty}_{\mathbb{F}}(t,T)}+2L\Big(n_{1}+\frac{12\vartheta}{\gamma}\Big)\int_{t}^{T}\Vert Y\Vert_{\mathcal{S}^{\infty}_{\mathbb{F}}(s,T)}\,ds.\\
\end{aligned}
\end{equation*}

\noindent For $t\in[T-r,T]$, set $M_{1}(t):=\Vert\sum_{j\in\mathcal{I}_{1}}|Y^{j}|\Vert_{\mathcal{S}^{\infty}_{\mathbb{F}}(t,T)}$. Applying the preceding estimate with $t$ replaced by an arbitrary $u\in[t,T]$, taking the essential supremum over $u\in[t,T]$, and using $\sum_{j\in\mathcal{I}_{1}}\Vert Y^{j}\Vert_{\mathcal{S}^{\infty}_{\mathbb{F}}(t,T)}\le n_{1}M_{1}(t)$, we obtain
\begin{equation*}
\begin{aligned}
M_{1}(t)&\le n_{1}(J_{1}+J_{2})+\frac{12\vartheta J_{2}+8n_{1}\widetilde{C}_{n_{1},\vartheta,\rho,\alpha,\widetilde{\gamma}}T+2n_{1}\widehat{C}_{n_{1},\vartheta,\rho,\alpha,\widetilde{\gamma},\gamma}T}{\gamma}\\
&\hspace{1em}+\frac{24n_{1}\vartheta}{\gamma}M_{1}(t)+2L\Big(n_{1}+\frac{12\vartheta}{\gamma}\Big)\int_{t}^{T}\Vert Y\Vert_{\mathcal{S}^{\infty}_{\mathbb{F}}(s,T)}\,ds.
\end{aligned}
\end{equation*}
Since $24n_{1}\vartheta/\gamma\le1/2$ and $48\vartheta/\gamma\le1$, it follows that
\begin{equation*}\label{eq 4.17}\tag{4.17}
M_{1}(t)\le\mathfrak{R}+(4n_{1}+1)L\int_{t}^{T}\Vert Y\Vert_{\mathcal{S}^{\infty}_{\mathbb{F}}(s,T)}\,ds,
\end{equation*}
where
\begin{equation*}
\mathfrak{R}:=2n_{1}(J_{1}+J_{2})+\frac{24\vartheta J_{2}+16n_{1}\widetilde{C}_{n_{1},\vartheta,\rho,\alpha,\widetilde{\gamma}}T+4n_{1}\widehat{C}_{n_{1},\vartheta,\rho,\alpha,\widetilde{\gamma},\gamma}T}{\gamma}.
\end{equation*}
Consequently, for every $t\in[T-r,T]$,
\begin{equation*}\label{eq 4.18}\tag{4.18}
\begin{aligned}
\Vert Y^{\mathcal{I}_{1}}\Vert_{\mathcal{S}^{\infty}_{\mathbb{F}}(t,T)}^{2}\le M_{1}(t)^{2}\le 2\mathfrak{R}^{2}+2(4n_{1}+1)^{2}L^{2}T\int_{t}^{T}\Vert Y\Vert_{\mathcal{S}^{\infty}_{\mathbb{F}}(s,T)}^{2}\,ds.
\end{aligned}
\end{equation*}
If $n_{1}=0$, set $\mathfrak{R}:=0$ and $M_{1}(t):=0$ for all $t\in[T-r,T]$. Then \eqref{eq 4.18} holds in this case as well.

\smallskip
\noindent\textbf{(b)} Let $i\in\mathcal{I}_{2}$. In this case, \textbf{(B2)(ii)} gives, for $d\mathbb{P}\times dt\text{-}a.e.$ $(\omega,t)\in\Omega\times[T-r,T]$,
\begin{equation*}\label{eq 4.19}\tag{4.19}
\begin{aligned}
\operatorname{sgn}(Y_{t}^{i})f^{i}(t,Y_{t},Z_{t},\mathbb{P}_{(Y_{t},Z_{t})})\le \zeta_{t}+L|Y_{t}|+L\Vert Y_{t}\Vert_{L^{2}(\Omega)}+\widetilde{\zeta}_{t}|Z_{t}^{i}|+\frac{\gamma}{2}|Z_{t}^{i}|^{2},
\end{aligned}
\end{equation*}
where
\begin{equation*}
\begin{aligned}
\widetilde{\zeta}_{t}:=\theta_{t}+\psi\big(|Y_{t}|\vee \Vert Y_{t}\Vert_{L^{2}(\Omega)}\big)+\lambda\sum\limits_{j=1}^{i-1}|Z_{t}^{j}|+\rho\sum_{j=i+1}^{n}|Z_{t}^{j}|^{\alpha}+\rho \Vert Z_{t}\Vert_{L^{2}(\Omega)}^{\alpha}.
\end{aligned}
\end{equation*}
Since $Y$ is bounded, $Z\in\mathcal{Z}^{2}_{\mathbb{F}}(T-r,T;\mathbb{R}^{n\times d})$, and $\theta\in\mathcal{Z}^{2}_{\mathbb{F}}(0,T;\mathbb{R}_{+})$, H\"{o}lder's inequality shows that $\widetilde{\zeta}\in\mathcal{Z}^{2}_{\mathbb{F}}(T-r,T;\mathbb{R}_{+})$. Thus, following the argument leading from (A.11) to (A.12) in \cite[Proposition A.2]{FH25}, we obtain, for every $i\in\mathcal{I}_{2}$ and every $t\in[T-r,T]$,
\begin{equation*}
|Y_{t}^{i}|\le J_{1}+J_{2}+2L\int_{t}^{T}\Vert Y\Vert_{\mathcal{S}^{\infty}_{\mathbb{F}}(s,T)}\,ds.
\end{equation*}
Taking the essential supremum over $[t,T]$ componentwise and then summing over $j\in\mathcal{I}_{2}$ give
\begin{equation*}
\sum\limits_{j\in\mathcal{I}_{2}}\Vert Y^{j}\Vert_{\mathcal{S}^{\infty}_{\mathbb{F}}(t,T)}\le n_{2}(J_{1}+J_{2})+2n_{2}L\int_{t}^{T}\Vert Y\Vert_{\mathcal{S}^{\infty}_{\mathbb{F}}(s,T)}\,ds.
\end{equation*}
Therefore,
\begin{equation*}\label{eq 4.20}\tag{4.20}
\begin{aligned}
\Vert Y^{\mathcal{I}_{2}}\Vert_{\mathcal{S}^{\infty}_{\mathbb{F}}(t,T)}^{2}\le\sum\limits_{j\in\mathcal{I}_{2}}\Vert Y^{j}\Vert_{\mathcal{S}^{\infty}_{\mathbb{F}}(t,T)}^{2}\le 2n_{2}^{2}(J_{1}+J_{2})^{2}+8n_{2}^{2}L^{2}T\int_{t}^{T}\Vert Y\Vert_{\mathcal{S}^{\infty}_{\mathbb{F}}(s,T)}^{2}\,ds.
\end{aligned}
\end{equation*}

\smallskip
\noindent\textbf{(c)} Let $i\in\mathcal{I}_{3}$. In this case, \textbf{(B2)(iii)} gives, for $d\mathbb{P}\times dt\text{-}a.e.$ $(\omega,t)\in\Omega\times[T-r,T]$,
\begin{equation*}\label{eq 4.21}\tag{4.21}
\begin{aligned}
\operatorname{sgn}(Y_{t}^{i})f^{i}(t,Y_{t},Z_{t},\mathbb{P}_{(Y_{t},Z_{t})})\le \zeta_{t}+L|Y_{t}|+L\Vert Y_{t}\Vert_{L^{2}(\Omega)}+\rho\sum\limits_{j\in\mathcal{I}_{3}}|Z_{t}^{j}|+\rho \sum\limits_{j\in\mathcal{I}_{3}}\Vert Z_{t}^{j}\Vert_{L^{2}(\Omega)}.
\end{aligned}
\end{equation*}

\noindent Combining \eqref{eq 4.21} with Young's inequality, we obtain
\begin{equation*}\label{eq 4.22}\tag{4.22}
\begin{aligned}
2\sum_{j\in\mathcal{I}_{3}}Y_{t}^{j}\,f^{j}\big(t,Y_{t},Z_{t},\mathbb{P}_{(Y_{t},Z_{t})}\big)&\le 2\zeta_{t}\sum_{j\in\mathcal{I}_{3}}|Y_{t}^{j}|+\big(3n_{3}L+8n_{3}^{2}\rho^{2}\big)|Y_{t}|^{2}
+n_{3}L\Vert Y_{t}\Vert_{L^{2}(\Omega)}^{2}\\
&\hspace{1em}+\frac{1}{4}\sum_{j\in\mathcal{I}_{3}}|Z_{t}^{j}|^{2}+\frac{1}{4}\sum_{j\in\mathcal{I}_{3}}\Vert Z_{t}^{j}\Vert_{L^{2}(\Omega)}^{2}.
\end{aligned}
\end{equation*}

\noindent Applying It\^{o}'s formula to $\sum_{j\in\mathcal{I}_{3}}|Y_{s}^{j}|^{2}$ on $[t,T]$, taking conditional expectations, and using \eqref{eq 4.22}, we obtain
\begin{equation*}\label{eq 4.23}\tag{4.23}
\begin{aligned}
&\hspace{2em}\sum_{j\in\mathcal{I}_{3}}|Y_{t}^{j}|^{2}+\frac{3}{4}\,\mathbb{E}_{t}\Big[\int_{t}^{T}\sum_{j\in\mathcal{I}_{3}}|Z_{s}^{j}|^{2}\,ds\Big]\\
&\le\mathbb{E}_{t}\Big[\sum_{j\in\mathcal{I}_{3}}|\xi^{j}|^{2}\Big]+\mathbb{E}_{t}\Big[\int_{t}^{T}2\zeta_{s}\sum_{j\in\mathcal{I}_{3}}|Y_{s}^{j}|\,ds\Big]+\mathbb{E}_{t}\Big[\int_{t}^{T}\big(3n_{3}L+8n_{3}^{2}\rho^{2}\big)|Y_{s}|^{2}\,ds\Big]\\
&\hspace{1em}+n_{3}L\int_{t}^{T}\Vert Y_{s}\Vert_{L^{2}(\Omega)}^{2}\,ds+\frac{1}{4}\int_{t}^{T}\sum_{j\in\mathcal{I}_{3}}\Vert Z_{s}^{j}\Vert_{L^{2}(\Omega)}^{2}\,ds\\
&\le J_{1}^{2}+2\sqrt{n_{3}}J_{2}\Vert Y^{\mathcal{I}_{3}}\Vert_{\mathcal{S}^{\infty}_{\mathbb{F}}(t,T)}+4n_{3}\big(L+2n_{3}\rho^{2}\big)\int_{t}^{T}\Vert Y\Vert^{2}_{\mathcal{S}^{\infty}_{\mathbb{F}}(s,T)}\,ds+\frac{1}{4}\mathbb{E}\Big[\int_{t}^{T}\sum_{j\in\mathcal{I}_{3}} |Z_{s}^{j}|^{2}\,ds\Big].
\end{aligned}
\end{equation*}

\noindent Taking expectations in \eqref{eq 4.23} and rearranging, we obtain, for $t\in[T-r,T]$,
\begin{equation*}
\begin{aligned}
&\hspace{2em}\mathbb{E}\Big[\sum_{j\in\mathcal{I}_{3}}|Y_{t}^{j}|^{2}\Big]+\frac{1}{2}\,\mathbb{E}\Big[\int_{t}^{T}\sum_{j\in\mathcal{I}_{3}}|Z_{s}^{j}|^{2}\,ds\Big]\\
&\le J_{1}^{2}+2\sqrt{n_{3}}J_{2}\Vert Y^{\mathcal{I}_{3}}\Vert_{\mathcal{S}^{\infty}_{\mathbb{F}}(t,T)}+4n_{3}\big(L+2n_{3}\rho^{2}\big)\int_{t}^{T}\Vert Y\Vert^{2}_{\mathcal{S}^{\infty}_{\mathbb{F}}(s,T)}\,ds,
\end{aligned}
\end{equation*}
and hence
\begin{equation*}\label{eq 4.24}\tag{4.24}
\begin{aligned}
\mathbb{E}\Big[\int_{t}^{T}\sum\limits_{j\in\mathcal{I}_{3}}|Z_{s}^{j}|^{2}\,ds\Big]\le 2J_{1}^{2}+4\sqrt{n_{3}}J_{2}\Vert Y^{\mathcal{I}_{3}}\Vert_{\mathcal{S}^{\infty}_{\mathbb{F}}(t,T)}
+8n_{3}\big(L+2n_{3}\rho^{2}\big)\int_{t}^{T}\Vert Y\Vert_{\mathcal{S}^{\infty}_{\mathbb{F}}(s,T)}^{2}\,ds.
\end{aligned}
\end{equation*}

\noindent Substituting \eqref{eq 4.24} into \eqref{eq 4.23} and taking the essential supremum over $[t,T]$, we obtain
\begin{equation*}\label{eq 4.25}\tag{4.25}
\begin{aligned}
\Vert Y^{\mathcal{I}_{3}}\Vert_{\mathcal{S}^{\infty}_{\mathbb{F}}(t,T)}^{2}\le\frac{3}{2}J_{1}^{2}+3\sqrt{n_{3}}J_{2}\Vert Y^{\mathcal{I}_{3}}\Vert_{\mathcal{S}^{\infty}_{\mathbb{F}}(t,T)}
+6n_{3}\big(L+2n_{3}\rho^{2}\big)\int_{t}^{T}\Vert Y\Vert_{\mathcal{S}^{\infty}_{\mathbb{F}}(s,T)}^{2}\,ds.
\end{aligned}
\end{equation*}
If $n_{3}\ge1$, Young's inequality gives
\begin{equation*}\label{eq 4.26}\tag{4.26}
\begin{aligned}
3\sqrt{n_{3}}J_{2}\Vert Y^{\mathcal{I}_{3}}\Vert_{\mathcal{S}^{\infty}_{\mathbb{F}}(t,T)}\le\frac{9}{2}n_{3}J_{2}^{2}+\frac{1}{2}\Vert Y^{\mathcal{I}_{3}}\Vert_{\mathcal{S}^{\infty}_{\mathbb{F}}(t,T)}^{2}.
\end{aligned}
\end{equation*}
Combining \eqref{eq 4.25} and \eqref{eq 4.26}, we obtain
\begin{equation*}\label{eq 4.27}\tag{4.27}
\begin{aligned}
\Vert Y^{\mathcal{I}_{3}}\Vert_{\mathcal{S}^{\infty}_{\mathbb{F}}(t,T)}^{2}\le 3J_{1}^{2}+9n_{3}J_{2}^{2}+12n_{3}\big(L+2n_{3}\rho^{2}\big)\int_{t}^{T}\Vert Y\Vert_{\mathcal{S}^{\infty}_{\mathbb{F}}(s,T)}^{2}\,ds.
\end{aligned}
\end{equation*}
If $n_{3}=0$, then \eqref{eq 4.27} holds trivially.

Finally, since
\begin{equation*}
\Vert Y\Vert_{\mathcal{S}^{\infty}_{\mathbb{F}}(t,T)}^{2}\le\sum\limits_{k=1}^{3}\Vert Y^{\mathcal{I}_{k}}\Vert_{\mathcal{S}^{\infty}_{\mathbb{F}}(t,T)}^{2},
\end{equation*}
collecting \eqref{eq 4.18}, \eqref{eq 4.20}, and \eqref{eq 4.27} yields, for every $t\in[T-r,T]$,
\begin{equation*}\label{eq 4.28}\tag{4.28}
\Vert Y\Vert_{\mathcal{S}^{\infty}_{\mathbb{F}}(t,T)}^{2}\le\mathfrak{L}_{1}+\mathfrak{L}_{2}\int_{t}^{T}\Vert Y\Vert_{\mathcal{S}^{\infty}_{\mathbb{F}}(s,T)}^{2}\,ds,
\end{equation*}
where
\begin{equation*}
\begin{aligned}
\mathfrak{L}_{1}&:=2\mathfrak{R}^{2}+2n_{2}^{2}(J_{1}+J_{2})^{2}+3J_{1}^{2}+9n_{3}J_{2}^{2},\\
\mathfrak{L}_{2}&:=2(4n_{1}+1)^{2}L^{2}T+8n_{2}^{2}L^{2}T+12n_{3}L+24n_{3}^{2}\rho^{2}.
\end{aligned}
\end{equation*}
Therefore, the backward Gronwall inequality gives
\begin{equation*}\label{eq 4.29}\tag{4.29}
\Vert Y\Vert_{\mathcal{S}^{\infty}_{\mathbb{F}}(t,T)}^{2}\le\mathfrak{L}_{1}e^{\mathfrak{L}_{2}(T-t)}\le\mathfrak{L}_{1}e^{\mathfrak{L}_{2}T},\quad t\in[T-r,T].
\end{equation*}
The constants $\mathfrak{L}_{1}$ and $\mathfrak{L}_{2}$ are independent of $r$ and depend on the partition only through $n_{1},n_{2},n_{3}$. Taking $t=T-r$ in \eqref{eq 4.29} and maximizing $1+\big(\mathfrak{L}_{1}e^{\mathfrak{L}_{2}T}\big)^{\frac{1}{2}}$ over the finitely many nonnegative integer triples with $n_{1}+n_{2}+n_{3}=n$ gives the desired constant $\widetilde{J}$.
\end{proof}

The uniform estimate in Proposition \ref{prop 4.3}, together with Corollary \ref{cor 3.5}, yields the following global well-posedness result under the mixed structure \textbf{(B2)}.

\begin{theorem}\label{th 4.4}
Let $\xi\in L^{\infty}_{\mathcal{F}_{T}}(\Omega;\mathbb{R}^{n})$, and assume that \textbf{(B2)} holds and \textbf{(A2)} is satisfied with $\kappa=0$. Then the mean-field BSDE \eqref{eq 3.1} admits a unique global solution $(Y,Z)\in\mathcal{S}^{\infty}_{\mathbb{F}}(0,T;\mathbb{R}^{n})\times\mathcal{Z}^{2}_{\mathbb{F}}(0,T;\mathbb{R}^{n\times d})$. Moreover, $\Vert Y\Vert_{\mathcal{S}^{\infty}_{\mathbb{F}}(0,T)}\le\widetilde{J}$, where $\widetilde{J}$ is the constant in Proposition \ref{prop 4.3}.
\end{theorem}

\begin{proof}
By Young's inequality, choose $C_{\ast}\ge0$, depending only on $\rho,\alpha,\widetilde{\gamma}$, such that $\rho x^{1+\alpha}\le\frac{\widetilde{\gamma}}{4}x^{2}+C_{\ast}$ for all $x\ge0$. Combining this bound with $x^{1+\alpha}\le1+x^{2}$, $x\le1+x^{1+\alpha}$, and $W_{2}(\mu_{2}^{j},\delta_{0})\le W_{2}(\mu_{2},\delta_{0})$, we deduce from \textbf{(B2)} that \textbf{(A1)} holds with $\kappa=0$, the given processes $\zeta$ and $\theta$, and the adjusted data
\begin{equation*}
\begin{aligned}
\widetilde{\gamma}'&:=\frac{\widetilde{\gamma}}{2},\qquad \gamma':=\gamma+\frac{\widetilde{\gamma}}{2},\qquad \lambda':=\lambda+\rho,\qquad \rho':=n\rho,\\
\psi'(s)&:=\psi(s)+Ls,\quad s\ge0,\qquad \eta'_{t}:=\Lambda'_{t}:=\zeta_{t}+C_{\ast}+2n\rho.
\end{aligned}
\end{equation*}
Since $\psi'\ge\psi$, \textbf{(A2)} holds with $\psi'$ in place of $\psi$. Moreover, $\eta',\Lambda'\in\mathcal{L}^{\infty}_{\mathbb{F}}(0,T)$, so Remark \ref{re 2.1}(i) gives $\eta'\in\mathcal{M}^{\infty}_{\mathbb{F}}(0,T)$ and $\Lambda'\in\mathcal{E}^{\infty}_{q\gamma'}(0,T)$ for every $q>1$. Hence Corollary \ref{cor 3.5} applies with $\kappa=0$.

Let $\widetilde{J}$ be the constant in Proposition \ref{prop 4.3}, and set $R_{\mathrm{m}}:=1+\big(\Vert\xi\Vert_{\infty}\vee\widetilde{J}\big)$. By Corollary \ref{cor 3.5}, there exists $\varepsilon_{\mathrm{m}}>0$ such that, for every deterministic terminal time and every terminal value with essential-supremum norm bounded by $R_{\mathrm{m}}$, the corresponding BSDE admits a local solution on every interval of length at most $\varepsilon_{\mathrm{m}}$. Let $N:=\lceil T/\varepsilon_{\mathrm{m}}\rceil$ and set $t_{k}:=(T-k\varepsilon_{\mathrm{m}})\vee0$ for $0\le k\le N$. Then $t_{0}=T$, $t_{N}=0$, and $t_{k-1}-t_{k}\le\varepsilon_{\mathrm{m}}$ for every $1\le k\le N$.

Since $\Vert\xi\Vert_{\infty}<R_{\mathrm{m}}$, Corollary \ref{cor 3.5} gives a solution on $[t_{1},T]$. Proposition \ref{prop 4.3} yields $\Vert Y_{t_{1}}\Vert_{\infty}\le\widetilde{J}<R_{\mathrm{m}}$. Suppose that, for some $1\le k\le N-1$, a solution has been constructed on $[t_{k},T]$. Again by Proposition \ref{prop 4.3}, $\Vert Y_{t_{k}}\Vert_{\infty}\le\widetilde{J}<R_{\mathrm{m}}$. Corollary \ref{cor 3.5}, applied with terminal time $t_{k}$ and terminal value $Y_{t_{k}}$, therefore gives a solution on $[t_{k+1},t_{k}]$. Pasting this local solution with the previously constructed one gives a solution on $[t_{k+1},T]$. Since the extended solution belongs to $\mathcal{S}^{\infty}_{\mathbb{F}}(t_{k+1},T;\mathbb{R}^{n})\times\mathcal{Z}^{2}_{\mathbb{F}}(t_{k+1},T;\mathbb{R}^{n\times d})$, Proposition \ref{prop 4.3} applies again and yields the same uniform bound at $t_{k+1}$. Proceeding inductively, we obtain a global solution on $[0,T]$, and Proposition \ref{prop 4.3} with $r=T$ gives $\Vert Y\Vert_{\mathcal{S}^{\infty}_{\mathbb{F}}(0,T)}\le\widetilde{J}$.

We now prove the uniqueness. Let $(Y,Z)$ and $(\widetilde{Y},\widetilde{Z})$ be two global solutions in $\mathcal{S}^{\infty}_{\mathbb{F}}(0,T;\mathbb{R}^{n})\times\mathcal{Z}^{2}_{\mathbb{F}}(0,T;\mathbb{R}^{n\times d})$. By Proposition \ref{prop 4.3}, $\Vert Y\Vert_{\mathcal{S}^{\infty}_{\mathbb{F}}(0,T)}\vee\Vert\widetilde{Y}\Vert_{\mathcal{S}^{\infty}_{\mathbb{F}}(0,T)}\le\widetilde{J}$. Set $C_{\mathrm{m}}:=1+\widetilde{J}+\big(\Vert Z\Vert_{\mathcal{Z}^{2}_{\mathbb{F}}(0,T)}^{2}\vee\Vert\widetilde{Z}\Vert_{\mathcal{Z}^{2}_{\mathbb{F}}(0,T)}^{2}\big)$. Repeating the difference estimates \eqref{eq 3.41}--\eqref{eq 3.60} on an arbitrary interval $[a,b]\subset[0,T]$, with the common bound there replaced by $C_{\mathrm{m}}$ and with $\kappa=0$, we obtain a constant $\Gamma_{\mathrm{m}}>0$, depending only on $C_{\mathrm{m}}$ and the data in \textbf{(A2)}, but not on $a$ or $b$, such that, whenever $b-a\le1$ and $Y_{b}=\widetilde{Y}_{b}$,
\begin{equation*}
\begin{aligned}
D_{a,b}\le\Gamma_{\mathrm{m}}(b-a)^{1-\alpha}D_{a,b},\qquad D_{a,b}:=\Vert Y-\widetilde{Y}\Vert_{\mathcal{S}^{\infty}_{\mathbb{F}}(a,b)}^{2}+\Vert Z-\widetilde{Z}\Vert_{\mathcal{Z}^{2}_{\mathbb{F}}(a,b)}^{2}.
\end{aligned}
\end{equation*}
Choose $h_{\mathrm{m}}\in(0,1]$ such that $\Gamma_{\mathrm{m}}h_{\mathrm{m}}^{1-\alpha}<1$, let $M:=\lceil T/h_{\mathrm{m}}\rceil$, and set $s_{j}:=(T-jh_{\mathrm{m}})\vee0$ for $0\le j\le M$. Since the two solutions have the same terminal value $\xi$, the preceding estimate on $[s_{1},T]$ gives $D_{s_{1},T}=0$. If they coincide on $[s_{j},T]$ for some $1\le j\le M-1$, then $Y_{s_{j}}=\widetilde{Y}_{s_{j}}$, and the same estimate on $[s_{j+1},s_{j}]$ shows that they also coincide on this interval. By backward induction, $(Y,Z)=(\widetilde{Y},\widetilde{Z})$ on $[0,T]$. This completes the proof.
\end{proof}

The following example illustrates Theorem \ref{th 4.4} in a genuinely mixed setting, with all three classes in \textbf{(B2)} occurring in the same system.

\begin{example}\label{ex mixed}
Assume that $n\ge3$, and let $\mathcal{I}_{1},\mathcal{I}_{2},\mathcal{I}_{3}$ be three pairwise disjoint nonempty subsets of $\{1,\dots,n\}$ such that $\mathcal{I}_{1}\cup\mathcal{I}_{2}\cup\mathcal{I}_{3}=\{1,\dots,n\}$. For $1\le i\le n$, define
\begin{equation*}
a_{i}^{\pm}(y):=\frac{(y^{i})^{\pm}}{1+(y^{i})^{\pm}},\quad y\in\mathbb{R}^{n},
\end{equation*}
and set $\varphi(s):=1+s^{2}$ for $s\ge0$. Let $\beta_{t}:=\frac{|W_{t}|}{1+|W_{t}|}$, $t\in[0,T]$. For $(\omega,t,y,z,\mu)\in\Omega\times[0,T]\times\mathbb{R}^{n}\times\mathbb{R}^{n\times d}\times\mathcal{P}_{2}(\mathbb{R}^{n+n\times d})$, write $\mathfrak{v}:=\mathfrak{v}(y,\mu)$ and define $f=(f^{1},\dots,f^{n})^{\mathsf{T}}$ by
\begin{equation*}
\begin{aligned}
f^{i}(t,y,z,\mu):=
\begin{cases}
\begin{aligned}
&\beta_{t}+\sin\big(m_{i}(\mu)\big)+a_{i}^{+}(y)\mathfrak{v}+a_{i}^{-}(y)\varphi(\mathfrak{v})\\
&\hspace{1em}+3\sum\limits_{j\in\mathcal{I}_{1}}\Big(|z^{j}|^{\frac{4}{3}}+r_{j}(\mu)^{\frac{4}{3}}\Big)+2|z^{i}|^{2},
\end{aligned}
& i\in\mathcal{I}_{1},\\[1.2ex]
\begin{aligned}
&\beta_{t}+\sin\big(m_{i}(\mu)\big)+a_{i}^{+}(y)\big(\mathfrak{v}-\varphi(\mathfrak{v})\big)+a_{i}^{-}(y)\big(\varphi(\mathfrak{v})-\mathfrak{v}\big)\\
&\hspace{1em}+\Big(2+\varphi(\mathfrak{v})+2\sum\limits_{j=1}^{i-1}|z^{j}|\Big)|z^{i}|+2|z^{i}|^{2},
\end{aligned}
& i\in\mathcal{I}_{2},\\[1.2ex]
\begin{aligned}
&\beta_{t}+\sin\big(m_{i}(\mu)\big)+a_{i}^{+}(y)\big(\mathfrak{v}-\varphi(\mathfrak{v})\big)+a_{i}^{-}(y)\big(\varphi(\mathfrak{v})-\mathfrak{v}\big)\\
&\hspace{1em}+3\sum\limits_{j\in\mathcal{I}_{3}}\Big(|z^{j}|+r_{j}(\mu)\Big),
\end{aligned}
& i\in\mathcal{I}_{3}.
\end{cases}
\end{aligned}
\end{equation*}

\noindent For $i\in\mathcal{I}_{1}$, the state term is non-negative and bounded above by $\mathfrak{v}\mathbf{1}_{\{y^{i}>0\}}+\varphi(\mathfrak{v})\mathbf{1}_{\{y^{i}<0\}}$. For $i\in\mathcal{I}_{2}\cup\mathcal{I}_{3}$, the state term equals $(a_{i}^{-}(y)-a_{i}^{+}(y))(\varphi(\mathfrak{v})-\mathfrak{v})$. Since $0\le\varphi(\mathfrak{v})-\mathfrak{v}\le\varphi(\mathfrak{v})$, this term lies between $-\varphi(\mathfrak{v})\mathbf{1}_{\{y^{i}>0\}}$ and $\varphi(\mathfrak{v})\mathbf{1}_{\{y^{i}<0\}}$. Together with $|\beta_{t}+\sin(m_{i}(\mu))|\le2$ and $r_{j}(\mu)=W_{2}(\mu_{2}^{j},\delta_{0})$, these bounds give \textbf{(B2)} with $\alpha=\frac{1}{3}$, $\widetilde{\gamma}=\gamma=4$, $\rho=3$, $\zeta_{t}\equiv2$, $\theta_{t}\equiv2$, $\lambda=2$, $L=1$, and $\psi(s):=4n(1+s^{2})$ for $s\ge0$.

To verify \textbf{(A2)}, set $\mathfrak{u}:=\mathfrak{u}(y,\bar y,\mu,\bar\mu)$, $D_{1}:=|y-\bar y|+W_{2}(\mu_{1},\bar\mu_{1})$, and $D_{2}:=W_{2}(\mu_{2},\bar\mu_{2})$. We suppress the arguments $(z,\bar z,\mu,\bar\mu)$ of $\Theta_{t,\nu}$. Each $a_{i}^{\pm}$ is $1$-Lipschitz and takes values in $[0,1]$. On $[0,\mathfrak{u}]$, the functions $s\mapsto s$, $\varphi$, and $s\mapsto\varphi(s)-s$ are bounded by $\varphi(\mathfrak{u})$, and their Lipschitz constants are at most $1\vee2\mathfrak{u}\le\varphi(\mathfrak{u})$. By \eqref{eq 2.1}--\eqref{eq 2.2}, the sum of the absolute differences in the sine and state terms is at most $5\varphi(\mathfrak{u})D_{1}$. For $i\in\mathcal{I}_{2}$, insert the intermediate term $\varphi(\mathfrak{v})|\bar z^{i}|$ in the difference between $\varphi(\mathfrak{v})|z^{i}|$ and $\varphi(\mathfrak{v}(\bar y,\bar\mu))|\bar z^{i}|$. The term arising from the change in the coefficient is then bounded in absolute value by $\varphi(\mathfrak{u})D_{1}|\bar z^{i}|\le\varphi(\mathfrak{u})\Theta_{t,\frac{4}{3}}D_{1}$, since $|\bar z^{i}|\le1+|\bar z|^{\frac{4}{3}}\le\Theta_{t,\frac{4}{3}}$.

For the remaining differences, we apply \eqref{eq 2.1} to the increments of $r_{j}$ and \eqref{eq 2.3} to the $\frac{4}{3}$-powers. Using also $x^{\frac{1}{3}}\le1+x$ for $x\ge0$ and $\sum_{j=1}^{i}|z^{j}|\le\sqrt{n}|z|$, we obtain
\begin{equation*}
\begin{aligned}
&\hspace{2em}|f^{i}(t,y,z,\mu)-f^{i}(t,\bar y,\bar z,\bar\mu)|\\
&\le6\varphi(\mathfrak{u})\Theta_{t,\frac{4}{3}}D_{1}+(6\vee2\sqrt{n})\varphi(\mathfrak{u})\Theta_{t,1}\sum\limits_{j=1}^{i}|z^{j}-\bar z^{j}|+4\Theta_{t,\frac{1}{3}}\Big(\sum\limits_{j=i+1}^{n}|z^{j}-\bar z^{j}|+nD_{2}\Big).
\end{aligned}
\end{equation*}
Since $n\ge3$ and $\psi(\mathfrak{u})=4n\varphi(\mathfrak{u})$, this proves \textbf{(A2)} with $\kappa=0$.

Therefore, for every $\xi\in L^{\infty}_{\mathcal{F}_{T}}(\Omega;\mathbb{R}^{n})$, Theorem \ref{th 4.4} implies that the corresponding mean-field BSDE \eqref{eq 3.1} admits a unique global solution $(Y,Z)\in\mathcal{S}^{\infty}_{\mathbb{F}}(0,T;\mathbb{R}^{n})\times\mathcal{Z}^{2}_{\mathbb{F}}(0,T;\mathbb{R}^{n\times d})$.
\end{example}

\medskip
We next consider a mean-field BSDE with an additive generator $F+G$. The deterministic term $F$ may have quadratic growth in the law of $Z$ with an arbitrary coefficient. We first solve the BSDE with generator $G$ using Theorem \ref{th 4.2} and then account for $F$ by a deterministic shift of the $Y$-component. The full equation is
\begin{equation*}\label{eq 4.30}\tag{4.30}
Y_{t}=\xi+\int_{t}^{T}\Big(F\big(s,\mathbb{P}_{(Y_{s},Z_{s})}\big)+G\big(s,Z_{s},\mathbb{P}_{Z_{s}}\big)\Big)\,ds-\int_{t}^{T}Z_{s}\,dW_{s},\quad t\in[0,T].
\end{equation*}
Here $\xi\in L^{\infty}_{\mathcal{F}_{T}}(\Omega;\mathbb{R}^{n})$, $F:[0,T]\times\mathcal{P}_{2}(\mathbb{R}^{n+n\times d})\to\mathbb{R}^{n}$ is deterministic and measurable, and $G:\Omega\times[0,T]\times\mathbb{R}^{n\times d}\times\mathcal{P}_{2}(\mathbb{R}^{n\times d})\to\mathbb{R}^{n}$ is $\mathbb{F}$-progressively measurable for every fixed $(z,\nu)\in\mathbb{R}^{n\times d}\times\mathcal{P}_{2}(\mathbb{R}^{n\times d})$.

We impose the following assumption.

\medskip
\noindent\textbf{(B3)} The coefficients $F$ and $G$ satisfy the following conditions.

\smallskip
\noindent (i) For every $1\le i\le n$, one of the following three alternatives holds.

\smallskip
\noindent (a) Let $h(t,z,\nu)$ be either $G^{i}(t,z,\nu)$ or $-G^{i}\big(t,\mathcal{S}_{i}^{z}(z),\mathcal{S}_{i\sharp}^{z}\nu\big)$, where $\mathcal{S}_{i\sharp}^{z}\nu:=\nu\circ\big(\mathcal{S}_{i}^{z}\big)^{-1}$. Then, for $d\mathbb{P}\times dt\text{-}a.e.$ $(\omega,t)\in\Omega\times[0,T]$, and for all $z\in\mathbb{R}^{n\times d}$ and $\nu\in\mathcal{P}_{2}(\mathbb{R}^{n\times d})$,
\begin{equation*}
\begin{aligned}
&\frac{\widetilde{\gamma}}{2}|z^{i}|^{2}-\eta_{t}-\sum\limits_{j=i+1}^{n}\big(\rho|z^{j}|^{1+\alpha}+\kappa|z^{j}|^{2}\big)-\big(\rho W_{2}(\nu,\delta_{0})^{1+\alpha}+\kappa W_{2}(\nu,\delta_{0})^{2}\big)-\lambda\sum\limits_{j=1}^{i-1}|z^{j}|^{2}\\
&\hspace{-1em}\le h(t,z,\nu)\le\Lambda_{t}+\sum\limits_{j\neq i}\big(\rho|z^{j}|^{1+\alpha}+\kappa|z^{j}|^{2}\big)+\big(\rho W_{2}(\nu,\delta_{0})^{1+\alpha}+\kappa W_{2}(\nu,\delta_{0})^{2}\big)+\frac{\gamma}{2}|z^{i}|^{2}.
\end{aligned}
\end{equation*}

\smallskip
\noindent (b)
For $d\mathbb{P}\times dt\text{-}a.e.$ $(\omega,t)\in\Omega\times[0,T]$, and for all $z\in\mathbb{R}^{n\times d}$ and $\nu\in\mathcal{P}_{2}(\mathbb{R}^{n\times d})$,
\begin{equation*}
\begin{aligned}
|G^{i}(t,z,\nu)|&\le\zeta_{t}+\Big(\theta_{t}+\lambda\sum\limits_{j=1}^{i-1}|z^{j}|+\sum\limits_{j=i+1}^{n}\big(\rho|z^{j}|^{\alpha}+\kappa|z^{j}|\big)+\rho W_{2}(\nu,\delta_{0})^{\alpha}+\kappa W_{2}(\nu,\delta_{0})\Big)|z^{i}|\\
&\hspace{2em}+\frac{\gamma}{2}|z^{i}|^{2}+\rho W_{2}(\nu,\delta_{0})^{1+\alpha}.
\end{aligned}
\end{equation*}

\smallskip
\noindent (c)
For $d\mathbb{P}\times dt\text{-}a.e.$ $(\omega,t)\in\Omega\times[0,T]$, and for all $z\in\mathbb{R}^{n\times d}$ and $\nu\in\mathcal{P}_{2}(\mathbb{R}^{n\times d})$,
\begin{equation*}
\begin{aligned}
|G^{i}(t,z,\nu)|\le\eta_{t}+\rho|z^{i}|+\sum\limits_{j\neq i}\big(\rho|z^{j}|^{1+\alpha}+\kappa|z^{j}|^{2}\big)+\rho W_{2}(\nu,\delta_{0})^{1+\alpha}+\kappa W_{2}(\nu,\delta_{0})^{2}.
\end{aligned}
\end{equation*}

\smallskip
\noindent (ii)
For every $1\le i\le n$, for $d\mathbb{P}\times dt\text{-}a.e.$ $(\omega,t)\in\Omega\times[0,T]$, and for all $z,\bar z\in\mathbb{R}^{n\times d}$ and $\nu,\bar\nu\in\mathcal{P}_{2}(\mathbb{R}^{n\times d})$,
\begin{equation*}
\begin{aligned}
&\hspace{2em}|G^{i}(t,z,\nu)-G^{i}(t,\bar z,\bar\nu)|\\
&\le\rho\bigg\{\widehat{\Theta}_{t,1}(z,\bar z,\nu,\bar\nu)\!\sum\limits_{j=1}^{i}|z^{j}-\bar z^{j}|\!+\!\Big(\widehat{\Theta}_{t,\alpha}(z,\bar z,\nu,\bar\nu)\!+\!\kappa\widehat{\Theta}_{t,1}(z,\bar z,\nu,\bar\nu)\Big)\Big(\sum\limits_{j=i+1}^{n}\!|z^{j}-\bar z^{j}|\!+\!W_{2}(\nu,\bar\nu)\Big)\bigg\},
\end{aligned}
\end{equation*}
where, for $\beta\in\{\alpha,1\}$,
\begin{equation*}
\widehat{\Theta}_{t,\beta}(z,\bar z,\nu,\bar\nu):=|\theta_{t}|^{\beta}+|z|^{\beta}+|\bar z|^{\beta}+W_{2}(\nu,\delta_{0})^{\beta}+W_{2}(\bar\nu,\delta_{0})^{\beta}.
\end{equation*}

\smallskip
\noindent (iii) Set $\widehat{G}(t,y,z,\mu):=G(t,z,\mu_{2})$. There exist a function $H_{G}\in C^{2}(\mathbb{R}^{n};[0,+\infty))$, constants $c_{G}>0$, $C_{G}\ge0$, $\delta_{G}>0$, and $K_{G}\ge0$, and a process $\ell^{G}\in\mathcal{M}^{\infty}_{\mathbb{F}}(0,T)$ such that $H_{G}(y)\ge c_{G}|y|^{2}-C_{G}$ for all $y\in\mathbb{R}^{n}$ and the following Lyapunov inequality holds. For $d\mathbb{P}\times dt\text{-}a.e.$ $(\omega,t)\in\Omega\times[0,T]$, and for all $y\in\mathbb{R}^{n}$, $z\in\mathbb{R}^{n\times d}$, and $\mu\in\mathcal{P}_{2}(\mathbb{R}^{n+n\times d})$ satisfying $\int_{\mathbb{R}^{n}}H_{G}(x)\,\mu_{1}(dx)<+\infty$,
\begin{equation*}
\begin{aligned}
&\hspace{2em}\frac{1}{2}D^{2}H_{G}(y):zz^{\mathsf{T}}-DH_{G}(y)\cdot\widehat{G}(t,y,z,\mu)\\
&\ge\delta_{G}|z|^{2}-\ell_{t}^{G}-K_{G}\Big(H_{G}(y)+\int_{\mathbb{R}^{n}}H_{G}(x)\,\mu_{1}(dx)\Big).
\end{aligned}
\end{equation*}

\smallskip
\noindent (iv)
There exists a constant $C_{F}>0$ such that, for all $t\in[0,T]$ and all $\mu,\bar\mu\in\mathcal{P}_{2}(\mathbb{R}^{n+n\times d})$,
\begin{equation*}
\begin{aligned}
|F(t,\mu)|\le C_{F}\big(1+W_{2}(\mu_{1},\delta_{0})+W_{2}(\mu_{2},\delta_{0})^{2}\big),
\end{aligned}
\end{equation*}
\begin{equation*}
\begin{aligned}
|F(t,\mu)-F(t,\bar\mu)|\le C_{F}\,W_{2}(\mu_{1},\bar\mu_{1})\qquad\text{whenever } \mu_{2}=\bar\mu_{2}.
\end{aligned}
\end{equation*}

\begin{theorem}\label{th 4.6}
Let $\xi\in L^{\infty}_{\mathcal{F}_{T}}(\Omega;\mathbb{R}^{n})$ and assume that \textbf{(B3)} holds. Suppose that, for some $\kappa_{G}>0$, the Lyapunov data $H_{G},c_{G},C_{G},\delta_{G},K_{G}$, and $\ell^{G}$ in \textbf{(B3)(iii)} can be chosen independently of $\kappa$ throughout $[0,\kappa_{G}]$. Then there exists $\kappa_{2}\in(0,\kappa_{G}]$ such that, for every $0\le\kappa\le\kappa_{2}$, the mean-field BSDE \eqref{eq 4.30} admits a unique global solution $(Y,Z)\in\mathcal{S}^{\infty}_{\mathbb{F}}(0,T;\mathbb{R}^{n})\times\mathcal{Z}^{2}_{\mathbb{F}}(0,T;\mathbb{R}^{n\times d})$. The constant $\kappa_{2}$ can be chosen to depend only on $q$, the fixed structural data in \textbf{(B3)(i)}--\textbf{(B3)(ii)}, the Lyapunov data in \textbf{(B3)(iii)}, $\kappa_{G}$, and $\Vert\xi\Vert_{\infty}$.
\end{theorem}

\begin{proof}
By \textbf{(B3)(i)}--\textbf{(B3)(ii)}, the lifted generator $\widehat{G}$ satisfies \textbf{(A1)}--\textbf{(A2)} with $\psi\equiv\rho$. Moreover, \textbf{(B3)(iii)} is precisely the Lyapunov condition \textbf{(B1)} for $\widehat{G}$. By the uniformity of the Lyapunov data on $[0,\kappa_{G}]$, Theorem \ref{th 4.2} yields a constant $\kappa_{2}\in(0,\kappa_{G}]$, with the stated dependence, such that for every $0\le\kappa\le\kappa_{2}$ there is a unique global solution $(\overline{Y},\overline{Z})\in\mathcal{S}^{\infty}_{\mathbb{F}}(0,T;\mathbb{R}^{n})\times\mathcal{Z}^{2}_{\mathbb{F}}(0,T;\mathbb{R}^{n\times d})$ to the BSDE
\begin{equation*}\label{eq 4.31}\tag{4.31}
\overline{Y}_{t}=\xi+\int_{t}^{T}G\big(s,\overline{Z}_{s},\mathbb{P}_{\overline{Z}_{s}}\big)\,ds-\int_{t}^{T}\overline{Z}_{s}\,dW_{s},\quad t\in[0,T].
\end{equation*}

\noindent Fix $0\le\kappa\le\kappa_{2}$, and let $(\overline{Y},\overline{Z})$ be the solution of \eqref{eq 4.31}. We seek a solution of \eqref{eq 4.30} in the form $Y_{t}=\overline{Y}_{t}+u_{t}$ and $Z_{t}=\overline{Z}_{t}$, where $u:[0,T]\to\mathbb{R}^{n}$ is deterministic. Substituting this form into \eqref{eq 4.30} and using \eqref{eq 4.31} gives
\begin{equation*}\label{eq 4.32}\tag{4.32}
u_{t}=\int_{t}^{T}F\big(s,\mathbb{P}_{(\overline{Y}_{s}+u_{s},\,\overline{Z}_{s})}\big)\,ds,\quad t\in[0,T].
\end{equation*}

\noindent We solve \eqref{eq 4.32} by Picard iteration. For $u\in C([0,T];\mathbb{R}^{n})$, set
\begin{equation*}
\Gamma(u)_{t}:=\int_{t}^{T}F\big(s,\mathbb{P}_{(\overline{Y}_{s}+u_{s},\,\overline{Z}_{s})}\big)\,ds,\quad t\in[0,T].
\end{equation*}
The integrand is measurable, and \textbf{(B3)(iv)} gives, for $a.e.$ $s\in[0,T]$,
\begin{equation*}
\big|F\big(s,\mathbb{P}_{(\overline{Y}_{s}+u_{s},\,\overline{Z}_{s})}\big)\big|\le C_{F}\Big(1+\Vert\overline{Y}\Vert_{\mathcal{S}^{\infty}_{\mathbb{F}}(0,T)}+|u_{s}|+\mathbb{E}[|\overline{Z}_{s}|^{2}]\Big).
\end{equation*}
The right-hand side is integrable on $[0,T]$ since $\overline{Y}$ and $u$ are bounded and $\overline{Z}\in\mathcal{H}^{2}_{\mathbb{F}}(0,T;\mathbb{R}^{n\times d})$. Thus $\Gamma$ maps $C([0,T];\mathbb{R}^{n})$ into itself.

Set $u^{0}\equiv0$ and, for $m\ge0$,
\begin{equation*}
u_{t}^{m+1}=\Gamma(u^{m})_{t}=\int_{t}^{T}F\big(s,\mathbb{P}_{(\overline{Y}_{s}+u_{s}^{m},\,\overline{Z}_{s})}\big)\,ds,\quad t\in[0,T].
\end{equation*}
Let $\Delta u^{m}:=u^{m}-u^{m-1}$ for $m\ge1$. By \textbf{(B3)(iv)}, for every $m\ge1$ and $t\in[0,T]$,
\begin{equation*}
|\Delta u_{t}^{m+1}|\le C_{F}\int_{t}^{T}|\Delta u_{s}^{m}|\,ds.
\end{equation*}
Set $\varphi_{m}(t):=\sup_{r\in[t,T]}|\Delta u_{r}^{m}|$. Then
\begin{equation*}
\begin{aligned}
\varphi_{m+1}(t)\le C_{F}\int_{t}^{T}\varphi_{m}(s)\,ds,\quad \varphi_{m+1}(t)\le\frac{\big(C_{F}(T-t)\big)^{m}}{m!}\,\varphi_{1}(0),\quad m\ge1,\quad t\in[0,T].
\end{aligned}
\end{equation*}
Consequently,
\begin{equation*}
\sum_{m=1}^{\infty}\Vert\Delta u^{m}\Vert_{C([0,T])}\le\varphi_{1}(0)\sum_{m=1}^{\infty}\frac{(C_{F}T)^{m-1}}{(m-1)!}<+\infty.
\end{equation*}
Thus $(u^{m})_{m\ge0}$ is Cauchy in $C([0,T];\mathbb{R}^{n})$. Let $u$ be its limit. By \textbf{(B3)(iv)}, $\Gamma$ is continuous in the uniform norm. Passing to the limit in $u^{m+1}=\Gamma(u^{m})$ yields $u=\Gamma(u)$, so $u$ solves \eqref{eq 4.32}.

The solution of \eqref{eq 4.32} is unique. Indeed, if $u,\widetilde{u}\in C([0,T];\mathbb{R}^{n})$ both solve \eqref{eq 4.32}, then \textbf{(B3)(iv)} gives
\begin{equation*}
|u_{t}-\widetilde{u}_{t}|\le C_{F}\int_{t}^{T}|u_{s}-\widetilde{u}_{s}|\,ds,\quad t\in[0,T].
\end{equation*}
The backward Gronwall inequality yields $u=\widetilde{u}$ on $[0,T]$.

With this solution $u$ of \eqref{eq 4.32}, set $Y_{t}:=\overline{Y}_{t}+u_{t}$ and $Z_{t}:=\overline{Z}_{t}$. Since $u$ is deterministic, continuous, and bounded, $(Y,Z)$ belongs to $\mathcal{S}^{\infty}_{\mathbb{F}}(0,T;\mathbb{R}^{n})\times\mathcal{Z}^{2}_{\mathbb{F}}(0,T;\mathbb{R}^{n\times d})$. Adding \eqref{eq 4.31} and \eqref{eq 4.32} shows that $(Y,Z)$ solves \eqref{eq 4.30}.

It remains to prove the uniqueness for \eqref{eq 4.30}. Let $(\widetilde{Y},\widetilde{Z})\in\mathcal{S}^{\infty}_{\mathbb{F}}(0,T;\mathbb{R}^{n})\times\mathcal{Z}^{2}_{\mathbb{F}}(0,T;\mathbb{R}^{n\times d})$ be another solution, and set
\begin{equation*}
\widetilde{u}_{t}:=\int_{t}^{T}F\big(s,\mathbb{P}_{(\widetilde{Y}_{s},\widetilde{Z}_{s})}\big)\,ds,\qquad \widetilde{Y}_{t}^{\prime}:=\widetilde{Y}_{t}-\widetilde{u}_{t},\quad t\in[0,T].
\end{equation*}
By \textbf{(B3)(iv)}, $\widetilde{u}$ is well defined and continuous, and it is deterministic since $F$ is deterministic. Thus $\widetilde{Y}^{\prime}\in\mathcal{S}^{\infty}_{\mathbb{F}}(0,T;\mathbb{R}^{n})$, and \eqref{eq 4.30} shows that $(\widetilde{Y}^{\prime},\widetilde{Z})$ solves \eqref{eq 4.31}. By the uniqueness for \eqref{eq 4.31}, $(\widetilde{Y}^{\prime},\widetilde{Z})=(\overline{Y},\overline{Z})$. Substituting $\widetilde{Y}=\overline{Y}+\widetilde{u}$ and $\widetilde{Z}=\overline{Z}$ into the definition of $\widetilde{u}$ shows that $\widetilde{u}$ solves \eqref{eq 4.32}. By the uniqueness for \eqref{eq 4.32}, $\widetilde{u}=u$, and hence $(\widetilde{Y},\widetilde{Z})=(Y,Z)$.
\end{proof}

\begin{remark}
The constant $\kappa_{2}$ in Theorem \ref{th 4.6} is obtained by applying Theorem \ref{th 4.2} to the BSDE \eqref{eq 4.31} with generator $G$. Under \textbf{(B3)(iv)}, the deterministic shift equation \eqref{eq 4.32} is solvable on $[0,T]$ for every $C_{F}>0$. Hence $\kappa_{2}$ can be chosen independently of the coefficient $C_{F}$ controlling the quadratic growth of $F$ in the law of $Z$.
\end{remark}

The following two-dimensional example illustrates Theorem \ref{th 4.6} when the separated term $F$ has quadratic dependence on the law of $Z$ with arbitrary non-negative coefficients.

\begin{example}\label{ex additive}
Let $n=2$ and $d=1$. Fix $A_{1},A_{2}\ge0$, $B_{ij}\ge0$ for $1\le i,j\le2$, and $\delta_{1},\delta_{2}\in(-1,1)$. Set $\xi^{i}:=\log\big(1+\delta_{i}\sin(W_{T})\big)$, $1\le i\le2$, and consider the mean-field BSDE
\begin{equation*}
\begin{aligned}
Y_{t}^{i}=\xi^{i}+\int_{t}^{T}\Big(-A_{i}\mathbb{E}[Y_{s}^{i}]+\sum\limits_{j=1}^{2}B_{ij}\mathbb{E}[|Z_{s}^{j}|^{2}]+\frac{1}{2}|Z_{s}^{i}|^{2}\Big)\,ds-\int_{t}^{T}Z_{s}^{i}\,dW_{s},\quad 1\le i\le2,\quad t\in[0,T].
\end{aligned}
\end{equation*}
This system is of the form \eqref{eq 4.30} with
\begin{equation*}
\begin{aligned}
F^{i}(t,\mu):=-A_{i}m_{i}(\mu)+\sum\limits_{j=1}^{2}B_{ij}r_{j}(\mu)^{2},\quad G^{i}(t,z,\nu):=\frac{1}{2}|z^{i}|^{2},\quad 1\le i\le2.
\end{aligned}
\end{equation*}

\noindent By \eqref{eq 2.1},
\begin{equation*}
\begin{aligned}
|F(t,\mu)|\le (A_{1}+A_{2})W_{2}(\mu_{1},\delta_{0})+\Big(\sum\limits_{i,j=1}^{2}B_{ij}\Big)W_{2}(\mu_{2},\delta_{0})^{2}.
\end{aligned}
\end{equation*}
Moreover, if $\mu_{2}=\bar\mu_{2}$, then $r_{j}(\mu)=r_{j}(\bar\mu)$ for $1\le j\le2$, and hence
\begin{equation*}
|F(t,\mu)-F(t,\bar\mu)|\le (A_{1}+A_{2})W_{2}(\mu_{1},\bar\mu_{1}).
\end{equation*}
Therefore, \textbf{(B3)(iv)} holds with $C_{F}:=1+A_{1}+A_{2}+\sum\limits_{i,j=1}^{2}B_{ij}$.

For $z,\bar z\in\mathbb{R}^{2\times1}$,
\begin{equation*}
|G^{i}(t,z,\nu)-G^{i}(t,\bar z,\bar\nu)|\le\frac{|z^{i}|+|\bar z^{i}|}{2}|z^{i}-\bar z^{i}|.
\end{equation*}
Consequently, $G$ satisfies \textbf{(B3)(i)(b)} and \textbf{(B3)(ii)} uniformly for $0\le\kappa\le1$, with $\alpha=\frac{1}{2}$, $\gamma=\rho=1$, $\lambda=0$, and $\zeta_{t}\equiv\theta_{t}\equiv0$.

To verify \textbf{(B3)(iii)}, fix $\beta>1$ and define
\begin{equation*}
H_{G}(y):=\sum\limits_{i=1}^{2}\big(\cosh(\beta y^{i})-1\big),\quad y\in\mathbb{R}^{2}.
\end{equation*}
Since $\cosh(x)-1\ge x^{2}/2$, we have $H_{G}(y)\ge\frac{\beta^{2}}{2}|y|^{2}$. Using $|\sinh(x)|\le\cosh(x)$ and $\cosh(x)\ge1$, we obtain
\begin{equation*}
\begin{aligned}
&\hspace{2em}\frac{1}{2}D^{2}H_{G}(y):zz^{\mathsf{T}}-DH_{G}(y)\cdot\widehat{G}(t,y,z,\mu)\\
&=\frac{1}{2}\sum\limits_{i=1}^{2}\Big(\beta^{2}\cosh(\beta y^{i})-\beta\sinh(\beta y^{i})\Big)|z^{i}|^{2}\ge\frac{\beta(\beta-1)}{2}\sum\limits_{i=1}^{2}\cosh(\beta y^{i})|z^{i}|^{2}\ge\frac{\beta(\beta-1)}{2}|z|^{2}.
\end{aligned}
\end{equation*}
Thus \textbf{(B3)(iii)} holds with $c_{G}=\beta^{2}/2$, $C_{G}=0$, $\delta_{G}=\beta(\beta-1)/2$, $K_{G}=0$, and $\ell^{G}\equiv0$. These Lyapunov data are independent of $\kappa$.

Since $|\delta_{i}|<1$ for $1\le i\le2$, we have $\xi\in L^{\infty}_{\mathcal{F}_{T}}(\Omega;\mathbb{R}^{2})$. Theorem \ref{th 4.6} therefore applies.

The solution can be written explicitly. For $1\le i\le2$, set
\begin{equation*}
\begin{aligned}
U_{t}^{i}:=\log\Big(1+\delta_{i}e^{-\frac{T-t}{2}}\sin(W_{t})\Big),\quad V_{t}^{i}:=\frac{\delta_{i}e^{-\frac{T-t}{2}}\cos(W_{t})}{1+\delta_{i}e^{-\frac{T-t}{2}}\sin(W_{t})},\quad t\in[0,T].
\end{aligned}
\end{equation*}
Since $|\delta_{i}|<1$, both $U^{i}$ and $V^{i}$ are bounded. It\^{o}'s formula gives
\begin{equation*}
U_{t}^{i}=\xi^{i}+\int_{t}^{T}\frac{1}{2}|V_{s}^{i}|^{2}\,ds-\int_{t}^{T}V_{s}^{i}\,dW_{s},\quad 1\le i\le2.
\end{equation*}
Define
\begin{equation*}
\begin{aligned}
\mathfrak{m}_{i}(t)&:=\mathbb{E}[U_{t}^{i}],\qquad \mathfrak{q}_{i}(t):=\mathbb{E}[|V_{t}^{i}|^{2}],\\
\varphi_{i}(t)&:=\int_{t}^{T}e^{-A_{i}(s-t)}\Big(\sum\limits_{j=1}^{2}B_{ij}\mathfrak{q}_{j}(s)-A_{i}\mathfrak{m}_{i}(s)\Big)\,ds,\quad 1\le i\le2.
\end{aligned}
\end{equation*}
Then $\varphi_{i}(T)=0$, and differentiating the defining integral gives
\begin{equation*}
\varphi_{i}'(t)=A_{i}\big(\mathfrak{m}_{i}(t)+\varphi_{i}(t)\big)-\sum\limits_{j=1}^{2}B_{ij}\mathfrak{q}_{j}(t).
\end{equation*}
Setting $Y_{t}^{i}:=U_{t}^{i}+\varphi_{i}(t)$ and $Z_{t}^{i}:=V_{t}^{i}$, we have
\begin{equation*}
\begin{aligned}
m_{i}\big(\mathbb{P}_{(Y_{t},Z_{t})}\big)=\mathfrak{m}_{i}(t)+\varphi_{i}(t),\quad r_{j}\big(\mathbb{P}_{(Y_{t},Z_{t})}\big)^{2}=\mathfrak{q}_{j}(t),\quad 1\le i,j\le2.
\end{aligned}
\end{equation*}
Consequently,
\begin{equation*}
F^{i}\big(t,\mathbb{P}_{(Y_{t},Z_{t})}\big)+G^{i}\big(t,Z_{t},\mathbb{P}_{Z_{t}}\big)=-A_{i}\big(\mathfrak{m}_{i}(t)+\varphi_{i}(t)\big)+\sum\limits_{j=1}^{2}B_{ij}\mathfrak{q}_{j}(t)+\frac{1}{2}|V_{t}^{i}|^{2}=-\varphi_{i}'(t)+\frac{1}{2}|V_{t}^{i}|^{2}.
\end{equation*}
Combining this identity with the BSDE for $(U^{i},V^{i})$ and using $\varphi_{i}(T)=0$, we conclude that $(Y,Z)$ solves the given mean-field BSDE. The shifts $\varphi_{i}$ are deterministic and continuous on $[0,T]$. Since $U$ and $V$ are bounded, $(Y,Z)$ belongs to $\mathcal{S}^{\infty}_{\mathbb{F}}(0,T;\mathbb{R}^{2})\times\mathcal{Z}^{2}_{\mathbb{F}}(0,T;\mathbb{R}^{2\times1})$. The uniqueness in this space follows from Theorem \ref{th 4.6}.
\end{example}

\section{Global well-posedness with an unbounded terminal value}

In this section, we study the global well-posedness of mean-field BSDEs with a possibly unbounded terminal value of the form
\begin{equation*}\label{eq 5.1}\tag{5.1}
\xi=\xi^{0}+\int_{0}^{T}N_{s}\,dW_{s},
\end{equation*}
where $\xi^{0}\in L^{\infty}_{\mathcal{F}_{T}}(\Omega;\mathbb{R}^{n})$ and $N\in\mathcal{Z}^{2}_{\mathbb{F}}(0,T;\mathbb{R}^{n\times d})$. Set $M_{t}^{N}:=\int_{0}^{t}N_{s}\,dW_{s}$, $t\in[0,T]$. Then $M^{N}$ is an $\mathbb{R}^{n}$-valued BMO martingale. We consider the mean-field BSDE
\begin{equation*}\label{eq 5.2}\tag{5.2}
Y_{t}=\xi+\int_{t}^{T}f\big(s,Y_{s},Z_{s},\mathbb{P}_{(Y_{s},Z_{s})}\big)\,ds-\int_{t}^{T}Z_{s}\,dW_{s},\quad t\in[0,T],
\end{equation*}
where $f=f(\omega,t,y,z,\mu):\Omega\times[0,T]\times\mathbb{R}^{n}\times\mathbb{R}^{n\times d}\times\mathcal{P}_{2}(\mathbb{R}^{n+n\times d})\to\mathbb{R}^{n}$ is $\mathbb{F}$-progressively measurable for every fixed $(y,z,\mu)\in\mathbb{R}^{n}\times\mathbb{R}^{n\times d}\times\mathcal{P}_{2}(\mathbb{R}^{n+n\times d})$.

The change of variables $Y=\widetilde{Y}+M^{N}$ and $Z=\widetilde{Z}+N$ transforms \eqref{eq 5.2} into a residual BSDE with bounded terminal value $\xi^{0}$. Under the assumptions below, we establish local solvability for the residual equation and use a uniform \emph{a priori} estimate to extend the solution to $[0,T]$.

\medskip
\noindent\textbf{(C1)} There exist three pairwise disjoint subsets $\mathcal{J}_{1},\mathcal{J}_{2},\mathcal{J}_{3}$ of $\{1,\dots,n\}$, any of which may be empty, such that $\mathcal{J}_{1}\cup\mathcal{J}_{2}\cup\mathcal{J}_{3}=\{1,\dots,n\}$.

\smallskip
\noindent (i) If $i\in\mathcal{J}_{1}$, let $g(t,y,z,\mu)$ be either $f^{i}(t,y,z,\mu)$ or $-f^{i}\big(t,\mathcal{S}_{i}^{y}(y),\mathcal{S}_{i}^{z}(z),\mathcal{S}_{i\sharp}\mu\big)$. Then, for $d\mathbb{P}\times dt\text{-}a.e.$ $(\omega,t)\in\Omega\times[0,T]$, and for all $y\in\mathbb{R}^{n}$, $z\in\mathbb{R}^{n\times d}$, and $\mu\in\mathcal{P}_{2}(\mathbb{R}^{n+n\times d})$,
\begin{equation*}
\begin{aligned}
&\frac{\widetilde{\gamma}}{2}|z^{i}|^{2}-\eta_{t}-\sum\limits_{j=i+1}^{n}\big(\rho|z^{j}|^{1+\alpha}+\kappa|z^{j}|^{2}\big)-\big(\rho W_{2}(\mu_{2},\delta_{0})^{1+\alpha}+\kappa W_{2}(\mu_{2},\delta_{0})^{2}\big)-\lambda\sum\limits_{j=1}^{i-1}|z^{j}|^{2}\\
&\hspace{-1em}\le g(t,y,z,\mu)\le\Lambda_{t}+\sum\limits_{j\neq i}\big(\rho|z^{j}|^{1+\alpha}+\kappa|z^{j}|^{2}\big)+\big(\rho W_{2}(\mu_{2},\delta_{0})^{1+\alpha}+\kappa W_{2}(\mu_{2},\delta_{0})^{2}\big)+\frac{\gamma}{2}|z^{i}|^{2}.
\end{aligned}
\end{equation*}

\smallskip
\noindent (ii) If $i\in\mathcal{J}_{2}$, then, for $d\mathbb{P}\times dt\text{-}a.e.$ $(\omega,t)\in\Omega\times[0,T]$, and for all $y\in\mathbb{R}^{n}$, $z\in\mathbb{R}^{n\times d}$, and $\mu\in\mathcal{P}_{2}(\mathbb{R}^{n+n\times d})$,
\begin{equation*}
|f^{i}(t,y,z,\mu)|\le\zeta_{t}+\frac{\gamma}{2}|z^{i}|^{2}+\widehat{\Xi}^{i}(t,z,\mu_{2})|z^{i}|+\rho W_{2}(\mu_{2},\delta_{0})^{1+\alpha},
\end{equation*}
where
\begin{equation*}
\begin{aligned}
\widehat{\Xi}^{i}(t,z,\mu_{2}):=\theta_{t}+\lambda\sum\limits_{j=1}^{i-1}|z^{j}|+\sum\limits_{j=i+1}^{n}\big(\rho|z^{j}|^{\alpha}+\kappa|z^{j}|\big)+\rho W_{2}(\mu_{2},\delta_{0})^{\alpha}+\kappa W_{2}(\mu_{2},\delta_{0}).
\end{aligned}
\end{equation*}

\smallskip
\noindent (iii) If $i\in\mathcal{J}_{3}$, then, for $d\mathbb{P}\times dt\text{-}a.e.$ $(\omega,t)\in\Omega\times[0,T]$, and for all $y\in\mathbb{R}^{n}$, $z\in\mathbb{R}^{n\times d}$, and $\mu\in\mathcal{P}_{2}(\mathbb{R}^{n+n\times d})$,
\begin{equation*}
\begin{aligned}
|f^{i}(t,y,z,\mu)|\le\eta_{t}+\rho|z^{i}|+\sum\limits_{j\neq i}\big(\rho|z^{j}|^{1+\alpha}+\kappa|z^{j}|^{2}\big)+\big(\rho W_{2}(\mu_{2},\delta_{0})^{1+\alpha}+\kappa W_{2}(\mu_{2},\delta_{0})^{2}\big).
\end{aligned}
\end{equation*}

\noindent We also require $N^{i}\equiv0$ for all $i\in\mathcal{J}_{2}$.

\medskip
\noindent\textbf{(C2)} For every $1\le i\le n$, for $d\mathbb{P}\times dt\text{-}a.e.$ $(\omega,t)\in\Omega\times[0,T]$, and for all $y,\bar y\in\mathbb{R}^{n}$, $z,\bar z\in\mathbb{R}^{n\times d}$, and $\mu,\bar\mu\in\mathcal{P}_{2}(\mathbb{R}^{n+n\times d})$,
\begin{equation*}
\begin{aligned}
&\hspace{2em}|f^{i}(t,y,z,\mu)-f^{i}(t,\bar y,\bar z,\bar\mu)|\\
&\le\psi\big(W_{2}(\mu_{1},\delta_{0})\!\vee\! W_{2}(\bar\mu_{1},\delta_{0})\big)\bigg\{\Theta_{t,1+\alpha}(z,\bar z,\mu,\bar\mu)\Big(|y-\bar y|\!+\!W_{2}(\mu_{1},\bar\mu_{1})\Big)\!+\!\Theta_{t,1}(z,\bar z,\mu,\bar\mu)\sum\limits_{j=1}^{i}|z^{j}-\bar z^{j}|\\
&\hspace{6em}+\Big(\Theta_{t,\alpha}(z,\bar z,\mu,\bar\mu)+\kappa\Theta_{t,1}(z,\bar z,\mu,\bar\mu)\Big)\Big(\sum\limits_{j=i+1}^{n}|z^{j}-\bar z^{j}|+W_{2}(\mu_{2},\bar\mu_{2})\Big)\bigg\},
\end{aligned}
\end{equation*}
where, for $\beta\in\{\alpha,1,1+\alpha\}$,
\begin{equation*}
\Theta_{t,\beta}(z,\bar z,\mu,\bar\mu):=|\theta_{t}|^{\beta}+|z|^{\beta}+|\bar z|^{\beta}+W_{2}(\mu_{2},\delta_{0})^{\beta}+W_{2}(\bar\mu_{2},\delta_{0})^{\beta}.
\end{equation*}

\medskip
\noindent\textbf{(C3)} There exist a function $H_{N}\in C^{2}(\mathbb{R}^{n};[0,+\infty))$, constants $c_{N}>0$, $C_{N}\ge0$, $\delta_{N}>0$, and $K_{N}\ge0$, and a process $\ell^{N}\in\mathcal{M}^{\infty}_{\mathbb{F}}(0,T)$ such that the following conditions hold.

\smallskip
\noindent (i) $H_{N}(x)\ge c_{N}|x|^{2}-C_{N}$ for all $x\in\mathbb{R}^{n}$.

\smallskip
\noindent (ii) For $dt\text{-}a.e.$ $t\in[0,T]$ and all $(X,Q)\in L^{\infty}_{\mathcal{F}_{t}}(\Omega;\mathbb{R}^{n})\times L^{2}_{\mathcal{F}_{t}}(\Omega;\mathbb{R}^{n\times d})$, set $\widehat{f}_{t}^{N}(X,Q):=f\big(t,X+M_{t}^{N},Q+N_{t},\mathbb{P}_{(X+M_{t}^{N},\,Q+N_{t})}\big)$. Then
\begin{equation*}
\begin{aligned}
&\hspace{2em}\frac{1}{2}D^{2}H_{N}(X):QQ^{\mathsf{T}}-DH_{N}(X)\cdot\widehat{f}_{t}^{N}(X,Q)\\
&\ge\delta_{N}|Q|^{2}-\ell_{t}^{N}-K_{N}\Big(H_{N}(X)+\mathbb{E}[H_{N}(X)]\Big),\quad \mathbb{P}\text{-}a.s.
\end{aligned}
\end{equation*}

\begin{theorem}\label{th 5.1}
Let $\xi$ have the representation \eqref{eq 5.1} with $\xi^{0}\in L^{\infty}_{\mathcal{F}_{T}}(\Omega;\mathbb{R}^{n})$ and $N\in\mathcal{Z}^{2}_{\mathbb{F}}(0,T;\mathbb{R}^{n\times d})$. Let $q>1$ satisfy $\Lambda\in\mathcal{E}^{\infty}_{q\gamma}(0,T)$ and set $p:=q/(q-1)$. Suppose that $|N|^{2}\in\mathcal{E}^{\infty}_{2q^{\ast}(p\gamma)^{2}}(0,T)$ for some $q^{\ast}>1$. Assume that \textbf{(C1)}--\textbf{(C3)} hold and that, for some $\kappa_{N}>0$, the same Lyapunov data in \textbf{(C3)} can be used for all $\kappa\in[0,\kappa_{N}]$. Then there exists $\kappa_{3}\in(0,\kappa_{N}]$ such that, for every $\kappa\in[0,\kappa_{3}]$, the mean-field BSDE \eqref{eq 5.2} admits a unique global adapted solution $(Y,Z)$ satisfying $\big(Y-M^{N},\,Z-N\big)\in\mathcal{S}^{\infty}_{\mathbb{F}}(0,T;\mathbb{R}^{n})\times\mathcal{Z}^{2}_{\mathbb{F}}(0,T;\mathbb{R}^{n\times d})$. The constant $\kappa_{3}$ depends only on $n,T,q,q^{\ast}$, the fixed structural data in \textbf{(C1)}--\textbf{(C2)}, the Lyapunov data in \textbf{(C3)}, $\kappa_{N}$, $\Vert\xi^{0}\Vert_{\infty}$, and $\big\Vert |N|^{2}\big\Vert_{\mathcal{E}^{\infty}_{2q^{\ast}(p\gamma)^{2}}(0,T)}$.
\end{theorem}

\begin{proof}
Set $\widetilde{Y}:=Y-M^{N}$ and $\widetilde{Z}:=Z-N$. Substituting \eqref{eq 5.1} into \eqref{eq 5.2} gives the residual equation
\begin{equation*}\label{eq 5.3}\tag{5.3}
\widetilde{Y}_{t}=\xi^{0}+\int_{t}^{T}\widehat{f}_{s}^{N}\big(\widetilde{Y}_{s},\widetilde{Z}_{s}\big)\,ds-\int_{t}^{T}\widetilde{Z}_{s}\,dW_{s},\quad t\in[0,T].
\end{equation*}
It therefore suffices to show that \eqref{eq 5.3} admits a unique solution in $\mathcal{S}^{\infty}_{\mathbb{F}}(0,T;\mathbb{R}^{n})\times\mathcal{Z}^{2}_{\mathbb{F}}(0,T;\mathbb{R}^{n\times d})$. Applying the componentwise sign transformation of Remark \ref{re 3.1} to \eqref{eq 5.1} and \eqref{eq 5.2}, we may assume that \textbf{(C1)(i)} holds with $g=f^{i}$ for every $i\in\mathcal{J}_{1}$. The transformed equation satisfies \textbf{(C3)} with Lyapunov function $H_{N}\circ\mathcal{R}_{\chi}^{y}$ and the same constants.

\smallskip
\noindent\textbf{Step 1. Shifted growth bounds.} Set $\varepsilon_{\gamma}:=(q-1)/(q+1)$ and $\gamma^{\sharp}:=\gamma(1+\varepsilon_{\gamma})=2q\gamma/(q+1)$. By Young's inequality, the diagonal quadratic term in the upper bound of \textbf{(C1)(i)} is controlled by $\frac{\gamma}{2}|v+w|^{2}\le\frac{\gamma^{\sharp}}{2}|v|^{2}+p\gamma|w|^{2}$. For $1<q_{0}<(q+1)/2$, let $q_{1}:=(q+1)/(2q_{0})$ and $p_{1}:=q_{1}/(q_{1}-1)$. Then $q_{1}q_{0}\gamma^{\sharp}=q\gamma$ and $p_{1}q_{0}\gamma^{\sharp}p\gamma\to2(p\gamma)^{2}$ as $q_{0}\downarrow1$. Since $q^{\ast}>1$, we can choose $q_{0}$ close enough to $1$ and then choose $\varepsilon_{\ast}>0$ and $\overline{\kappa}_{N}\in(0,1]$ such that
\begin{equation*}
p_{1}q_{0}\gamma^{\sharp}\big(p\gamma+\varepsilon_{\ast}+2\overline{\kappa}_{N}\big)\le2q^{\ast}(p\gamma)^{2}.
\end{equation*}

\noindent Write $m_{t}:=\Vert N_{t}\Vert_{L^{2}(\Omega)}$ and set $\rho^{\sharp}:=2\rho$, $\lambda^{\sharp}:=2\lambda$, and $\kappa^{\sharp}:=2\kappa$. For any square-integrable matrix-valued random variable $V$, we have $W_{2}(\mathbb{P}_{V+N_{t}},\delta_{0})=\Vert V+N_{t}\Vert_{L^{2}(\Omega)}\le\Vert V\Vert_{L^{2}(\Omega)}+m_{t}$. Choose $C_{\ast}\ge0$ such that $2n\rho x^{1+\alpha}\le\varepsilon_{\ast}x^{2}+C_{\ast}$ for all $x\ge0$. Using $(a+b)^{\beta}\le2(a^{\beta}+b^{\beta})$ for $a,b\ge0$ and $\beta\in\{1+\alpha,2\}$, we may take the shifted coefficient processes, for $0\le\kappa\le\overline{\kappa}_{N}$, to be
\begin{equation*}
\begin{aligned}
\Lambda_{t}^{N}&:=\Lambda_{t}+C_{\ast}+2\rho m_{t}^{1+\alpha}+2\overline{\kappa}_{N}m_{t}^{2}+\big(p\gamma+\varepsilon_{\ast}+2\overline{\kappa}_{N}\big)|N_{t}|^{2},\\
\eta_{t}^{N}&:=\eta_{t}+\rho|N_{t}|+2\rho\Big(\sum\limits_{j=1}^{n}|N_{t}^{j}|^{1+\alpha}+m_{t}^{1+\alpha}\Big)+\Big(\frac{\widetilde{\gamma}}{2}+2\lambda+2\overline{\kappa}_{N}\Big)|N_{t}|^{2}+2\overline{\kappa}_{N}m_{t}^{2},\\
\zeta_{t}^{N}&:=\zeta_{t}+2\rho m_{t}^{1+\alpha},\\
\theta_{t}^{N}&:=\theta_{t}+(\lambda+\overline{\kappa}_{N})\sum\limits_{j=1}^{n}|N_{t}^{j}|+\rho\sum\limits_{j=1}^{n}|N_{t}^{j}|^{\alpha}+\rho m_{t}^{\alpha}+\overline{\kappa}_{N}m_{t}.
\end{aligned}
\end{equation*}
In the upper bound of \textbf{(C1)(i)}, the off-diagonal subquadratic terms involving $N_{t}$ contribute at most $\varepsilon_{\ast}|N_{t}|^{2}+C_{\ast}$. For the lower bound, $|z^{i}+N_{t}^{i}|^{2}\ge\frac12|z^{i}|^{2}-|N_{t}^{i}|^{2}$ yields the diagonal term $\frac{\widetilde{\gamma}}{4}|z^{i}|^{2}$. In \textbf{(C1)(ii)}, $N^{i}\equiv0$ gives $|z^{i}+N_{t}^{i}|=|z^{i}|$. By $(a+b)^{\alpha}\le a^{\alpha}+b^{\alpha}$ for $a,b\ge0$, the additional terms in the coefficient of $|z^{i}|$ are absorbed into $\theta_{t}^{N}$. The additive term $\rho W_{2}(\mathbb{P}_{V+N_{t}},\delta_{0})^{1+\alpha}$ is bounded by $\rho^{\sharp}\Vert V\Vert_{L^{2}(\Omega)}^{1+\alpha}+2\rho m_{t}^{1+\alpha}$, with the latter term included in $\zeta_{t}^{N}$. Finally, in \textbf{(C1)(iii)}, $\rho|z^{i}+N_{t}^{i}|\le\rho|z^{i}|+\rho|N_{t}|$, which accounts for the term $\rho|N_{t}|$ in $\eta_{t}^{N}$.

Since $m\in L^{2}(0,T)$ and $|N|^{2}\in\mathcal{M}^{\infty}_{\mathbb{F}}(0,T)$, H\"{o}lder's inequality gives $\eta^{N}\in\mathcal{M}^{\infty}_{\mathbb{F}}(0,T)$, $\zeta^{N}\in\mathcal{L}^{\infty}_{\mathbb{F}}(0,T)$, and $\theta^{N}\in\mathcal{Z}^{2}_{\mathbb{F}}(0,T;\mathbb{R}_{+})$. Together with the integrability of the deterministic terms in $\Lambda^{N}$, the choice of the conjugate exponents $q_{1}$ and $p_{1}$ gives $\Lambda^{N}\in\mathcal{E}^{\infty}_{q_{0}\gamma^{\sharp}}(0,T)$ by Remark \ref{re 2.1}(ii)--(iii). By Remark \ref{re 2.1}(i), $\Vert N\Vert_{\mathcal{Z}^{2}_{\mathbb{F}}(0,T)}^{2}\le\big\Vert |N|^{2}\big\Vert_{\mathcal{E}^{\infty}_{2q^{\ast}(p\gamma)^{2}}(0,T)}$, so the four shifted coefficient norms are bounded in terms of the data in the theorem, uniformly for $0\le\kappa\le\overline{\kappa}_{N}$.

\smallskip
\noindent\textbf{Step 2. Local solvability.} Fix $R>0$, a deterministic interval $[a,b]\subset[0,T]$ of length $h:=b-a>0$, and a terminal value $\chi\in L^{\infty}_{\mathcal{F}_{b}}(\Omega;\mathbb{R}^{n})$ with $\Vert\chi\Vert_{\infty}\le R$. For a given input $(\Phi,\Psi)$, freeze the law at $\mu_{t}^{N,\Phi,\Psi}:=\mathbb{P}_{(\Phi_{t}+M_{t}^{N},\,\Psi_{t}+N_{t})}$. Following \eqref{eq 3.19}--\eqref{eq 3.20}, construct the output $(U,Q)$ row by row, using terminal value $\chi^{i}$ and scalar generator
\begin{equation*}
G_{t}^{i}(v):=f^{i}\Big(t,\Phi_{t}+M_{t}^{N},\mathfrak{M}(Q_{t}^{1},\dots,Q_{t}^{i-1},v,\Psi_{t}^{i+1},\dots,\Psi_{t}^{n})+N_{t},\mu_{t}^{N,\Phi,\Psi}\Big).
\end{equation*}
The shifted bounds from Step 1 have the same form as the three scalar growth bounds used in the proof of Proposition \ref{prop 3.3}. Since $G^{i}$ is independent of the scalar state variable, we take $L=0$ and $\varphi\equiv0$ in the growth conditions. For $i\in\mathcal{J}_{1}$ and $i\in\mathcal{J}_{3}$, applying Lemma \ref{le 3.2} with $(q,u)=(q_{0},\gamma^{\sharp})$ and imposing \eqref{eq 3.3} with $\kappa^{\sharp}$ in place of $\kappa$ yields \textbf{(D1)} and \textbf{(D4)}, respectively. For $i\in\mathcal{J}_{2}$, the source term is bounded by $\zeta_{t}^{N}+\rho^{\sharp}\Vert\Psi_{t}\Vert_{L^{2}(\Omega)}^{1+\alpha}$. The estimates in \eqref{eq 3.34}--\eqref{eq 3.35}, applied with the shifted coefficients, give \textbf{(D3)}.

To verify \textbf{(D5)}, use the triangle inequality and It\^{o}'s isometry to obtain
\begin{equation*}
W_{2}\big((\mu_{t}^{N,\Phi,\Psi})_{1},\delta_{0}\big)\le\Vert\Phi\Vert_{\mathcal{S}^{\infty}_{\mathbb{F}}(a,b)}+\Vert N\Vert_{\mathcal{Z}^{2}_{\mathbb{F}}(0,T)}.
\end{equation*}
For inputs in $\mathbb{B}^{b}_{h}(C)$, the $\psi$ factor in \textbf{(C2)} is therefore bounded by $\psi\big(C+\Vert N\Vert_{\mathcal{Z}^{2}_{\mathbb{F}}(0,T)}\big)$. Varying $v$ changes only the $i$-th row of the matrix argument of $f^{i}$, while the law remains fixed. Applying \textbf{(C2)} as in \eqref{eq 3.28} gives \textbf{(D5)} with $L=0$. The shift contributes at most $2(|N_{t}|+m_{t})$ to the BMO coefficient in that estimate. The scalar lemmas in the Appendix and the recursion \eqref{eq 3.16}, applied with terminal bound $R$ and the shifted coefficients, then give a self-map on $\mathbb{B}^{b}_{h}(C_{R}^{N})$ for sufficiently small $h$ and $\kappa$. As in Corollary \ref{cor 3.5}, the bound $C_{R}^{N}$ and the restrictions on $h$ and $\kappa$ can be chosen uniformly over deterministic intervals $[a,b]\subset[0,T]$ and terminal values $\chi$ with $\Vert\chi\Vert_{\infty}\le R$.

Consider two inputs $(\Phi,\Psi)$ and $(\overline{\Phi},\overline{\Psi})$ with outputs $(U,Q)$ and $(\overline{U},\overline{Q})$ satisfying the scalar equations with a common terminal value. Assume that all four process pairs belong to $\mathbb{B}^{b}_{h}(C)$. The common shifts cancel in the pointwise increments. Coupling the shifted inputs on the same probability space bounds the Wasserstein distances between the corresponding first and second marginals by $\Vert\Phi_{t}-\overline{\Phi}_{t}\Vert_{L^{2}(\Omega)}$ and $\Vert\Psi_{t}-\overline{\Psi}_{t}\Vert_{L^{2}(\Omega)}$, respectively. By the triangle inequality and the second-marginal bound from Step 1, the shifted weights are bounded by constant multiples of those in \eqref{eq 3.47}--\eqref{eq 3.49} with $\theta_{t}$ replaced by $\theta_{t}+|N_{t}|+m_{t}$. This process belongs to $\mathcal{Z}^{2}_{\mathbb{F}}(0,T;\mathbb{R}_{+})$ because $N\in\mathcal{Z}^{2}_{\mathbb{F}}(0,T;\mathbb{R}^{n\times d})$ and $m$ is deterministic and belongs to $L^{2}(0,T)$. These bounds and the bound on the $\psi$ factor allow us to apply the row-by-row argument in \eqref{eq 3.41}--\eqref{eq 3.60}. For $h\le1$, this gives
\begin{equation*}
\Vert(U-\overline{U},Q-\overline{Q})\Vert_{a,b}^{2}\le\Gamma_{C}^{N}\big(h^{1-\alpha}+\kappa^{2}\big)\Vert(\Phi-\overline{\Phi},\Psi-\overline{\Psi})\Vert_{a,b}^{2},
\end{equation*}
where $\Vert(X,V)\Vert_{a,b}^{2}:=\Vert X\Vert_{\mathcal{S}^{\infty}_{\mathbb{F}}(a,b)}^{2}+\Vert V\Vert_{\mathcal{Z}^{2}_{\mathbb{F}}(a,b)}^{2}$. The constant $\Gamma_{C}^{N}$ depends only on $C$, the fixed data in \textbf{(C2)}, $T$, and $\Vert N\Vert_{\mathcal{Z}^{2}_{\mathbb{F}}(0,T)}$.

Taking $C=C_{R}^{N}$, choose $\varepsilon_{R}^{N}\in(0,1]$ and $\kappa_{R}^{N}\in(0,\overline{\kappa}_{N}]$ small enough that the map preserves $\mathbb{B}^{b}_{h}(C_{R}^{N})$ whenever $0<h\le\varepsilon_{R}^{N}$ and $0\le\kappa\le\kappa_{R}^{N}$, and that $\Gamma_{C_{R}^{N}}^{N}\big((\varepsilon_{R}^{N})^{1-\alpha}+(\kappa_{R}^{N})^{2}\big)<1$. The map is then a contraction, and its fixed point solves the residual equation on $[a,b]$ with terminal value $\chi$.

\smallskip
\noindent\textbf{Step 3. Global existence and uniqueness.} For $r\in(0,T]$, let $(\widetilde{Y},\widetilde{Z})$ be any bounded--BMO solution of \eqref{eq 5.3} on $[T-r,T]$. Set
\begin{equation*}\label{eq 5.4}\tag{5.4}
\begin{aligned}
K_{\xi^{0}}^{N}&:=\Vert H_{N}(\xi^{0})\Vert_{\infty},\qquad K_{\ell}^{N}:=\Vert\ell^{N}\Vert_{\mathcal{M}^{\infty}_{\mathbb{F}}(0,T)},\\
K_{0}^{N}&:=\big(K_{\xi^{0}}^{N}+K_{\ell}^{N}\big)e^{2K_{N}T},\qquad J_{Y}^{N}:=\frac{K_{0}^{N}+C_{N}}{c_{N}},\\
J_{Z}^{N}&:=\frac{K_{\xi^{0}}^{N}+K_{\ell}^{N}+2K_{N}TK_{0}^{N}}{\delta_{N}},\qquad J^{N}:=\sqrt{J_{Y}^{N}}+J_{Z}^{N}.
\end{aligned}
\end{equation*}
Since $DH_{N}(\widetilde{Y})$ is bounded and $\widetilde{Z}$ is BMO, the stochastic integral in It\^{o}'s formula for $H_{N}(\widetilde{Y})$ is a square-integrable martingale. Taking conditional expectations on $[\tau,T]$ for $\tau\in\mathscr{T}[T-r,T]$ and using \textbf{(C3)(ii)} with $(X,Q)=(\widetilde{Y}_{t},\widetilde{Z}_{t})$ gives the analogue of \eqref{eq 4.4}, with mean term $\mathbb{E}[H_{N}(\widetilde{Y}_{t})]$. The backward Gronwall argument in Proposition \ref{prop 4.1} then yields
\begin{equation*}\label{eq 5.5}\tag{5.5}
\begin{aligned}
\Vert\widetilde{Y}\Vert_{\mathcal{S}^{\infty}_{\mathbb{F}}(T-r,T)}^{2}\le J_{Y}^{N},\qquad
\Vert\widetilde{Z}\Vert_{\mathcal{Z}^{2}_{\mathbb{F}}(T-r,T)}^{2}\le J_{Z}^{N},\qquad
\Vert\widetilde{Y}\Vert_{\mathcal{S}^{\infty}_{\mathbb{F}}(T-r,T)}+\Vert\widetilde{Z}\Vert_{\mathcal{Z}^{2}_{\mathbb{F}}(T-r,T)}^{2}\le J^{N}.
\end{aligned}
\end{equation*}
These bounds are uniform in $r$ and $\kappa\in[0,\kappa_{N}]$. Since $K_{\xi^{0}}^{N}\le\sup_{|x|\le\Vert\xi^{0}\Vert_{\infty}}H_{N}(x)$, the bounds can be chosen in terms of $\Vert\xi^{0}\Vert_{\infty}$ and the Lyapunov data.

Set $R_{N}:=1+\sqrt{J_{Y}^{N}}$ and $\kappa_{\mathrm{e}}:=\kappa_{N}\wedge\kappa_{R_{N}}^{N}$. By \textbf{(C3)(i)} and \eqref{eq 5.4}, $\Vert\xi^{0}\Vert_{\infty}\le\sqrt{J_{Y}^{N}}<R_{N}$. For $0\le\kappa\le\kappa_{\mathrm{e}}$, apply Step 2 successively backward on a partition of $[0,T]$ with mesh at most $\varepsilon_{R_{N}}^{N}$. As in the proof of Theorem \ref{th 4.2}, \eqref{eq 5.5} bounds the left endpoint value of the solution on each interval $[b,T]$ by $\sqrt{J_{Y}^{N}}<R_{N}$. This value serves as the terminal value on the next interval. Pasting the local solutions yields a bounded--BMO solution of \eqref{eq 5.3} on $[0,T]$.

For the uniqueness, let $(\widetilde{Y},\widetilde{Z})$ and $(\overline{Y},\overline{Z})$ be two bounded--BMO solutions of \eqref{eq 5.3} on $[0,T]$. On any interval $[a,b]\subset[0,T]$ with $b-a\le1$ and $\widetilde{Y}_{b}=\overline{Y}_{b}$, apply the difference estimate of Step 2 with each solution as both input and output. By \eqref{eq 5.5} with $r=T$, we may take $C=J^{N}$. Writing $D_{a,b}^{N}:=\Vert(\widetilde{Y}-\overline{Y},\widetilde{Z}-\overline{Z})\Vert_{a,b}^{2}$, we obtain
\begin{equation*}\label{eq 5.6}\tag{5.6}
D_{a,b}^{N}\le\Gamma_{J^{N}}^{N}\big((b-a)^{1-\alpha}+\kappa^{2}\big)D_{a,b}^{N}.
\end{equation*}
Choose $h_{N}\in(0,1]$ and $\kappa_{\mathrm{u}}>0$ such that $\Gamma_{J^{N}}^{N}(h_{N}^{1-\alpha}+\kappa_{\mathrm{u}}^{2})<1$, and set $\kappa_{3}:=\kappa_{\mathrm{e}}\wedge\kappa_{\mathrm{u}}$. For $0\le\kappa\le\kappa_{3}$, applying \eqref{eq 5.6} successively backward on a partition with mesh at most $h_{N}$, starting from the common terminal value $\xi^{0}$, gives the uniqueness for \eqref{eq 5.3}. Reversing the sign transformation and the shift gives the existence and the uniqueness for \eqref{eq 5.2} in the stated class.
\end{proof}

The following example illustrates Theorem \ref{th 5.1} and shows that the shifted Lyapunov condition \textbf{(C3)} is compatible with an unbounded terminal value and dependence on the laws of $Y$ and $Z$.

\begin{example}\label{ex unbounded}
Let $c=(c_{1},\dots,c_{n})^{\mathsf{T}}\in\mathbb{R}^{n}$. Let $\mathfrak{a}=(\mathfrak{a}_{1},\dots,\mathfrak{a}_{n})^{\mathsf{T}}:[0,T]\to\mathbb{R}^{n}$ and $\mathfrak{g}=(\mathfrak{g}^{1},\dots,\mathfrak{g}^{n})^{\mathsf{T}}:[0,T]\to\mathbb{R}^{n\times d}$ be bounded measurable deterministic functions, and let $b_{ij}\in\mathbb{R}$, $1\le i,j\le n$, $i\ne j$, be constants. Set
\begin{equation*}
\xi^{i}:=c_{i}+\int_{0}^{T}\mathfrak{g}_{s}^{i}\,dW_{s},\quad 1\le i\le n.
\end{equation*}
Then \eqref{eq 5.1} holds with $\xi^{0}=c$ and $N_{t}=\mathfrak{g}_{t}$. If $\int_{0}^{T}|\mathfrak{g}_{s}^{i}|^{2}\,ds>0$ for some $i$, then $\xi^{i}$ is a nondegenerate Gaussian random variable, and hence $\xi$ is unbounded.

Consider \eqref{eq 5.2} with
\begin{equation*}
\begin{aligned}
f^{i}(t,y,z,\mu):=\mathfrak{a}_{i}(t)+\sin\big(m_{i}(\mu)\big)+\arctan\big(r(\mu)\big)+\sum\limits_{j\ne i}b_{ij}\tanh\big(|z^{j}|\big)+\frac{1}{2}|z^{i}|^{2},\quad 1\le i\le n.
\end{aligned}
\end{equation*}
Set $a_{\ast}:=\max_{1\le i\le n}\sup_{t\in[0,T]}|\mathfrak{a}_{i}(t)|$, $b_{\ast}:=\max_{1\le i\le n}\sum_{j\ne i}|b_{ij}|$, $A_{\ast}:=a_{\ast}+1+\frac{\pi}{2}+b_{\ast}$, and $\rho_{\ast}:=1+b_{\ast}$.

Take $\kappa=0$, $\mathcal{J}_{1}=\{1,\dots,n\}$, and $\mathcal{J}_{2}=\mathcal{J}_{3}=\varnothing$. Since
\begin{equation*}
\Big|\mathfrak{a}_{i}(t)+\sin\big(m_{i}(\mu)\big)+\arctan\big(r(\mu)\big)+\sum\limits_{j\ne i}b_{ij}\tanh\big(|z^{j}|\big)\Big|\le A_{\ast},
\end{equation*}
condition \textbf{(C1)(i)} holds with $g=f^{i}$, $\alpha=\frac{1}{2}$, $\widetilde{\gamma}=\gamma=1$, $\rho=\rho_{\ast}$, $\lambda=0$, and $\eta_{t}=\Lambda_{t}=A_{\ast}$.

Since $f^{i}$ is independent of $y$ and $\sin$, $\arctan$, and $\tanh$ are $1$-Lipschitz, \eqref{eq 2.1} and the reverse triangle inequality give
\begin{equation*}
\begin{aligned}
\big|f^{i}(t,y,z,\mu)-f^{i}(t,\bar y,\bar z,\bar\mu)\big|\le W_{2}(\mu_{1},\bar\mu_{1})+W_{2}(\mu_{2},\bar\mu_{2})+\sum\limits_{j\ne i}|b_{ij}|\,|z^{j}-\bar z^{j}|+\frac{|z^{i}|+|\bar z^{i}|}{2}|z^{i}-\bar z^{i}|.
\end{aligned}
\end{equation*}
With $\theta_{t}\equiv1$, we have $\Theta_{t,\beta}\ge1$ for $\beta\in\{\frac{1}{2},1,\frac{3}{2}\}$ and $\Theta_{t,1}\ge |z^{i}|+|\bar z^{i}|$. Thus \textbf{(C2)} holds with $\psi\equiv\rho_{\ast}$ and $\theta_{t}\equiv1$.

To verify \textbf{(C3)}, fix $\beta>1$ and set
\begin{equation*}
H_{N}(x):=\sum\limits_{i=1}^{n}\big(\cosh(\beta x^{i})-1\big),\quad x\in\mathbb{R}^{n}.
\end{equation*}
Since $\cosh(u)-1\ge u^{2}/2$, we have $H_{N}(x)\ge\frac{\beta^{2}}{2}|x|^{2}$. Thus \textbf{(C3)(i)} holds with $c_{N}=\beta^{2}/2$ and $C_{N}=0$.

Fix $t\in[0,T]$ and $(X,Q)\in L^{\infty}_{\mathcal{F}_{t}}(\Omega;\mathbb{R}^{n})\times L^{2}_{\mathcal{F}_{t}}(\Omega;\mathbb{R}^{n\times d})$. Since $\mathbb{E}[M_{t}^{N}]=0$, we have $m_{i}\big(\mathbb{P}_{(X+M_{t}^{N},\,Q+\mathfrak{g}_{t})}\big)=\mathbb{E}[X^{i}]$. Define
\begin{equation*}
\begin{aligned}
B_{t}^{i}(X,Q):=\mathfrak{a}_{i}(t)+\sin\big(\mathbb{E}[X^{i}]\big)+\arctan\Big(W_{2}\big(\mathbb{P}_{Q+\mathfrak{g}_{t}},\delta_{0}\big)\Big)+\sum\limits_{j\ne i}b_{ij}\tanh\big(|Q^{j}+\mathfrak{g}_{t}^{j}|\big),
\end{aligned}
\end{equation*}
so that $|B_{t}^{i}(X,Q)|\le A_{\ast}$ and $\big(\widehat{f}_{t}^{N}(X,Q)\big)^{i}=B_{t}^{i}(X,Q)+\frac{1}{2}|Q^{i}+\mathfrak{g}_{t}^{i}|^{2}$.

Set $G_{\ast}:=\sup_{t\in[0,T]}|\mathfrak{g}_{t}|$ and
\begin{equation*}
L_{\beta}^{N}:=\beta A_{\ast}+\frac{\beta(\beta+1)}{2(\beta-1)}G_{\ast}^{2}.
\end{equation*}
By Young's inequality, $|Q^{i}+\mathfrak{g}_{t}^{i}|^{2}\le\frac{\beta+1}{2}|Q^{i}|^{2}+\frac{\beta+1}{\beta-1}|\mathfrak{g}_{t}^{i}|^{2}$. Using also $|\sinh(u)|\le\cosh(u)$ and $\cosh(u)\ge1$, we obtain
\begin{equation*}
\begin{aligned}
&\hspace{2em}\frac{1}{2}D^{2}H_{N}(X):QQ^{\mathsf{T}}-DH_{N}(X)\cdot\widehat{f}_{t}^{N}(X,Q)\\
&=\sum\limits_{i=1}^{n}\Bigg[\frac{\beta^{2}}{2}\cosh(\beta X^{i})|Q^{i}|^{2}-\beta\sinh(\beta X^{i})B_{t}^{i}(X,Q)-\frac{\beta}{2}\sinh(\beta X^{i})|Q^{i}+\mathfrak{g}_{t}^{i}|^{2}\Bigg]\\
&\ge\frac{\beta(\beta-1)}{4}\sum\limits_{i=1}^{n}\cosh(\beta X^{i})|Q^{i}|^{2}-L_{\beta}^{N}\sum\limits_{i=1}^{n}\cosh(\beta X^{i})\\
&\ge\frac{\beta(\beta-1)}{4}|Q|^{2}-nL_{\beta}^{N}-L_{\beta}^{N}\Big(H_{N}(X)+\mathbb{E}[H_{N}(X)]\Big).
\end{aligned}
\end{equation*}
Thus \textbf{(C3)(ii)} holds with $\delta_{N}=\frac{\beta(\beta-1)}{4}$, $K_{N}=L_{\beta}^{N}$, and $\ell_{t}^{N}\equiv nL_{\beta}^{N}$. Since $\Lambda$ and $N=\mathfrak{g}$ are bounded, $N\in\mathcal{Z}^{2}_{\mathbb{F}}(0,T;\mathbb{R}^{n\times d})$ and the exponential integrability assumptions in Theorem \ref{th 5.1} hold.

For $1\le i\le n$, let $q_{i}$ be the unique absolutely continuous solution of the deterministic terminal-value problem
\begin{equation*}
\Bigg\{
\begin{aligned}
q_{i}'(t)={}&-\mathfrak{a}_{i}(t)-\sin\big(q_{i}(t)\big)-\arctan\big(|\mathfrak{g}_{t}|\big)-\sum\limits_{j\ne i}b_{ij}\tanh\big(|\mathfrak{g}_{t}^{j}|\big)-\frac{1}{2}|\mathfrak{g}_{t}^{i}|^{2},
\quad \text{for } a.e.\ t\in[0,T],\\
q_{i}(T)={}&c_{i}.
\end{aligned}
\end{equation*}
Define
\begin{equation*}
Y_{t}^{i}:=q_{i}(t)+\int_{0}^{t}\mathfrak{g}_{s}^{i}\,dW_{s},\qquad Z_{t}^{i}:=\mathfrak{g}_{t}^{i},\qquad 1\le i\le n.
\end{equation*}
Then $m_{i}\big(\mathbb{P}_{(Y_{t},Z_{t})}\big)=q_{i}(t)$ and $r\big(\mathbb{P}_{(Y_{t},Z_{t})}\big)=|\mathfrak{g}_{t}|$. The equation for $q_{i}$ gives $f^{i}\big(t,Y_{t},Z_{t},\mathbb{P}_{(Y_{t},Z_{t})}\big)=-q_{i}'(t)$ for $dt\text{-}a.e.$ $t\in[0,T]$. Since $q_{i}(T)=c_{i}$, integrating this identity yields \eqref{eq 5.2}. Moreover, $(Y-M^{N},Z-N)=(q,0)$, where $q:=(q_{1},\dots,q_{n})^{\mathsf{T}}$ is deterministic, continuous, and bounded on $[0,T]$. By Theorem \ref{th 5.1}, $(Y,Z)$ is the unique global adapted solution of \eqref{eq 5.2} satisfying $(Y-M^{N},Z-N)\in\mathcal{S}^{\infty}_{\mathbb{F}}(0,T;\mathbb{R}^{n})\times\mathcal{Z}^{2}_{\mathbb{F}}(0,T;\mathbb{R}^{n\times d})$.
\end{example}

\appendix

\section{Auxiliary results for one-dimensional quadratic BSDEs}

Following \cite[Propositions A.1--A.3]{FH25}, we present results on the existence and the uniqueness of solutions, together with \emph{a priori} estimates, for the one-dimensional BSDE
\begin{equation*}\label{eq A.1}\tag{A.1}
\begin{aligned}
Y_{t}=\xi+\int_{t}^{T}G(s,Y_{s},Z_{s})\,ds-\int_{t}^{T}Z_{s}\,dW_{s},\quad t\in[0,T],
\end{aligned}
\end{equation*}
where $\xi\in L^{\infty}_{\mathcal{F}_{T}}(\Omega;\mathbb{R})$ and the generator $G:\Omega\times[0,T]\times\mathbb{R}\times\mathbb{R}^{d}\to\mathbb{R}$ is $\mathbb{F}$-progressively measurable for every fixed $(y,z)\in\mathbb{R}\times\mathbb{R}^{d}$. We assume that $(y,z)\mapsto G(\omega,t,y,z)$ is continuous for $d\mathbb{P}\times dt\text{-}a.e.$ $(\omega,t)\in\Omega\times[0,T]$. We consider the following conditions on $G$.

\medskip
\noindent\textbf{(D1)} There exist constants $L\ge0$, $0<\gamma^{\ast}\le\gamma$, a nondecreasing continuous function $\varphi:[0,+\infty)\to[0,+\infty)$, and two processes $\eta^{(G)}\in\mathcal{M}^{\infty}_{\mathbb{F}}(0,T)$, $\Lambda^{(G)}\in\mathcal{E}^{\infty}_{\gamma e^{LT}}(0,T)$ such that, for $d\mathbb{P}\times dt\text{-}a.e.$ $(\omega,t)\in\Omega\times[0,T]$ and all $y\in\mathbb{R}$, $z\in\mathbb{R}^{d}$,
\begin{equation*}
\begin{aligned}
\frac{\gamma^{\ast}}{2}|z|^{2}-\eta^{(G)}_{t}-L|y|\le G(t,y,z)\le\Lambda^{(G)}_{t}+\big\{L|y|{\mathbf{1}}_{\{y>0\}}+\varphi(|y|){\mathbf{1}}_{\{y<0\}}\big\}+\frac{\gamma}{2}|z|^{2}.
\end{aligned}
\end{equation*}

\noindent\textbf{(D2)} There exist constants $L\ge0$, $0<\gamma^{\ast}\le\gamma$, a nondecreasing continuous function $\varphi:[0,+\infty)\to[0,+\infty)$, and two processes $\eta^{(G)}\in\mathcal{M}^{\infty}_{\mathbb{F}}(0,T)$, $\Lambda^{(G)}\in\mathcal{E}^{\infty}_{\gamma e^{LT}}(0,T)$ such that, for $d\mathbb{P}\times dt\text{-}a.e.$ $(\omega,t)\in\Omega\times[0,T]$ and all $y\in\mathbb{R}$, $z\in\mathbb{R}^{d}$,
\begin{equation*}
\begin{aligned}
\frac{\gamma^{\ast}}{2}|z|^{2}-\eta^{(G)}_{t}-L|y|\le -G(t,-y,-z)\le\Lambda^{(G)}_{t}+\big\{L|y|{\mathbf{1}}_{\{y>0\}}+\varphi(|y|){\mathbf{1}}_{\{y<0\}}\big\}+\frac{\gamma}{2}|z|^{2}.
\end{aligned}
\end{equation*}

\noindent\textbf{(D3)} There exist constants $L\ge0$, $\gamma>0$, a nondecreasing continuous function $\varphi:[0,+\infty)\to[0,+\infty)$, and two processes $\zeta^{(G)}\in\mathcal{L}^{\infty}_{\mathbb{F}}(0,T)$, $\theta^{(G)}\in\mathcal{Z}^{2}_{\mathbb{F}}(0,T;\mathbb{R}_{+})$ such that, for $d\mathbb{P}\times dt\text{-}a.e.$ $(\omega,t)\in\Omega\times[0,T]$ and all $y\in\mathbb{R}$, $z\in\mathbb{R}^{d}$,
\begin{equation*}
\begin{aligned}
-\big\{L|y|{\mathbf{1}}_{\{y<0\}}+\varphi(|y|){\mathbf{1}}_{\{y>0\}}\big\}-\Upsilon(t,z)\le G(t,y,z)\le\big\{L|y|{\mathbf{1}}_{\{y>0\}}+\varphi(|y|){\mathbf{1}}_{\{y<0\}}\big\}+\Upsilon(t,z),
\end{aligned}
\end{equation*}
where
\begin{equation*}
\begin{aligned}
\Upsilon(t,z):=\zeta^{(G)}_{t}+\theta^{(G)}_{t}|z|+\frac{\gamma}{2}|z|^{2}.
\end{aligned}
\end{equation*}

\noindent\textbf{(D4)} There exist constants $L\ge0$, $\varrho\ge0$, a nondecreasing continuous function $\varphi:[0,+\infty)\to[0,+\infty)$, and a process $\eta^{(G)}\in\mathcal{M}^{\infty}_{\mathbb{F}}(0,T)$ such that, for $d\mathbb{P}\times dt\text{-}a.e.$ $(\omega,t)\in\Omega\times[0,T]$ and all $y\in\mathbb{R}$, $z\in\mathbb{R}^{d}$,
\begin{equation*}
\begin{aligned}
-\eta^{(G)}_{t}\!-\!\big\{L|y|{\mathbf{1}}_{\{y<0\}}\!+\!\varphi(|y|){\mathbf{1}}_{\{y>0\}}\big\}\!-\!\varrho|z|\le G(t,y,z)\le \eta^{(G)}_{t}\!+\!\big\{L|y|{\mathbf{1}}_{\{y>0\}}\!+\!\varphi(|y|){\mathbf{1}}_{\{y<0\}}\big\}\!+\!\varrho|z|.
\end{aligned}
\end{equation*}

\noindent\textbf{(D5)} There exist constants $L\ge0$, $M\ge0$, and a process $\theta^{(G)}\in\mathcal{Z}^{2}_{\mathbb{F}}(0,T;\mathbb{R}_{+})$ such that, for $d\mathbb{P}\times dt\text{-}a.e.$ $(\omega,t)\in\Omega\times[0,T]$ and all $y,\bar y\in\mathbb{R}$, $z,\bar z\in\mathbb{R}^{d}$,
\begin{equation*}
\begin{aligned}
|G(t,y,z)-G(t,\bar y,\bar z)|\le L|y-\bar y|+M\big(\theta^{(G)}_{t}+|z|+|\bar z|\big)|z-\bar z|.
\end{aligned}
\end{equation*}

\begin{mylemma}\label{le C.1}
Suppose that the generator $G$ satisfies \textbf{(D1)} \textup{(resp., \textbf{(D2)})}.

\noindent \textup{(i)} Let $(Y,Z)$ be a solution to BSDE \eqref{eq A.1} such that $Y\in\mathcal{S}^{\infty}_{\mathbb{F}}(0,T;\mathbb{R})$. Then $Z\in\mathcal{Z}^{2}_{\mathbb{F}}(0,T;\mathbb{R}^{d})$, and for every $t\in[0,T]$,
\begin{equation*}
\begin{aligned}
\Vert Y\Vert_{\mathcal{S}^{\infty}_{\mathbb{F}}(t,T)}+\Vert Z\Vert_{\mathcal{Z}^{2}_{\mathbb{F}}(t,T)}^{2}\le \frac{\big\{2(1+LT)+\gamma^{\ast}\big\}e^{2LT}}{\gamma^{\ast}}\Big(3\Vert \xi \Vert_{\infty}+2\Vert \eta^{(G)}\Vert_{\mathcal{M}^{\infty}_{\mathbb{F}}(t,T)}+\Vert\Lambda^{(G)}\Vert_{\mathcal{E}^{\infty}_{\gamma e^{LT}}(t,T)}\Big).
\end{aligned}
\end{equation*}

\noindent Moreover, the same estimate remains valid if, in \textbf{(D1)} \textup{(resp., \textbf{(D2)})}, the lower bound is assumed for all $y\in\mathbb{R}$, while the upper bound is assumed only on $\{y>0\}$, with the same parameters.\vspace{0.5em}

\noindent \textup{(ii)} BSDE \eqref{eq A.1} admits a minimal \textup{(resp., maximal)} solution $(Y,Z)$ with $Y\in\mathcal{S}^{\infty}_{\mathbb{F}}(0,T;\mathbb{R})$, in the sense that, for any other solution $(\widetilde{Y},\widetilde{Z})$ satisfying $\widetilde{Y}\in\mathcal{S}^{\infty}_{\mathbb{F}}(0,T;\mathbb{R})$, we have $Y_{t}\le\widetilde{Y}_{t},\ t\in[0,T],\ \mathbb{P}\text{-}a.s.$ (resp., $Y_{t}\ge\widetilde{Y}_{t},\ t\in[0,T],\ \mathbb{P}\text{-}a.s.$).\vspace{0.5em}

\noindent \textup{(iii)} If, in addition, the generator $G$ satisfies \textbf{(D5)}, then BSDE \eqref{eq A.1} admits a unique solution $(Y,Z)\in\mathcal{S}^{\infty}_{\mathbb{F}}(0,T;\mathbb{R})\times\mathcal{Z}^{2}_{\mathbb{F}}(0,T;\mathbb{R}^{d})$.

\end{mylemma}

\begin{mylemma}\label{le C.2}
Suppose that the generator $G$ satisfies \textbf{(D3)}.

\noindent \textup{(i)} Let $(Y,Z)$ be a solution of BSDE \eqref{eq A.1} such that $Y\in\mathcal{S}^{\infty}_{\mathbb{F}}(0,T;\mathbb{R})$. Then $Z\in\mathcal{Z}^{2}_{\mathbb{F}}(0,T;\mathbb{R}^{d})$, and for all $0\le t\le u\le T$,
\begin{equation*}
\begin{aligned}
&\Vert Y\Vert_{\mathcal{S}^{\infty}_{\mathbb{F}}(t,u)}+\Vert Z\Vert_{\mathcal{Z}^{2}_{\mathbb{F}}(t,u)}^{2}\le \frac{4(\gamma+1)}{\gamma^{2}}\exp\Big\{4\gamma e^{LT}\big(\Vert \xi \Vert_{\infty}+\Vert\zeta^{(G)}\Vert_{\mathcal{L}^{\infty}_{\mathbb{F}}(t,T)}\big)\Big\}\\
&\hspace{10em}\times \Big\{1+LTe^{LT}\big(\Vert \xi \Vert_{\infty}+\Vert\zeta^{(G)}\Vert_{\mathcal{L}^{\infty}_{\mathbb{F}}(t,T)}\big)+\Vert\zeta^{(G)}\Vert_{\mathcal{L}^{\infty}_{\mathbb{F}}(t,T)}+\Vert \theta^{(G)}\Vert_{\mathcal{Z}^{2}_{\mathbb{F}}(t,u)}^{2}\Big\}.
\end{aligned}
\end{equation*}

\noindent Moreover, the same estimate remains valid if, in \textbf{(D3)}, only the lower bound is assumed on $\{y<0\}$ and only the upper bound is assumed on $\{y>0\}$.\vspace{0.5em}

\noindent \textup{(ii)} BSDE \eqref{eq A.1} admits a solution $(Y,Z)$ such that $Y\in\mathcal{S}^{\infty}_{\mathbb{F}}(0,T;\mathbb{R})$. Moreover, $Z\in\mathcal{Z}^{2}_{\mathbb{F}}(0,T;\mathbb{R}^{d})$.\vspace{0.5em}

\noindent \textup{(iii)} If, in addition, the generator $G$ satisfies \textbf{(D5)}, then BSDE \eqref{eq A.1} admits a unique solution $(Y,Z)\in \mathcal{S}^{\infty}_{\mathbb{F}}(0,T;\mathbb{R})\times\mathcal{Z}^{2}_{\mathbb{F}}(0,T;\mathbb{R}^{d})$.

\end{mylemma}

\begin{mylemma}\label{le C.3}
Suppose that the generator $G$ satisfies \textbf{(D4)}.

\noindent \textup{(i)} Let $(Y,Z)$ be a solution of BSDE \eqref{eq A.1} such that $Y\in\mathcal{S}^{2}_{\mathbb{F}}(0,T;\mathbb{R})$. Then $(Y,Z)\in \mathcal{S}^{\infty}_{\mathbb{F}}(0,T;\mathbb{R})\times\mathcal{Z}^{2}_{\mathbb{F}}(0,T;\mathbb{R}^{d})$, and for every $t\in[0,T]$,
\begin{equation*}
\begin{aligned}
\Vert Y\Vert_{\mathcal{S}^{\infty}_{\mathbb{F}}(t,T)}+\Vert Z\Vert_{\mathcal{Z}^{2}_{\mathbb{F}}(t,T)}^{2}\le 1+6\exp\big\{2(L+\varrho^{2})T\big\}\Big(\Vert \xi \Vert_{\infty}^{2}+2\Vert \eta^{(G)}\Vert^{2}_{\mathcal{M}^{\infty}_{\mathbb{F}}(t,T)}\Big).
\end{aligned}
\end{equation*}

\noindent Moreover, the same estimate remains valid if, in \textbf{(D4)}, only the lower bound is assumed on $\{y<0\}$ and only the upper bound is assumed on $\{y>0\}$.\vspace{0.5em}

\noindent \textup{(ii)} BSDE \eqref{eq A.1} admits a minimal \textup{(resp., maximal)} solution $(Y,Z)$ with $Y\in\mathcal{S}^{2}_{\mathbb{F}}(0,T;\mathbb{R})$, in the sense that, for any other solution $(\widetilde{Y},\widetilde{Z})$ satisfying $\widetilde{Y}\in\mathcal{S}^{2}_{\mathbb{F}}(0,T;\mathbb{R})$, we have $Y_{t}\le\widetilde{Y}_{t},\ t\in[0,T],\ \mathbb{P}\text{-}a.s.$ (resp., $Y_{t}\ge\widetilde{Y}_{t},\ t\in[0,T],\ \mathbb{P}\text{-}a.s.$).\vspace{0.5em}

\noindent \textup{(iii)} If, in addition, the generator $G$ satisfies \textbf{(D5)}, then BSDE \eqref{eq A.1} admits a unique solution $(Y,Z)\in \mathcal{S}^{\infty}_{\mathbb{F}}(0,T;\mathbb{R})\times\mathcal{Z}^{2}_{\mathbb{F}}(0,T;\mathbb{R}^{d})$.

\end{mylemma}

\end{document}